\documentclass[11pt,a4paper]{amsart}
\usepackage[T1]{fontenc}
\usepackage{lmodern}
\usepackage[margin=30mm,heightrounded,headheight=14pt]{geometry}
\usepackage{amsmath,amssymb,mathtools,mathrsfs,bm,booktabs,enumitem,microtype}
\usepackage{xcolor}
\definecolor{ink}{RGB}{19,67,103}
\usepackage[colorlinks=true,allcolors=ink,pdfencoding=auto,psdextra]{hyperref}
\allowdisplaybreaks[2]
\newtheorem{theorem}{Theorem}[section]
\newtheorem{lemma}[theorem]{Lemma}
\newtheorem{proposition}[theorem]{Proposition}
\newtheorem{corollary}[theorem]{Corollary}

\theoremstyle{definition}
\newtheorem{definition}[theorem]{Definition}

\theoremstyle{remark}
\newtheorem{remark}[theorem]{Remark}

\numberwithin{equation}{section}
\DeclareMathOperator{\Ad}{Ad}
\DeclareMathOperator{\ad}{ad}
\DeclareMathOperator{\Exp}{Exp}
\DeclareMathOperator{\tr}{tr}

\DeclareMathOperator{\ind}{ind}
\DeclareMathOperator{\pr}{pr}
\DeclareMathOperator{\im}{im}
\DeclareMathOperator{\diag}{diag}
\DeclareMathOperator{\Sp}{Sp}

\DeclareMathOperator{\SO}{SO}
\DeclareMathOperator{\SU}{SU}

\DeclareMathOperator{\Hess}{Hess}

\newcommand{\R}{\mathbb R}
\newcommand{\Q}{\mathbb Q}
\newcommand{\Z}{\mathbb Z}
\newcommand{\F}{\mathbb F}
\newcommand{\HH}{\mathbb H}

\newcommand{\g}{\mathfrak g}
\newcommand{\spp}{\mathfrak{sp}}
\newcommand{\su}{\mathfrak{su}}
\newcommand{\so}{\mathfrak{so}}
\newcommand{\OO}{\mathcal O}

\newcommand{\dd}{\,d}
\newcommand{\ii}{\mathrm i}

\theoremstyle{plain}
\newtheorem{mainthm}{Theorem}

\title[Midpoint rigidity on pointwise taut Lie groups]{The first critical manifold and midpoint rigidity on pointwise taut Lie groups}
\author{Stephan Wiesendorf}
\address{Mathematical Institute, University of Cologne, Cologne, Germany}
\email{wiesends@uni-koeln.de}
\hypersetup{pdftitle={The first critical manifold and midpoint rigidity on pointwise taut Lie groups},pdfauthor={Stephan Wiesendorf}}
\date{}
\begin{document}
\begin{abstract}
For a pointwise taut left invariant metric $g$ on a compact
simply connected Lie group with simple Lie algebra, we show
that every shortest nonconstant geodesic loop based at the
identity for $g$ is also a shortest nonconstant geodesic loop
for a biinvariant metric. Moreover, at every midpoint of a
shortest nonconstant geodesic loop for $g$, the families of
minimizing geodesics from the identity coincide for the two
metrics. We further prove that $g$ is biinvariant if right
translation by a single such midpoint is an isometry.
\end{abstract}
\maketitle
\section{Introduction}

On a compact connected Lie group endowed with a biinvariant metric,
the geodesics issuing from the identity are precisely the one-parameter
subgroups. The geometry of these geodesics thus reflects the algebraic
structure of the group. In particular, the conjugate times along a
geodesic with initial velocity $X$ and their multiplicities are determined
by the spectrum of the adjoint endomorphism $\ad_X$. A conjugate point occurs
precisely when the centralizer of the corresponding group element
has larger dimension than the centralizer of the initial velocity.

On the space of based loops, the connected critical manifolds of the
energy are given by the adjoint orbits of integral generators, where
we call an element $X$ of the Lie algebra an integral generator if
$\exp_G(2\pi X)$ equals $e$. More generally, on the space of paths joining
the identity to a prescribed point $q\in G$, the connected critical
manifolds of the energy are precisely the orbits of the
identity component of the centralizer of $q$, acting by
conjugation. By equivariance,
the restriction of the exponential map to any adjoint orbit defines
a homogeneous fibration over the corresponding conjugacy class in
the group. Its fibers describe families of geodesics joining the
same two points. If $G$ is simply connected, the cut
point along a nonconstant geodesic issuing from the identity
is precisely the first point at which the dimension of
the centralizer exceeds that of the initial velocity.
The coincidence of the cut point and the first conjugate
point is not specific to biinvariant metrics. As shown by
Terng and Thorbergsson \cite[Proposition 6.1]{Terng}, it holds more
generally along geodesics issuing from a taut point in any
complete simply connected Riemannian manifold.

The interplay between the algebraic and geometric structures is
further reflected in the topology of the path spaces. For a regular
pair of endpoints, the energy functional is a perfect Morse function,
so that the number of geodesics of each index is determined by the
topology of the corresponding path space. For arbitrary endpoints,
the energy is Morse--Bott, and every Jacobi field vanishing at both
endpoints arises from a variation through geodesics joining these
points.

This raises the question of the extent to which the compatibility
between the Riemannian geometry and the algebraic structure of the
group is already forced by the Morse-theoretic properties of the
energy functional.

To address this question, we assume that the metric $g$ is left
invariant and that the energy is perfect over the field $\Z_2$
for every regular pair of endpoints. The latter property,
known as pointwise tautness, was studied by Leitschkis in
\cite{Leitschkis}. As shown by Terng and Thorbergsson
in \cite[Theorem~2.8]{Terng}, pointwise tautness also
implies the Morse--Bott property for arbitrary endpoints.
Gorodski \cite{Gorodski} asked whether the even multiplicity of all
conjugate points characterizes biinvariant metrics among
left invariant metrics on compact semisimple Lie groups.
He subsequently formulated the question for arbitrary
compact connected Lie groups in terms of the parity of
the Morse indices of geodesic segments \cite{Problems}.
The two conditions are equivalent by the Morse index theorem,
applied to successive segments of a geodesic. Gorodski also
observed that, on compact connected Lie groups, these
conditions are equivalent to pointwise tautness.
In this terminology, his question is whether every
pointwise taut left invariant metric on a compact connected
Lie group must be biinvariant.
This longstanding question has motivated our study of the
geometric and algebraic consequences of pointwise tautness.

In this generality, however, the question has a negative answer.
While pointwise tautness is an intrinsic Riemannian property,
biinvariance also depends on the group structure. This difference
can already be seen on a product of two round three-spheres.
On $\SU(2)\times\SU(2)$, the map $(x,y)\mapsto(xy^{-1},y)$
pulls the round product metric back to a left invariant metric.
Indeed, in the new coordinates, left translation by $(a,b)$
acts by $(u,v)\mapsto(aub^{-1},bv)$ and hence is an isometry.
The pullback metric is therefore pointwise taut. However,
as one sees by differentiating the map at the identity,
the two simple ideals are not orthogonal with respect to
this metric, so it is not biinvariant for the given group
multiplication.
We therefore restrict our attention to compact connected
Lie groups with simple Lie algebra.

As a first step towards understanding this rigidity problem,
we investigate the extent to which the shortest nonconstant
geodesic loops retain the structure of the biinvariant model.
The existence of such loops for any Riemannian metric on $G$
is guaranteed by the topology of the based loop space.

For the comparison of the first critical manifolds, we assume
in addition that $G$ is simply connected. Otherwise, a shortest
nonconstant geodesic loop may be a minimum of the energy in
a nontrivial component of the based loop space.
Let $Q$ be a biinvariant metric and write
$g_e=Q(P\,\cdot,\cdot)$, where $P$ is positive definite
and self-adjoint with respect to $Q$.
Since left translations are isometries for both metrics,
we may restrict our attention to geodesics issuing from the
identity $e$. Throughout the paper, we parametrize loops
based at $e$ on $[0,2\pi]$ unless otherwise indicated.
We normalize $Q$ so that the shortest nonzero integral generators
have length one. The shortest nonconstant geodesic loops for
$Q$ are precisely those generated by the nonzero integral
generators of least $Q$-norm. Since the energy functional is
perfect Morse--Bott, the fact that these loops have index two,
together with $b_2(\Omega G;\Z_2)=1$, implies that their
generators form a single adjoint orbit $\OO$.
On this orbit, the midpoint map $h(X)=\exp_G(\pi X)$
defines a fibration whose two-dimensional fibers parametrize
the minimizing geodesics from $e$ to the corresponding
midpoints.

In view of the relation between conjugate points and
centralizers in the biinvariant case, one may ask to
what extent the algebraic structure of the group also
governs the occurrence and multiplicities of conjugate
points for pointwise taut left invariant metrics.
We investigate this question at the midpoints of the
shortest nonconstant geodesic loops for $g$.
In particular, we ask whether the Riemannian exponential
map induces a fibration similar to that of the biinvariant
model and what can be said about the geometry and topology
of its fibers. The following theorem reveals a much closer
relation between the two metrics.

\begin{mainthm}\label{first-family}
Let $G$ be compact and simply connected with simple Lie algebra and
let $g$ be a pointwise taut left invariant metric. Then the critical points at the first positive critical
value of the based energy form a single critical
manifold $C$ of index two, and every loop in $C$ has the form
$t\mapsto\exp_G(tX)$ with $[PX,X]=0$ and $X\in\OO$.
The identification of $C$ with its generators realizes $C$
as a submanifold of $\OO$ for which the inclusion induces a
surjection in rational cohomology
\[
 H^*(\OO;\Q)\longrightarrow H^*(C;\Q).
\]
Moreover, for every $q\in h(C)$ the families of minimizing
geodesics from $e$ to $q$ coincide for both metrics $g$ and $Q$
and consist precisely of the curves $t\mapsto\exp_G(tX)$ on
$[0,\pi]$ generated by the elements $X\in\OO$ satisfying $h(X)=q$.
\end{mainthm}

Theorem~\ref{first-family} does not assert that $h(C)=h(\OO)$.
At each point of $h(C)$, however, the entire family of
minimizing geodesics of the biinvariant model is retained.

For the biinvariant model, the description of critical manifolds
on the loop space goes back to Bott \cite{Bott56}. A description
in terms of moment maps can be found in the work of Harada, Holm,
Jeffrey and Mare \cite[Propositions 2.6 and 2.7]{HHJM}.
For the description of shortest loops and their relation to the
root structure of the group, we refer to the work of Domokos
et al.\ \cite[Theorem 3.7]{Domokos} and to Jelonek's description
of the highest root decomposition \cite[Proposition 1]{Jelonek}.

The agreement of the families of minimizing geodesics in
Theorem~\ref{first-family} raises the question of whether
the symmetries of these families for the biinvariant metric
also extend to isometries for $g$. Since each midpoint
$q\in h(C)$ satisfies $q^2=e$, conjugation by $q$ is an
involutive isometry for $Q$ whose fixed point set is the
centralizer of $q$. In particular, it fixes pointwise all
minimizing geodesics from the identity to $q$ for both metrics.
It is not clear from this observation alone whether conjugation
by $q$ is also an isometry for $g$. Our second main result
shows that if this holds for a single such midpoint, then
$g$ is biinvariant.

If conjugation by $q$ is an isometry for $g$, its fixed point
set $Z_G(q)$ is totally geodesic with respect to $g$.
This suggests that biinvariance might also be characterized
in terms of the second fundamental form of the centralizer.
In fact, it suffices to show that certain mixed components
of the second fundamental form at the identity vanish.

To state the result precisely, recall that for $q\in h(C)$
the fiber $h^{-1}(q)$ spans a three-dimensional simple Lie
subalgebra $\mathfrak s_q$, namely the long root subalgebra
described in Lemma~\ref{lem:midpoint-fiber}.
If $\mathfrak z_q$ denotes the centralizer of $\mathfrak s_q$
in the Lie algebra of $G$, then $\mathfrak s_q\oplus\mathfrak z_q$
is the Lie algebra of the identity component $Z_G(q)^0$
of the centralizer of $q$. Our rigidity criterion involves
the values of the second fundamental form $\mathrm{II}_q$
of this subgroup in $(G,g)$ at $e$ on pairs of vectors
from the two summands.

\begin{mainthm}\label{midpoint-rigidity}
Let $G$ be compact and simply connected with simple Lie algebra
and let $g$ be a pointwise taut left invariant Riemannian metric
on $G$. With the notation above the following are equivalent.
\begin{enumerate}[label=\textup{(\roman*)}]
\item The metric is biinvariant, that is, $P=\lambda I$ for
some $\lambda>0$.
\item For some $q\in h(C)$, conjugation by $q$ is an isometry.
\item For some $q\in h(C)$ there is a $Q$-unit vector
$X\in\mathfrak s_q$ such that
\[
                 \mathrm{II}_q(X,Y)=0
                   \quad\text{for every }Y\in\mathfrak z_q .
\]
\end{enumerate}
\end{mainthm}

Since left translations are isometries, condition (ii) is
equivalent to right translation by $q$ being an isometry.
Theorem~\ref{midpoint-rigidity} thus reduces the general
rigidity question for compact simply connected Lie groups
with simple Lie algebra to the existence of a single
midpoint of a shortest nonconstant geodesic loop satisfying
either condition (ii) or condition (iii).
Whether such a midpoint always exists remains open in general.

The structural results established in this paper also allow
us to settle the general rigidity question in low rank.
In a companion paper \cite[Theorem~B]{Classification}, we use
these results to prove that
every pointwise taut left invariant metric on a compact
connected Lie group with simple Lie algebra of rank at most
three is biinvariant. The description of the first critical
manifold given in Theorem~\ref{first-family} plays an essential
role in the proof of this classification. At several stages
of the proof, we could also apply Theorem~\ref{midpoint-rigidity}
to conclude biinvariance directly. We retain the direct
geometric arguments, however, since they provide further
insight into how the geometry of the corresponding geodesic
families determines the metric operator. In this way, the
proof of the classification remains independent of
Theorem~\ref{midpoint-rigidity}.

While conjugation preserves the energy of loops for the
biinvariant metric, this need no longer be the case for $g$.
Left invariance, however, allows us to define a circle action
on the based loop space that preserves the energy for both
metrics by shifting the parameter of a loop and translating
its new initial point back to $e$ by a left translation.
The fixed points of this action are precisely the
one-parameter subgroups that define based loops.
Using equivariant cohomology, we compare the first critical
manifolds of the two energy functionals and show that the
generator of every shortest nonconstant geodesic loop for $g$
belongs to the adjoint orbit $\OO$. To compare the minimizing
geodesics for the two metrics, we then pass from the based
loop space to the spaces of paths joining the identity to
the midpoints of these loops and analyze the corresponding
energy functionals.

Having identified the families of minimizing geodesics for
the two metrics, we turn to their behavior under variations
of the common endpoint. In the proof of
Theorem~\ref{midpoint-rigidity}, we compare the second
variations of the energy obtained by moving the endpoint
of the minimizing geodesics and that of the corresponding
full loops. This comparison allows us to show that if
conjugation by a midpoint $q\in h(C)$ is an isometry, then
right translation by every element of the connected subgroup
with Lie algebra $\mathfrak s_q$ is an isometry as well.
Using these additional isometries together with the
restrictions imposed by pointwise tautness on the critical
manifolds of the energy, we show that the metric operator
must be scalar.

\subsection*{Acknowledgements}
This article was produced in collaboration with ChatGPT, an AI
assistant developed by OpenAI. The collaboration included
developing proof strategies, refining mathematical arguments,
cross-referencing known examples and results with the relevant
literature and drafting the manuscript. The assistance also
extended to the present reorganization of the two papers and
to checking the dependencies between their proofs. The author
assumes full responsibility for the entire content of the article.

\clearpage
\tableofcontents
\clearpage

\section*{Outline of the proof of Theorem~\ref{first-family}}

The main difficulty in comparing the shortest geodesic loops
of the two metrics is that pointwise tautness initially gives
us information about the topology of the critical manifolds
rather than about the individual geodesics. The idea of the
proof is to use the circle action on the common based loop
space to relate this topological information to the algebraic
structure of the group.

We first derive some consequences of pointwise tautness for
the critical manifolds on path spaces with prescribed
endpoints. In particular, their homology is concentrated in
even degrees and their Euler characteristic is therefore
positive (Proposition~\ref{critical-manifolds}). The circle action introduced
in Section~\ref{sec:orbit} preserves each critical component
of the based energy. Since a compact manifold of nonzero
Euler characteristic does not admit a nowhere vanishing
vector field, the vector field generating the action must
have a zero on every such component. As the fixed loops are
precisely the one-parameter subgroups defining based loops,
we obtain at least one geodesic in each critical component
which is also a geodesic for the biinvariant metric.

To obtain further information from these fixed loops, we
construct a degree two equivariant cohomology class $a$ on
the based loop space, independently of either metric.
The construction uses a unitary representation of $G$
and an equivariant vector bundle over $S^2\times\Omega G$,
obtained by clutching along the equator. The essential
property of $a$ is that its restriction to a fixed loop
determines the squared $Q$-norm of its generator
(see \eqref{first-point}). In particular, it vanishes
on the constant loop but not on any other fixed loop.

We use this class first to determine the index of the
critical components on the first positive energy level.
Since the sublevel below this level contains no critical
point other than the constant loop, the class lifts to
the relative cohomology of the first Morse--Bott attachment.
The equivariant Thom isomorphism, applied after passing
to suitable finite subgroups of the circle, allows us
to detect the class separately on each critical component.
Its degree then forces each of these components to have
index two. The perfection of the ordinary energy filtration,
together with the fact that $H_2(\Omega G;\Z)$ has rank one,
shows that there can be only one such component
(Proposition~\ref{SS1}).

Having established that the first critical components $C$
and $\OO$ for the two metrics both have index two, we use
the same class to compare their negative bundles.
At a fixed loop the circle acts on the two-dimensional
negative space of the Hessian, and this action is
determined by an integer weight. We show in
Lemma~\ref{first-weight} that the absolute value of this
weight must be one. The underlying idea is that any other
weight would allow us to decrease the energy while
preserving an additional finite symmetry of the loop.
We then restrict ourselves to loops with this symmetry
whose value at the corresponding parameter shift belongs
to the same conjugacy class as that of the original loop.
The constant loop does not belong to this set, and
minimizing the energy on it gives a nonconstant critical
loop below the first positive critical level.

The significance of this weight calculation is that
it allows us to evaluate the equivariant Euler classes
of the negative bundles at fixed loops. On either first
critical component the class $a$ is a multiple of the
corresponding Euler class, and the Thom isomorphisms
relate both multiples to the same ordinary cohomology
class on $\Omega G$. We can therefore compare the
$Q$-norms of the generators of the fixed loops in $C$
with those in $\OO$. In this way we show that the
fixed point set $F$ of the circle action on $C$ is
contained in $\OO$ (see \eqref{first-common-norm}).

The remaining question is whether every point of $C$
is fixed. The inclusion of $F$ in both critical
manifolds allows us to compare their equivariant
cohomology by restriction to this common submanifold.
The equality of the equivariant Euler classes on $F$
and the Thom isomorphisms for the two energy filtrations
enable us to determine the image of the restriction
from $C$ in terms of that from $\OO$
(see \eqref{first-image}). Together with a localization
argument for finite cyclic subgroups of the circle,
this yields an injective restriction in equivariant
cohomology. It is important here that we determine
its image before passing to ordinary cohomology, since
equivariant injectivity alone would not ensure that
ordinary restriction remains injective.

Applying the resulting injectivity in ordinary
cohomology to the top-dimensional class of $C$, we
find that $F$ must have a component of the same
dimension as $C$. Connectedness then implies that
the circle acts trivially on $C$, so that
$C=F\subseteq\OO$. The comparison of the restriction
maps also gives the surjectivity in rational
cohomology asserted in Proposition~\ref{SS2U}.

It remains to compare the minimizing geodesics to
the midpoints of the loops in $C$. For this purpose
we return to the spaces of paths with prescribed
endpoints. By allowing the endpoint to vary in its
conjugacy class, we show that every minimizing
geodesic to such a midpoint extends, by left
translation, to a loop in $C$. The Morse index
theorem then allows us to use the index of these
loops to determine the dimension of the family of
minimizing geodesics (Proposition~\ref{SS3}).
Since $C$ is contained in $\OO$, the corresponding
families for the two metrics are compact connected
surfaces, one contained in the other, and must
therefore coincide (Corollary~\ref{SS2H}).

For the proof of Theorem~\ref{midpoint-rigidity}, we will
also need to vary the midpoint within the first critical
manifold. To this end, we show in Lemma~\ref{midpoint-image}
that the midpoint set $M=h(C)$ is an embedded submanifold
of $G$ and that the midpoint map from $C$ onto $M$ is a
submersion.

After establishing the necessary properties of the energy
and the circle action in Sections~\ref{sec:energy}
and~\ref{sec:orbit}, we prove Theorem~\ref{first-family}
in Sections~\ref{firstval}--\ref{sec:midpoints}.
The results of Sections~\ref{extrema} and~\ref{stationaryreturn}
will only be needed for the proof of
Theorem~\ref{midpoint-rigidity}.

\section{The energy of paths with prescribed endpoints}\label{sec:energy}
We begin by recalling the definition of tautness and
establishing some basic properties of the energy functional
on path spaces that will be used throughout the paper.

For $x,y$ in a compact connected Riemannian manifold,
let $\mathcal P(x,y)$ be the Hilbert manifold of $H^1$
paths from $x$ to $y$ parametrized on $[0,T]$.
For fixed endpoints we write $\mathcal P=\mathcal P(x,y)$
and consider the energy functional
\[
 E(\gamma):=\tfrac12\int_0^T|\dot\gamma(t)|^2\,dt.
\]
Changing the time interval by a linear reparametrization
only multiplies the energy by a positive constant.
We denote by $\mathcal P^a$ the closed sublevel set of $E$
at level $a$ and by $X^a$ its intersection with a path component
$X$ of $\mathcal P$. To distinguish the Riemannian exponential
map at $x$ from the Lie group exponential map $\exp_G$, we
write $\Exp_x$ for the former. We call $y$ regular at $x$
if it is a regular value of $\Exp_x$. Thus no geodesic
from $x$ to $y$ admits a nonzero Jacobi field vanishing
at both ends.

\begin{definition}\label{def:taut}
The point $x$ is taut if for every regular $y$ at $x$, every $X$ and
every regular value $a$ of $E|_X$, inclusion induces an injective
homomorphism
\[
 H_*(X^a;\Z_2)\longrightarrow H_*(X;\Z_2).
\]
We call the metric pointwise taut if every point is taut.
\end{definition}

For a detailed discussion of tautness and its basic properties
in the more general setting of submanifolds, we refer to
\cite[Section~2]{Wiesendorf}. Since tautness with respect to
any field implies tautness over $\Z_2$ by
\cite[Theorem~2.11]{Wiesendorf}, we may restrict ourselves
to this field in the definition of tautness.

The use of individual components will be convenient,
for instance on passing to a covering. An energy level
which is regular on one component might be critical
on another. For later use, we recall the well-known
equivalence with the definition in terms of perfect
Morse functions, as discussed in
\cite[Section~2.1]{Wiesendorf}, together with the
usual deformation property of the energy.

\begin{lemma}\label{W}
For a regular $y$ at $x$ the condition in Definition~\ref{def:taut}
is equivalent to
\[
 \dim H_j(\mathcal P^s,\mathcal P^r;\Z_2)=
 \#\{\gamma\in\operatorname{Crit}E\mid r<E(\gamma)<s
                 \text{ and }\ind\gamma=j\}
\]
for all regular $r<s$ on $\mathcal P$ and all $j$. Moreover, for arbitrary
endpoints, if
$[a,b]$ contains no critical value on $X$, the inclusion $X^a\to X^b$
is a homotopy equivalence.
\end{lemma}

\begin{proof}
The deformation assertion follows from the standard
finite-dimensional approximation of the path space
by broken geodesics, which preserves the homotopy
types of the relevant sublevels as well as the
indices and nullities of the critical points,
see \cite[Sections~14--16]{Milnor}.

For regular endpoints, the equivalence between perfection
and the injectivity of the homology maps induced by
inclusion follows from the Morse attachment description
and the long exact sequences of the sublevel pairs.
Since homology splits as a direct sum over the path
components, injectivity can be tested on each component
separately. If a level $a$ is regular only on $X$, we
choose a regular level $b>a$ for the full energy
functional such that there is no critical value on
$X$ in $[a,b]$.
By the deformation assertion, the inclusion of $X^a$
into $X^b$ then induces an isomorphism in homology.
Thus the injectivity at $b$ implies the required
injectivity at $a$ on the component $X$.
\end{proof}

In view of Lemma~\ref{W}, the characterization of taut
submanifolds in \cite[Theorem~2.9]{Wiesendorf} shows
that a point $x$ is taut if and only if the energy
on $\mathcal P(x,y)$ is Morse--Bott for every $y$.
The implication from tautness to the Morse--Bott
property is due to Terng and Thorbergsson, who also
discuss the sublevel formulation and the treatment
of focal endpoints in \cite[Theorems~2.8 and~2.9]{Terng}.
In particular, for a taut point $x$, the critical set of
each energy functional is locally a submanifold whose
tangent space at each critical point coincides with the
kernel of the Hessian.

To obtain further information over the integers, we
will make use of the topology of the path spaces
of a Lie group endowed with a biinvariant metric.

\subsection{Comparison with an invariant metric}\label{R0}
Let now $G$ be a compact connected Lie group, $\g$ its Lie algebra
and $Q$ an invariant inner product on $\g$. A left invariant metric
$g$ determines a unique $Q$-self-adjoint positive definite operator
$P$ by $g_e(X,Y)=Q(PX,Y)$. Right translations are isometries precisely
when $P$ commutes with $\Ad(G)$. In that case the eigenspaces of $P$
are ideals, as one sees by differentiating. Thus for simple $\g$ this
is equivalent to $P$ being scalar. Throughout, simple Lie algebras
are understood to be nonabelian.

Recall that for the biinvariant metric $Q$ the geodesics
starting at $e$ are the one-parameter subgroups. In
parallel coordinates the Jacobi equation along such a
geodesic with initial velocity $X$ takes the form
\[
 J''-\frac14\ad_X^2 J=0.
\]
Since $\ad_X$ is skew-adjoint, each positive eigenvalue
of the curvature operator $-\ad_X^2/4$ has even
multiplicity. Thus all conjugate points have even
multiplicity and every geodesic has even index.
It follows from Morse theory that every component of
the path space has free integral homology concentrated
in even degrees, as in Bott's description of the
topology of loop spaces \cite{Bott56}. This conclusion
depends only on the topology of the path space and
is therefore independent of the metric.

\begin{proposition}\label{critical-manifolds}
Let $g$ be a pointwise taut left invariant metric on $G$. Then on every
path component and for arbitrary fixed endpoints the critical
components of $E$ are compact and simply connected. Their tangent
spaces consist precisely of the Jacobi fields along the corresponding
geodesics that vanish at both endpoints. Each critical component has even index and free integral homology
concentrated in even degrees. Moreover, the initial and terminal
velocity maps define taut embeddings of each
critical component into the respective tangent spaces. In fact,
every nondegenerate critical point of a height function on either
image has even index.

Since the critical components are simply connected, their negative
bundles are orientable. Moreover, the homology filtration by
sublevel sets at regular energy values splits additively over $\Z$,
with torsion-free cokernels of the inclusion-induced maps, and the restriction maps in cohomology
are surjective. The corresponding assertions hold over every field.
Finally, there is precisely one component of index zero in each path
component, consisting of all its minimizers.
\end{proposition}

\begin{proof}
At a regular endpoint, pointwise tautness and the preceding
description of the homology of the path space imply that
every geodesic has even index. Even if the endpoint is not a regular value of the
exponential map, a nondegenerate geodesic can be approximated
by geodesics ending at regular values, by the inverse function
theorem and Sard's theorem. Its index is therefore even as well,
since the index is locally constant at nondegenerate geodesics. The Morse index theorem then implies that every
conjugate point has even multiplicity, since this multiplicity
is the difference of the indices immediately before and
after the corresponding conjugate time. In particular,
the index of any geodesic is even, as it is the sum of
the multiplicities of its interior conjugate points.

By the characterization of tautness recalled above, the
critical components are smooth submanifolds whose tangent
spaces consist precisely of the Jacobi fields vanishing at
both endpoints. The initial velocity map identifies each
critical component with a connected component of a fiber
of the Riemannian exponential map. Since the energy controls the norm of the initial
velocities, the critical set is compact on every bounded
energy sublevel. Each
critical component is therefore compact and, by constancy
of the energy, its image lies in a sphere in $T_xG$. Reversing the geodesics gives the corresponding
embedding by terminal velocities. The Morse--Bott property
then implies that there are only finitely many critical
components below any given energy bound.

To obtain further information about the topology of a
critical component $D$, we study its embeddings given
by the initial and terminal velocity maps.
We will show that every Morse height function on either
image has only critical points of even index. For this
purpose we compare the indices of its critical points
with those of geodesics obtained by varying one of the
endpoints. Denote by $\lambda$ the index of $D$.

We vary the initial point $x$ along a curve $x(s)$ with
$x(0)=x$ and $\dot{x}(0)=-v$, keeping the endpoint $y$
fixed. We use the standard finite-dimensional approximation
of the path space by broken geodesics as described
in \cite[Sections~14--16]{Milnor}.
Choosing a sufficiently fine subdivision independently
of $s$, we can regard the corresponding energy functionals
as a smooth family of functions defined on a common
neighborhood of $D$ in this approximation. Since the Hessian
is nondegenerate in the normal directions to $D$, the
implicit function theorem gives a unique nearby graph
over $D$ on which the differential of the energy vanishes
in the normal directions. We call the restriction of the energy to this graph,
viewed as a function on $D$, the reduced energy and
obtain the expansion
\[
 E(D)+s\,g_x(v,\dot\gamma(0))+O_{C^2}(s^2).
\]
The linear term follows directly from the first variation
formula, since $\gamma$ is a geodesic, the terminal endpoint
is fixed and the initial point moves with velocity $-v$.
The solutions of the normal critical point equation
depend smoothly on $s$ and on $\gamma\in D$. Hence
the reduced energy is smooth in both variables, and
Taylor's formula together with compactness of $D$ gives
the stated remainder estimate in the $C^2$-norm.
Subtracting $E(D)$ and dividing by $s$, we obtain a
function converging in $C^2$ to the height function on $D$. Each nondegenerate critical
point of the height therefore gives a nearby critical
point of the reduced function, of the same index $j$
for $s>0$. By construction of the graph, a critical point of the
reduced energy is also a critical point of the full
energy functional.
To compute its index, write the Hessian in tangential
and normal coordinates as
\[
 \begin{pmatrix} A&B^t\\ B&L\end{pmatrix}.
\]
The normal block $L$ is invertible and has index $\lambda$
for small $s$. Differentiating the normal critical equation
shows that the Hessian of the reduced function is
$A-B^tL^{-1}B$. Completing the square in the normal variables
gives a congruence with the direct sum of this reduced
Hessian and $L$. The resulting geodesic is therefore
nondegenerate of index $\lambda+j$, which is even by the
argument above. Since $\lambda$ is even, so is $j$.
Varying the terminal point with velocity $v$ gives the
terminal height with the same sign.

By Sard's theorem applied to the normal bundle, generic
height functions are Morse. Any such function therefore
gives $D$ the homotopy type of a CW complex with cells
only in even dimensions.
Since there are no one-cells, connectedness implies that
there is precisely one zero-cell and hence that $D$ is
simply connected. Moreover, all cellular boundary maps
vanish, which proves the assertion about integral homology.
The same reasoning shows that every Morse height function
on either image is perfect over any field. Since both images lie
in spheres, the same holds for their Morse squared
distance functions. Thus both embeddings are taut.

Since $D$ is simply connected, its negative bundle
is orientable. Using the description of the sublevel
pair by means of the negative bundles, as in
\cite{Bott54}, we can therefore apply the Thom isomorphism
with integral coefficients to identify the relative homology
of the two sublevels with the direct sum of the homology
groups of the critical components, shifted by their
respective indices. In degree $i$, these are the groups
$H_{i-\lambda(D)}(D;\Z)$ for the critical components $D$
at the given critical value. Thus the relative homology
vanishes for odd $i$ and is free in the other degrees. Beginning with an empty sublevel, the
long exact sequences in homology therefore give short
exact sequences in even degrees and zero groups in odd
degrees. The short exact sequences split over $\Z$
because their quotients are free. In particular, every sublevel inclusion induces an injective
homomorphism in integral homology with torsion-free cokernel. Iterating and taking the union
over regular sublevels gives the assertions for the full
space, including cohomology by the universal coefficient
theorem.

To see that the energy attains its minimum on each path
component $X$, fix a lift of the initial point to the universal
Riemannian covering. The component $X$ determines the endpoint
of the lifted paths. Since the covering is complete, these two
points are joined by a minimizing geodesic, whose projection
minimizes the energy on $X$. Since $H_0(X)$ has rank one and
every critical component of index zero contributes a generator
in degree zero, the minimum set is the unique critical component
of index zero.
\end{proof}

We will use the integral homology of the sublevels to count
the critical components at the first positive critical value
of the based energy. For this purpose
the group in degree two will suffice.

\begin{lemma}\label{C2-M1}
If $G$ is simply connected and $\g$ is simple, then
$H_2(\Omega G;\Z)=\Z$, where $\Omega G=\mathcal P(e,e)$.
\end{lemma}

\begin{proof}
Since $G$ is simply connected and $\pi_2(G)=0$,
the based loop space $\Omega G$ is simply connected.
By the Hurewicz theorem and
Bott's computation of the third homotopy group of
a compact simple Lie group \cite[p.~253]{Bott56},
we obtain
\[
 H_2(\Omega G;\Z)\cong\pi_2(\Omega G)
 \cong\pi_3(G)\cong\Z.
\]
\end{proof}

To relate the topological properties of the critical
manifolds established in this section to the algebraic
structure of the group, we shall make use of a circle
action on the based loop space. This action, which we
introduce in the following section, is central to the
proof of Theorem~\ref{first-family}.

\section{Rebasing a geodesic loop}\label{sec:orbit}

Even if the metric is only left invariant, a shift of the
loop parameter followed by a left translation gives rise
to an energy-preserving circle action on the based loop
space. Its fixed points are precisely the one-parameter
subgroups which define based loops. Their initial
velocities are thus integral generators and, by
equivariance of the Lie group exponential map,
form a union of adjoint orbits. We will also consider the fixed point sets of finite
subgroups of the circle, in particular the subgroup
of order two.

Write $u=\gamma^{-1}\dot\gamma$ for the velocity in left trivialization.
A variation $\gamma\exp_G(\epsilon v)$ changes it to first order by
$\dot v+[u,v]$. Pairing with $Pu$ and integrating by parts gives, along a geodesic,
\begin{equation}\label{body}
 P\dot u=[Pu,u] \qquad \text{and hence} \qquad
 \frac{d}{dt}\Ad_{\gamma(t)}Pu(t)=0,
\end{equation}
where the second identity follows from the first by using
$\frac{d}{dt}\Ad_{\gamma(t)}
=\Ad_{\gamma(t)}\circ\ad_{u(t)}$.
Since $P$ is invertible, the second identity in
\eqref{body} implies that a geodesic starting and
ending at $e$ has the same initial and terminal
velocity. In particular, it is smoothly periodic.
We call $X$ stationary when $\exp_G(tX)$ is a geodesic, or equivalently
$[PX,X]=0$. Since $T_X(\Ad(G)X)=[\g,X]$, this last condition
is also the critical point equation of
$q_P(X)=Q(PX,X)$ on $\Ad(G)X$, as follows from
\[
 (dq_P)_X[Z,X]=2Q(Z,[X,PX]).
\]
Szenthe \cite{Szenthe} used this characterization to
study homogeneous geodesics. We shall see that pointwise
tautness also imposes restrictions on the topology of
the sublevel sets of $q_P$ on adjoint orbits of integral
generators.

\begin{proposition}\label{orbit-perfection}
Suppose $g$ is pointwise taut. Then the restriction of
$q_P$ to any adjoint orbit containing a nonzero multiple
of an integral generator is perfect Morse--Bott over
$\Z_2$ with even indices. Its critical components have
free integral homology concentrated in even degrees.
Consequently, the long exact homology sequences associated
with crossing a critical value reduce to split short exact
sequences over $\Z$.
\end{proposition}

\begin{proof}
Since dilation commutes with the adjoint action and only
scales the quadratic form, it suffices to consider the
orbit of an integral generator. On the based loop space
$\Omega G$ of period $2\pi$, we define the action by
\[
 (R_s\gamma)(t):=\gamma(s)^{-1}\gamma(t+s).
\]
The shift preserves the integral over a full period, and the left
translation by $\gamma(s)^{-1}$ preserves the speed. Thus
$E\circ R_s=E$. In particular, differentiating this identity and
using that $R_s$ is invertible shows that $R_s$ preserves the
critical set of $E$. Since the circle is connected,
each critical component is also invariant under this action.

A loop is fixed for all $s$ precisely when
$\gamma(s+t)=\gamma(s)\gamma(t)$ for all $s,t$. Hence the fixed
loops are the continuous homomorphisms from the circle to $G$.
Written as $\gamma(t)=\exp_G(tX)$, they have constant
left-trivialized velocity $X$ and energy $E(\gamma)=\pi q_P(X)$. We can therefore study the quadratic form on an orbit
by restricting the loop energy to the fixed point set.

Under any fixed energy bound the generators of the fixed loops
belong to only finitely many adjoint orbits. Indeed, positive
definiteness of $P$ bounds their invariant norm, and every generator
can be conjugated into a maximal torus, where the integral generators
form a lattice. Each adjoint orbit can be identified with an embedded
manifold of loops by the initial velocity parametrization. The map
from the compact orbit to the loop space is injective, as is its
differential, by differentiation at $t=0$.

To compare the Hessian of the energy with that of its
restriction to an adjoint orbit, we first need to
consider the regularity of the circle action. Translation of a periodic $H^1$ function is strongly
continuous, and pointwise multiplication and inversion
are smooth on the space of $H^1$ loops. Thus the action is continuous and each $R_s$
is smooth. Its differential in left trivialization is given by
\[
 v(t+s)-\Ad_{(R_s\gamma)(t)^{-1}}v(s).
\]
The continuous embedding of $H^1(S^1)$ into $C^0(S^1)$
together with the product rule yields the estimate
\[
 \|fg\|_{H^1}\leq C\|f\|_{H^1}\|g\|_{H^1}.
\]
Applying this estimate to the above expression for the
differential of $R_s$ gives uniform control of its operator
norm on each energy sublevel, as well as local estimates
for its derivatives with respect to the loop, uniformly
in $s$. Since $R_s^{-1}=R_{-s}$, we obtain corresponding
lower bounds by considering the inverse shifts. We can therefore average a strong Riemannian metric
(that is, one which induces the Hilbert space topology
on each tangent space) over the circle. The resulting
invariant metric is again strong. The
local estimates also allow us to differentiate under the integral
with respect to the loop without requiring differentiability
with respect to the circle parameter on the whole Hilbert
manifold.
On each critical component, however, the action is smooth
in both variables by \eqref{body} and smooth dependence
of geodesics on their initial data.

Let $\gamma$ be a fixed loop. In right trivialization a fixed variation
satisfies
\[
 b(s+t)=b(s)+\Ad_{\gamma(s)}b(t).
\]
Integrating with respect to the normalized Haar measure
in $t$ and denoting the mean of $b$ by $\bar b$, we obtain
$b(s)=\bar b-\Ad_{\gamma(s)}\bar b$. This describes precisely the infinitesimal conjugations, so the
fixed tangent space is the tangent space to the orbit. Since a
critical point of the restriction to this orbit is also critical
for the whole energy by \eqref{body}, we can study the restricted Hessian by means of the
index form $I$ of the corresponding geodesic. It is invariant
under the tangent representation, since $E\circ R_s=E$ and the
first derivative of $E$ vanishes there. For a fixed tangent vector $v$ and an arbitrary tangent
vector $w$, averaging with respect to the normalized
Haar measure on $S^1$ gives
\[
 I(v,w)=I\left(v,\int_{S^1}(dR_s)_\gamma w\,\dd s\right).
\]
Since the averaged vector is tangent to the adjoint orbit,
the preceding identity shows that every vector in the
kernel of the restricted Hessian also belongs to the kernel
of the full Hessian. Conversely, every vector in the kernel of the full Hessian
that is tangent to the adjoint orbit also belongs to the
kernel of the restricted Hessian. Thus the kernel of the
restricted Hessian is precisely the fixed subspace of the
full kernel. By Proposition~\ref{critical-manifolds}, the kernel of the full Hessian
at $\gamma$ is the tangent space to the critical component
$D$ containing $\gamma$. Since the circle acts smoothly on
$D$, we may choose an invariant Riemannian metric on $D$.
The corresponding exponential chart at $\gamma$ identifies
the fixed point set in $D$ locally with the fixed subspace
of $T_\gamma D$. As the critical points of the restricted
energy are precisely the critical points of the full energy
lying in the adjoint orbit, this proves the Morse--Bott
property of the restricted energy.

To see that the index of the restricted energy is even,
we consider the negative eigenspace of the full Hessian
with respect to the invariant inner product constructed
above. This space is invariant under the circle action,
and its fixed subspace is precisely the negative eigenspace
of the restricted Hessian. Since every nontrivial irreducible
real representation of $S^1$ is two-dimensional, the fixed
subspace has even codimension in the full negative eigenspace.
By Proposition~\ref{critical-manifolds}, the latter has even dimension, so
the index of the restricted energy is also even.

To prove perfection of the restricted energy, we also
need information about the topology of its critical
manifolds. As we have just seen, these are the connected
components of the circle fixed sets in the critical
manifolds $D$ of the full energy. Since their indices are even, it remains to show that
the fixed components have nontrivial homology only in
even degrees. By the Thom isomorphism, the corresponding
relative homology groups will then also be concentrated
in even degrees.

To determine the homology of these fixed components, we
use an argument similar to that of Masuda and Panov
in \cite[Lemma 2.2]{MP} and first consider fixed point sets
of finite subgroups of the circle. The Smith inequality states that for a finite
$p$-group acting smoothly on a compact manifold, the sum
of the Betti numbers of its fixed point set over $\F_p$
does not exceed that of the manifold itself. Denoting
the sum of the Betti numbers by $b_{\rm tot}$, we thus
obtain for every subgroup $\Gamma$ of $S^1$ of order a
power of $p$, together with the Lefschetz fixed point formula,
\begin{equation}\label{smith}
 \chi(D^\Gamma)\leq b_{\rm tot}(D^\Gamma;\F_p)
 \leq b_{\rm tot}(D;\F_p)=\chi(D)=\chi(D^\Gamma).
\end{equation}
Since a generator of $\Gamma$ is isotopic to the identity
on $D$, its Lefschetz number equals $\chi(D)$. The Lefschetz
fixed point formula expresses this number as the sum of
the Euler characteristics of the fixed point components,
weighted by the signs of the determinants of the identity
minus the differential in the normal directions. In our
case all these signs are positive, since the nonfixed
eigenvalues are either $-1$ or occur in complex conjugate
pairs on the unit circle. This gives
$\chi(D)=\chi(D^\Gamma)$. The equality between the total
Betti number of $D$ and its Euler characteristic follows from
Proposition~\ref{critical-manifolds}. Thus every fixed component has only even
homology over $\F_p$. For each prime we may choose the order of
$\Gamma$ sufficiently large that $D^\Gamma=D^{S^1}$, since a smooth
circle action on a compact manifold has only finitely many orbit
types by the slice theorem and compactness. Applying the same argument for each prime, we conclude
that the homology of each circle fixed component over
$\F_p$ vanishes in odd degrees for every prime $p$.
By the universal coefficient theorem, any $p$-torsion
in integral homology would contribute to homology over
$\F_p$ in two consecutive degrees, one of which is odd.
Moreover, any free summand in odd degree would give
nontrivial homology over every prime field in that degree.
Consequently, the integral homology of each fixed component
is free and concentrated in even degrees.
Since the first cohomology of each critical component
over $\Z_2$ vanishes, its negative bundle is orientable.
By the integral Thom isomorphism and the evenness of
the indices, the relative homology groups associated
with crossing a critical value are therefore free and
concentrated in even degrees. Starting below the minimum,
we see inductively that the long exact homology sequences
of successive sublevels reduce to short exact sequences,
which split since the relative groups are free. This
proves the assertion.
\end{proof}

\subsection{Finite shifts}
Besides the fixed point set of the circle action itself,
we will also need to study the fixed point sets of its
finite subgroups. To this end, let $N\geq2$ be an
integer and put $a=2\pi/N$. If a loop $\gamma$ is fixed
by $R_a$, then it is entirely determined by its restriction
$\eta$ to $[0,a]$. Indeed, setting $q=\eta(a)$, the remaining
arcs are obtained from $\eta$ by left translation by
successive powers of $q$. In particular, the loop condition
implies that $q^N=e$.

Since every element of $G$ is conjugate to an element of
a fixed maximal torus and the latter contains only finitely
many elements whose $N$-th power is $e$, the elements
satisfying $q^N=e$ form a finite union of conjugacy classes.
For each such conjugacy class, the set of loops fixed by
$R_a$ whose value at $a$ belongs to this class is therefore
both open and closed in the fixed point set of $R_a$.
We refer to each of these subsets as a sector.

By restricting a loop to its initial arc and, conversely,
reconstructing it by left translations as described above,
we obtain a diffeomorphism between each sector and the
space of paths from $e$ to the corresponding conjugacy
class parametrized on $[0,a]$. Moreover, by left invariance
of the metric, the energy of the loop is $N$ times the
energy of its initial arc.

\begin{proposition}\label{C2-Sektor}
Under the hypotheses of Proposition~\ref{orbit-perfection}, suppose
that $N=2^m$ for some $m\geq1$. Then the energy on
each sector is perfect Morse--Bott over $\Z_2$.
Moreover, each connected critical component contains
a stationary loop, has even index and has homology
over $\Z_2$ concentrated in even degrees.
\end{proposition}

\begin{proof}
A critical point of the restricted energy is a critical point
of the full energy by the averaging argument for the first
derivative (Palais' principle of symmetric criticality
\cite{Palais}). Indeed, let $\gamma$ be a critical point of
the restricted energy. By invariance of $E$ under the finite
group, its differential at $\gamma$ has the same value on
any tangent vector as on its average over the group.
Since the averaged vector is tangent to the fixed point set,
the differential vanishes on it and hence also on the
original vector. The converse follows by restriction.
Having identified the critical points, we apply the Hessian
argument from the proof of Proposition~\ref{orbit-perfection}
to the finite subgroup. It shows that the kernel of the
restricted Hessian is precisely the tangent space to
the fixed point set in the corresponding critical component
of the full energy. Thus the restricted energy is Morse--Bott.
By the argument following \eqref{smith} with $p=2$,
each connected component of this fixed point set has
homology over $\Z_2$ concentrated in even degrees and
hence positive Euler characteristic. Since the circle
is connected, it preserves each of these components.
If such a component contained no fixed point of the
circle action, the vector field generating the action
would be nowhere vanishing, contradicting the positivity
of its Euler characteristic. Thus each component contains
a loop which is a one-parameter subgroup and whose
generator is necessarily stationary.

At this circle fixed point, the fixed subspace of the
negative space under the entire circle has even dimension
by the proof of Proposition~\ref{orbit-perfection}.
Each of the remaining real rotation planes contributes
either two or zero dimensions to the fixed subspace
under the finite subgroup. Thus the restricted index
is even at this point and hence along the entire
connected critical component. To study the energy filtration on a sector, we equip
the based loop space with an invariant Hilbert metric
by averaging over the finite subgroup. Since the energy
is invariant under this subgroup, its gradient at a
fixed loop is tangent to the fixed point set and thus
coincides with the gradient of the restricted energy.
As each sector is closed in the loop space and the
norms induced by the original and the averaged Hilbert
metrics are uniformly equivalent on bounded energy
sublevels, the Palais--Smale condition for the full
energy also holds for its restriction to the sector.
We can therefore apply the usual Morse--Bott description
of the energy filtration to each path component of the
sector. Since the critical components have even index
and homology concentrated in even degrees over $\Z_2$,
the relative homology groups arising when crossing a
critical value are also concentrated in even degrees
by the Thom isomorphism. Starting with the empty
sublevel, we see inductively that the same holds for
all sublevels and that the long exact sequences in
homology split into short exact sequences. This proves
perfection over $\Z_2$.
\end{proof}

\begin{corollary}\label{DY}
Suppose $g$ is pointwise taut and let $\mathcal K$
be a conjugacy class of involutions. Then
\[
 d_g(e,\mathcal K)^2
 =\pi^2\min\{q_P(Y)\mid \exp_G(2\pi Y)=e\, \text{ and }\,
                              \exp_G(\pi Y)\in\mathcal K\}.
\]
\end{corollary}

\begin{proof}
Since $\mathcal K$ is compact, there exists a shortest
geodesic $\eta\colon[0,\pi]\to G$ from $e$ to a point
$q\in\mathcal K$. By varying its endpoint within
$\mathcal K$, we see from the first variation formula
that $\eta$ meets $\mathcal K$ orthogonally at $q$.
Differentiating the curve
$s\mapsto\exp_G(sZ)q\exp_G(-sZ)$ at $s=0$ and translating
the resulting tangent vector back to the identity by
left multiplication with $q^{-1}$ gives
$\Ad_{q^{-1}}Z-Z$. Thus the orthogonality condition
can be expressed as
\[
 Q(Pu(\pi),\Ad_{q^{-1}}Z-Z)=0
 \qquad\text{for all }Z\in\g,
\]
where $u(t)$ is the velocity of $\eta$ translated
back to the identity by left translation.
By the invariance of $Q$ under the adjoint action,
this implies that
\[
 \Ad_q Pu(\pi)=Pu(\pi).
\]
On the other hand, by \eqref{body} we have
$\Ad_q Pu(\pi)=Pu(0)$ and hence $u(\pi)=u(0)$.
Consequently, $\eta$ and its left translate by $q$
join smoothly to form a geodesic loop, since $q^2=e$.

By the identification of the sector corresponding to
$\mathcal K$ for $N=2$ with the space of paths from
$e$ to $\mathcal K$, its energy minima correspond
precisely to the constant speed minimizing geodesics
from $e$ to this class. Proposition~\ref{C2-Sektor}
therefore ensures that there is a minimizing geodesic
to $\mathcal K$ which extends to a stationary loop
$t\mapsto\exp_G(tY)$. In particular, we have
\[
 d_g(e,\mathcal K)=\pi\sqrt{q_P(Y)}.
\]
Conversely, every generator satisfying the conditions
in the assertion defines a path from $e$ to
$\mathcal K$ of the corresponding length.
This proves the equality.
\end{proof}

While the corollary concerns minimizing geodesics to
an entire conjugacy class, we will be interested in
minimizing geodesics to prescribed points of that class.
To study these geodesics in the proof of
Theorem~\ref{first-family}, we will return to the
doubling argument used in the proof of the corollary.

\subsection{Restriction to fixed points}
For later applications, it will be useful to know under
which conditions tautness is inherited by submanifolds.
In particular, we consider the connected components of
fixed point sets of compact groups of isometries.
We also study the behavior of tautness under Riemannian
coverings and products.

\begin{proposition}\label{VT}
Let $x$ be a taut point of a complete Riemannian manifold. Then $x$
is intrinsically taut in the component containing $x$ of the fixed
point set of any compact group of isometries fixing $x$. Moreover,
a lift of a taut point under a Riemannian covering is taut, and if
a point in a Riemannian product is taut, so is its projection to
either factor.
\end{proposition}

\begin{proof}
We use the characterization of tautness in terms of
the fibers of the Riemannian exponential map given in
\cite[Theorem~2.9]{Wiesendorf}. Since $x$ is taut, each
fiber of $\Exp_x$ is locally a smooth submanifold
whose tangent space at any of its points coincides
with the kernel of the differential of $\Exp_x$.
In each of the three cases we show that the
corresponding property is inherited by the intrinsic
exponential map, which in turn implies tautness
by the same characterization.

Let $K$ be a compact group of isometries fixing $x$
and let $S$ denote the connected component of its
fixed point set containing $x$. Any geodesic starting
at a point of $S$ with initial velocity tangent to $S$
is fixed by $K$, by uniqueness of the geodesic with
given initial data. Since the ambient manifold is
complete, this shows that $S$ is complete and totally
geodesic. In particular, its intrinsic exponential map
at $x$ is the restriction of $\Exp_x$ to $T_xS$.
For any $y\in S$, the action of $K$ on $T_xM$ preserves
the fiber of $\Exp_x$ over $y$, since both $x$ and $y$
are fixed by $K$. Moreover, the fixed vectors of this
action are precisely the vectors in $T_xS$.
Consequently, the fiber of the intrinsic exponential
map $\Exp_x^S$ over $y$ is exactly the fixed point
set of the action of $K$ on the ambient fiber.
In a neighborhood of any fixed vector $v$ we can
use an invariant Riemannian metric on the ambient
fiber and its exponential map to see that this
fixed point set is a smooth submanifold whose
tangent space at $v$ is
\[
 T_v((\Exp_x)^{-1}(y))\cap T_xS
 =\ker(d\Exp_x)_v\cap T_xS.
\]
Since $\Exp_x^S$ is the restriction of $\Exp_x$ to
$T_xS$, the latter space is precisely the kernel
of $(d\Exp_x^S)_v$. As this holds for every $y\in S$
and every preimage of $y$ under $\Exp_x^S$, the
assertion about fixed point sets follows.

Now let $\pi\colon\widetilde M\to M$ be a Riemannian
covering and let $\widetilde x$ be a lift of $x$.
Since $\pi$ is a local isometry, it maps geodesics
to geodesics and we have
\[
 \pi\circ\Exp_{\widetilde x}
 =\Exp_x\circ d\pi_{\widetilde x}.
\]
Within a fiber of $\Exp_x$, the endpoint of the
corresponding lifted geodesic depends continuously
on its initial velocity and takes values in a
discrete fiber of $\pi$. It is therefore locally
constant. Hence $d\pi_{\widetilde x}$ identifies
the fibers of $\Exp_{\widetilde x}$ locally with
those of $\Exp_x$. Moreover, differentiating the
above identity shows that this identification also
identifies the kernels of the differentials of the
two exponential maps. Thus $\widetilde x$ is taut.

Finally, suppose that $M=M_1\times M_2$ is a
Riemannian product and write $x=(x_1,x_2)$.
The exponential map at $x$ is given by the product
of the exponential maps of the two factors.
To study the fiber of $\Exp_{x_1}$ over a point
$y_1\in M_1$ near a preimage $v_1$, we consider
the fiber of $\Exp_x$ over $(y_1,x_2)$ near
$(v_1,0)$. Since $\Exp_{x_2}$ is a local
diffeomorphism near the zero vector, the latter
fiber is locally the product of the fiber of
$\Exp_{x_1}$ with the singleton $\{0\}$.
The same identification holds for the kernels
of their differentials. Hence $x_1$ is taut,
and the argument for the other factor is identical.
\end{proof}

\section{Extremal sets and three-dimensional ideals}\label{extrema}
For the proof of Theorem~\ref{midpoint-rigidity}, we will
need some consequences of perfection for the minimum and
maximum sets of a function on an adjoint orbit. We first
recall a general observation and then apply it to the
unit spheres of three-dimensional simple ideals.

\begin{lemma}\label{extremal-sets}
Let $f$ be a perfect Morse--Bott function over $\Z_2$ on a closed connected
manifold $M$ with $H_{\mathrm{odd}}(M;\Z_2)=0$. Then every critical component
has even index, even dimension and vanishing odd homology over $\Z_2$,
and is orientable. Moreover, the minimum and maximum sets are connected,
and for either of these sets $F$ the inclusion induces an injection
in homology and a surjection in cohomology over $\Z_2$.
\end{lemma}

\begin{proof}
Write $b_t$ for the Poincar\'e polynomial with coefficients in $\Z_2$.
In the equality
\[
 b_t(M)=\sum_C t^{\lambda_C} b_t(C)
\]
each connected critical manifold $C$ contributes in degree $\lambda_C$,
its index. Hence every $\lambda_C$ is even. The same equality then
implies the vanishing of the odd Betti numbers of $C$. Its top class
modulo two gives the assertion about the dimension, and the vanishing
of $H^1(C;\Z_2)$ implies orientability.

The constant term in this identity shows that there is
exactly one critical component of index zero. In
particular, the minimum set is connected. Since a
sublevel just above the minimum retracts onto this
critical component, the injectivity of its inclusion
in homology follows from perfection of the Morse--Bott
filtration. Indeed, as in the discussion in
Section~\ref{sec:energy}, perfection implies that every
sublevel inclusion induces an injection in homology
over the chosen coefficient field.

For the maximum we apply the same reasoning to $-f$. Poincar\'e
duality on $M$ and on its critical manifolds transforms the displayed
polynomial identity into the corresponding one for $-f$, whose
indices are $\dim M-\dim C-\lambda_C$. Hence $-f$ is again perfect.
Finally, over a field the restriction in cohomology is dual to the
inclusion in homology, which proves the assertion.
\end{proof}

\subsection{Three-dimensional ideals}

Another consequence of orbital perfection concerns the metric
on three-dimensional simple ideals. We will apply this
observation to the Lie algebras of fixed point groups of
isometries that we shall construct. Since such an ideal need
not be invariant under the metric operator, we consider
the restriction of the metric to the ideal rather than
assuming that $P$ defines an endomorphism of the ideal.

\begin{lemma}\label{ideal-compression}
Let $G$ be a compact connected Lie group with a pointwise taut left invariant metric.
Then for each three-dimensional simple ideal
$\mathfrak a$ of $\g$ there is an $a>0$ such that
\[
                 \Pi_{\mathfrak a}P|_{\mathfrak a}=aI,
\]
where the projection is orthogonal with respect to $Q$.
In particular, every such metric on $\SU(2)$ is biinvariant.
\end{lemma}

\begin{proof}
Since $\mathfrak a$ is an ideal and $G$ is connected,
the adjoint action of $G$ preserves $\mathfrak a$ and,
by invariance of $Q$, its unit sphere.
Moreover, since $\SU(2)$ is simply connected, the inclusion
$\su(2)\cong\mathfrak a\hookrightarrow\g$ integrates to a
homomorphism from $\SU(2)$ to $G$. Its image acts
transitively on the unit sphere of $\mathfrak a$ by
rotations, so this sphere is a single adjoint orbit.
Since every one-parameter subgroup of $\SU(2)$ is periodic,
the same holds for those generated by elements of
$\mathfrak a$. Hence, by Proposition~\ref{orbit-perfection},
the restriction of $q_P$ to this sphere is perfect
Morse--Bott over $\Z_2$.

Suppose that this restriction is not constant.
Since the homology of the sphere is concentrated in even
degrees, its minimum and maximum sets are both connected
by Lemma~\ref{extremal-sets}. Moreover, as $q_P$ is an
even function, both extremal sets are invariant under the
antipodal map. Thus neither can consist of a single point,
and both are closed manifolds of positive dimension.
In particular, both their zeroth and their top-dimensional
Betti numbers are nonzero over $\Z_2$. Since by perfection
the sum of the Betti numbers of the sphere equals the
sum of the Betti numbers of all critical manifolds,
it would have to be at least four. This contradicts
the fact that the sphere has only two nonzero Betti
numbers, both equal to one.
Consequently, $q_P$ is constant on the unit sphere of
$\mathfrak a$, and polarization proves the assertion.
\end{proof}

For $\SU(2)$, the roundness of the metric also follows from
the results of Terng and Thorbergsson
\cite[Corollary~6.12]{Terng} or Leitschkis
\cite[Theorem~3.1]{Leitschkis}.
The above argument has the additional advantage that it
applies to three-dimensional simple ideals in larger
Lie algebras and describes the metric with respect to the
given group structure. In this more general setting,
however, the lemma determines only the restriction of
the metric to the ideal. Whether the metric operator $P$
preserves the ideal depends on the mixed terms.

\section{The return along a family of stationary geodesics}\label{stationaryreturn}

So far, we have obtained restrictions on the metric
operator by studying the energy on adjoint orbits.
Further information can be obtained from the geodesic
flow by considering connected families of closed
geodesics with a common period. By the Morse--Bott
property of the energy, the nullity is constant along
such a family for each fixed iterate. We will use
this observation to restrict the spectrum of the
differential of the geodesic flow and then derive
consequences both for the indices at prescribed
frequencies and for the variation of frequencies
along the family.

\subsection{Based nullities and the full return map}

Let $G$ be compact and connected with a left invariant metric
given by $P$ relative to $Q$. Recall from \eqref{body} that the
left-trivialized velocity satisfies $\dot u=f(u)$, where
\[
 f(Y)=P^{-1}[PY,Y].
\]
For a stationary vector $X$, that is, one satisfying $[PX,X]=0$,
the corresponding geodesic is $\gamma_X(t)=\exp_G(tX)$. Suppose
that $\exp_G(lX)=e$ for some $l>0$. Then $(e,X)$ is a fixed point
of the time $l$ geodesic flow on $TG$. We denote the differential
of this flow at $(e,X)$ by $S_X$ and refer to it as the return map.
It acts on variations of both the initial position and the initial
velocity. On the other hand, let $\nu_T(X)$ be the nullity of the
energy along $\gamma_X|_{[0,T]}$ with both endpoints fixed, or
equivalently the dimension of the kernel of the differential at
$X$ of $Y\mapsto\Exp_e^g(TY)$.

Our first task is to relate the nullities controlled by pointwise
tautness to the return map. The conservation law for the spatial
momentum shows that if a variation with fixed initial position also
has fixed terminal position after a full period, then its velocity
variation returns as well. Left translations then account for the
remaining fixed vectors of the return map. By applying this to all
iterates we obtain information about the roots of unity in the
return spectrum.

\begin{proposition}\label{iterates}
Let $D$ be a nonempty connected set of stationary vectors $X$ with
$\exp_G(lX)=e$ for a common $l>0$. Suppose that for each positive
integer $j$ the full based nullity $\nu_{jl}(X)$ is constant on $D$.
Then only finitely many roots of unity occur in
$\bigcup_{X\in D}\operatorname{spec}(S_X)$, and each has constant
geometric multiplicity on $D$. In particular, this union contains
no nontrivial arc of the unit circle.

If the metric is pointwise taut, the assumption on the
nullity is satisfied for every such family $D$.
\end{proposition}

\begin{proof}
In the left trivialization $TG=G\times\g$, changing the initial
position from $e$ to $a$ replaces $\gamma_X$ by $a\gamma_X$ and
leaves the left-trivialized velocity unchanged. At time $l$ this
geodesic has returned to $(a,X)$. On the other hand, linearizing
$\dot u=f(u)$ at the constant solution $u=X$ gives
$\delta\dot u=df_X(\delta u)$, independently of the variation of
the initial position. Thus the solution map of this linear equation
at time $l$ is $\exp(l\,df_X)$, and the differential of the full
geodesic flow has the form
\begin{equation}\label{returnflow}
 S_X=\begin{pmatrix} I & *\\ 0 & \exp(l\,df_X)\end{pmatrix}.
\end{equation}
In subsequent computations it will often be convenient to represent
the velocity equation in terms of the momentum $Pu$. Differentiating
$Pf(Y)=[PY,Y]$ at $X$ gives $P\,df_X(Y)=[PY,X]+[PX,Y]$.
Consequently the corresponding linear operator on momentum
variations is
\[
 H_X:=P\,df_X P^{-1}=\ad_{PX}P^{-1}-\ad_X.
\]
Since $(e,X)$ returns to itself after time $l$, the differential of
the flow after $j$ periods is $S_X^j$.

A vector fixed by $S_X^j$ determines a Jacobi field with equal
initial and terminal position variations. Infinitesimal left
translations of $\gamma_X$ themselves give fixed vectors, as seen
from \eqref{returnflow}. By subtracting the translation with the
same initial value as the given Jacobi field, we obtain a Jacobi
field vanishing at $0$ and $jl$.

Conversely, let a Jacobi field along $\gamma_X$ vanish at these
two times. Differentiating the conservation law
\[
 \Ad_{\gamma(t)}Pu(t)=\Ad_{\gamma(0)}Pu(0)
\]
in the corresponding geodesic variation at $t=jl$, the derivatives
of the adjoint actions coming from the position variations are zero.
Since the reference geodesic has both endpoints at $e$, we obtain
$P\delta u(jl)=P\delta u(0)$. Thus the entire initial variation,
including its velocity, is fixed by $S_X^j$.

The space of infinitesimal left translations has dimension
$\dim G$ and intersects the space of based Jacobi fields trivially,
since a translation vanishing at the initial point is zero.
Consequently the real dimension of $\ker(S_X^j-I)$ is
$\dim G+\nu_{jl}(X)$. On complexifying this kernel, the restriction
of $S_X$ satisfies the polynomial $z^j-1$, which has simple roots.
It is therefore diagonalizable on the kernel, with eigenspaces
precisely those of $S_X$ corresponding to $j$-th roots of unity.
We have shown that
\begin{equation}\label{returnnullities}
 \dim G+\nu_{jl}(X)
 =\dim_{\R}\ker(S_X^j-I)
 =\sum_{\zeta^j=1}\dim_{\mathbb{C}}\ker(S_X-\zeta I).
\end{equation}
The sum uses geometric multiplicities, not algebraic multiplicities
of the eigenvalues on the full tangent space. This is the decomposition
by roots of unity familiar from the periodic iteration formula
\cite[\S5]{Oancea}, together with the relation between periodic and
based variations proved above.

For a fixed $j$, the dimension of each eigenspace with $\zeta^j=1$
is upper semicontinuous in $X$, since the rank of the continuous
family of matrices $S_X-\zeta I$ is lower semicontinuous. Their
sum is constant by \eqref{returnnullities} and the hypothesis.
At any given point of $D$ we can choose a neighborhood in
which none of the finitely many summands exceeds its value
at that point, by upper semicontinuity. Since the sum cannot
decrease, none of them can decrease either. Hence all
summands are locally constant and so constant on $D$.
Applying the argument to every $j$ shows that the geometric
multiplicity of each root of unity is constant on $D$. In particular,
every root of unity occurring anywhere on $D$ occurs at any one
chosen vector of $D$.
As there are only finitely many such eigenvalues, the assertion about
arcs follows from density of the roots of unity on the circle.

For a pointwise taut metric and fixed $j$, the geodesics on $[0,jl]$
in this family form a connected subset of the critical set of the
based energy. By Proposition~\ref{critical-manifolds}, they lie in one
critical component, on which the nullity is constant
and equals the dimension of that component. Both the
critical component and its dimension may depend on $j$.
\end{proof}

\begin{remark}\label{return-remark}
The preceding proposition controls only the geometric
multiplicities of the roots of unity. Even for symplectic maps
these need not determine the algebraic multiplicities.
The identity of a two-dimensional space and the matrix
$\left(\begin{smallmatrix}1&1\\0&1\end{smallmatrix}\right)$ have the same
characteristic polynomial and different fixed space dimensions.
In the other direction, the direct sum of two such Jordan blocks
and $I_2\oplus R_\theta$, with $R_\theta$ a rotation through an
irrational multiple of $\pi$, both have a two-dimensional fixed
space for every positive power. The algebraic multiplicities of
$1$ are four and two, respectively.

Even in a connected family all the fixed space dimensions can stay
constant while an algebraic multiplicity changes. In canonical coordinates
$(q_1,q_2,p_1,p_2)$ the quadratic Hamiltonian
$q_2p_1+p_2^2/2-t^2q_2^2/2$ gives the matrix
\[
 A_t=\begin{pmatrix}
 0&1&0&0\\0&0&0&1\\0&0&0&0\\0&t^2&-1&0
 \end{pmatrix}.
\]
It has characteristic polynomial $z^2(z^2-t^2)$ and kernel the
first coordinate axis for every real $t$. For $j\geq1$ the entire
function $\phi_j(z)=(\exp(jz)-1)/z$, with $\phi_j(0)=j$, is nonzero
on this real spectrum. Hence
$\exp(jA_t)-I=A_t\phi_j(A_t)$ has the same kernel for all $t$.
At $t=0$ the algebraic multiplicity of $1$ in $\exp(A_t)$ increases
from two to four. This example concerns a linear Hamiltonian system and does not
require a realization as a geodesic flow.
\end{remark}

\subsection{A comparison at fixed frequency}\label{freq}

If $H_X$ has an eigenvalue $\ii\sigma$, then the velocity block
in \eqref{returnflow} has eigenvalue $\exp(\ii l\sigma)$.
However, frequencies differing by an integer multiple
of $2\pi/l$ give rise to the same eigenvalue of the
return map.
Nevertheless, Proposition~\ref{iterates} will allow us
to find a dense set of frequencies at which no $H_X$ in the family
has the corresponding imaginary eigenvalue. The reason is that
frequencies with rational $l\sigma/(2\pi)$ give roots of unity.
To compare the linearized equations at these frequencies, we
introduce a family of Hermitian operators.

On $\g_\mathbb{C}$ with the Hermitian inner product induced by $Q$, let
\[
 K=-\ii\ad_X\qquad\text{and}\qquad J=-\ii\ad_{PX}.
\]
The invariance of $Q$ makes the adjoint operators skew-adjoint,
so $K$ and $J$ are Hermitian. Since $[PX,X]=0$, the corresponding
adjoint operators commute, and hence so do $K$ and $J$. For real $\sigma$ with $K+\sigma I$ invertible set
\begin{equation}\label{returnpencil}
 F_X(\sigma)=P-J(K+\sigma I)^{-1}.
\end{equation}
This is Hermitian because $J$ and $(K+\sigma I)^{-1}$
commute and are Hermitian. Write $n_X(\sigma)$ for the number
of its negative eigenvalues counted with multiplicity.
The negative index of a continuous family of nonsingular Hermitian
forms is locally constant, since an eigenvalue cannot change sign
without passing through zero. Thus at any frequency at which
$F_X(\sigma)$ is defined and nonsingular for every $X\in D$, the
index is constant by connectedness. We use this to compare its
one-sided limits at arbitrary frequencies.

\begin{proposition}\label{one-sided}
Under the hypotheses of Proposition~\ref{iterates}, the one-sided limits of
$n_X$ exist at every real $\sigma_0$ and, for all $X,Y\in D$, satisfy
\[
 n_X(\sigma_0-)=n_Y(\sigma_0-)
 \qquad\text{and}\qquad
 n_X(\sigma_0+)=n_Y(\sigma_0+).
\]
Moreover, there is a dense set of real test frequencies at which $F_X$ is defined
and invertible for every $X\in D$ and $n_X$ is constant on $D$.
If the two one-sided indices differ, then $F_X(\sigma_0)$ is singular
at every $X\in D$ for which $K+\sigma_0 I$ is invertible.
\end{proposition}

\begin{proof}
Where \eqref{returnpencil} is defined, commutativity of $K$ and $J$
gives
\[
 F_X(\sigma)v=0
 \quad\Longleftrightarrow\quad
 (K+\sigma I)Pv=Jv
 \quad\Longleftrightarrow\quad
 H_X Pv=\ii\sigma Pv .
\]
Thus singularity of $F_X(\sigma)$ forces $\exp(\ii l\sigma)$
to occur in the return spectrum. We must also exclude the points
where $F_X(\sigma)$ is undefined. Since $\exp_G(lX)=e$, we have
$\exp(l\ad_X)=I$ and the eigenvalues of $K$ belong to
$(2\pi/l)\Z$. Now choose $\sigma$ with $l\sigma/(2\pi)$ rational,
outside this lattice and such that $\exp(\ii l\sigma)$ is not one
of the finitely many roots of unity in Proposition~\ref{iterates}.
The exclusions remove only finitely many congruence classes modulo
$2\pi/l$, so the remaining test frequencies are dense in $\R$.
At each of them $F_X(\sigma)$ is defined and invertible for every
$X\in D$, and its negative index is constant on $D$. In particular,
for a period $l=2\pi m$ with $m$ a positive integer the tests can be
chosen rational, avoiding the lattice $m^{-1}\Z$ and the excluded
return phases.

It remains to pass from the dense set of test frequencies to the
one-sided limits at an arbitrary frequency. For each fixed $X$,
the determinant of $F_X$ is a rational function
of $\sigma$ with limit $\det P>0$ at infinity. Away from the finite
set of weights of $-K$ and the finitely many zeros of this function,
the index is locally constant. After fixing $X,Y$ we can therefore
choose a sufficiently short interval on either side of $\sigma_0$
on which each of their two indices is constant. A common test
frequency in each interval proves the claimed equalities. In particular, this choice requires no uniform interval for the
entire family. On the other hand, at a point where $K+\sigma_0 I$ and $F_X(\sigma_0)$ are both
invertible, continuity would give equal indices on both sides.
\end{proof}

Note that Proposition~\ref{one-sided} compares the indices on either side
of a frequency and does not assign a value to $F_X$ where it is
undefined. Nor can one infer singularity at a prescribed frequency
merely from the occurrence of its phase in the return map. For instance,
if $P=I$ and $l=2\pi$, then $H_X=0$ and the phase $1$ occurs. But
$F_X(\sigma)=\sigma(K+\sigma I)^{-1}$ is invertible at every nonzero
integer outside the finite weight set of $-K$.

\subsection{The index form at integer frequencies}

In the preceding subsection we excluded
frequencies at which $K+\sigma I$ is not
invertible, since the operator $F_X(\sigma)$
is not defined at such frequencies. For a
stationary geodesic with period $2\pi$, these
exceptional frequencies are integers.
To obtain information at these frequencies,
we now consider the second variation of the
energy on the free loop space. Since the
geodesic is stationary, the corresponding
index form has constant coefficients in the
left trivialization. This allows us to study
its restriction to each Fourier mode separately.

The kernel of the periodic index form can
be described in terms of infinitesimal left
translations and Jacobi fields vanishing at
both endpoints. If the latter are all obtained
by conjugation, we can determine the kernel
in each nonzero Fourier mode explicitly.
We will use this observation to obtain a
nonsingular operator on the orthogonal
complement of these known null directions,
without assuming that $P$ preserves the
eigenspaces of $K$.

\begin{lemma}\label{fourier-compression}
Let $X$ be stationary with $\exp_G(2\pi X)=e$
and suppose that the space of Jacobi fields
vanishing at $0$ and $2\pi$ along $\gamma_X$
is spanned by the variational fields obtained
by conjugating $\gamma_X$. For each
$j\in\Z\setminus\{0\}$, put
\[
 D_j=\ker(K+jI)
 \qquad\text{and}\qquad
 L_j=(K+jI)|_{D_j^\perp}.
\]
Then the operator
\begin{equation}\label{returnregular}
 \Pi_{D_j^\perp} P|_{D_j^\perp}
       -J|_{D_j^\perp} L_j^{-1}
\end{equation}
on $D_j^\perp$ is invertible. In particular,
if $K+jI$ is invertible, this operator
coincides with $F_X(j)$.
\end{lemma}

\begin{proof}
We first express the index form on the free
loop space in the left trivialization.
Let $v(t)$ be a smooth periodic field with
values in $\g$ and consider the variation
given by
\[
 \gamma_s(t)=\gamma_X(t)\exp_G(sv(t)).
\]
Denote its left-trivialized velocity by $u_s$
and put $Dv=\dot v+[X,v]$.
Since $\gamma_X(t)=\exp_G(tX)$, differentiating
the product defining $\gamma_s$ and translating
the resulting tangent vector back to the
identity gives
\[
 u_s=\Ad_{\exp_G(-sv)}X+
 \int_0^1\Ad_{\exp_G(-rsv)}s\dot v\,\dd r .
\]
Expanding both terms in powers of $s$ yields
\[
 u_s=X+s Dv+\frac{s^2}{2}[Dv,v]+O(s^3).
\]
Differentiating the energy of $\gamma_s$
twice with respect to $s$ at $s=0$, we
therefore obtain the index form
\begin{align*}
 I_X(v,v)
 &=\int_0^{2\pi}
 \big\{Q(PDv,Dv)+Q(PX,[Dv,v])\big\}\dd t\\
 &=\int_0^{2\pi}
 \big\{Q(PDv,Dv)+Q(\ad_{PX}Dv,v)\big\}\dd t,
\end{align*}
where the last equality follows from the
$\Ad(G)$-invariance of $Q$.
By polarization, the above expression defines
a continuous bilinear form on the space of
periodic $H^1$ fields. To study this form on
the individual Fourier modes, we complexify
the space of fields and consider the Hermitian
extension of $I_X$.
Since the coefficients of $D$ and $\ad_{PX}$
are independent of $t$, both operators
preserve the Fourier modes. Together with
the orthogonality of the functions
$e^{\ii jt}$ on $[0,2\pi]$, this implies
that distinct Fourier modes are also
orthogonal with respect to $I_X$.

For a field of the form $v(t)=e^{\ii jt}b$
with $b\in\g_\mathbb{C}$, we have
\[
 Dv(t)=e^{\ii jt}\ii(K+jI)b,
\]
since $\ad_X=\ii K$. Similarly, as
$\ad_{PX}=\ii J$, we obtain
\[
 \ad_{PX}Dv(t)=-e^{\ii jt}J(K+jI)b.
\]
Substituting these identities into the index
form and using the fact that $K$ and $J$
commute, we see that its restriction to
the $j$-th Fourier mode is represented,
up to the positive factor $2\pi$, by the
Hermitian operator
\begin{equation}\label{returnmode}
 M_X(j)=(K+jI)P(K+jI)-(K+jI)J.
\end{equation}
To determine the kernel of $M_X(j)$, we
first describe the kernel of the index
form on the entire free loop space.
For this we use the same decomposition
of variational fields as in the proof
of Proposition~\ref{iterates}.
Since left translations are isometries,
they transform $\gamma_X$ into a family
of critical points of the energy on the
free loop space. The corresponding
variational fields therefore belong
to the kernel of the periodic index
form. In the left trivialization, these
fields are given by
\[
 v_a(t)=e^{-t\ad_X}a
\]
for $a\in\g$.
Given any periodic field $v$, we can
subtract the field $v_a$ with $a=v(0)$.
Since $v$ and $v_a$ are periodic, their
difference vanishes at both endpoints.
In this way, the space of periodic
fields is written as the direct sum of
the fields arising from left translations
and the fields vanishing at both endpoints.
On the second summand, the restriction
of the periodic index form is precisely
the index form for variations with fixed
endpoints. Moreover, since the first
summand belongs to the kernel of the
periodic index form, a field in the
second summand belongs to this kernel
if and only if it belongs to the kernel
of the restricted index form.
Consequently, the kernel of the periodic
index form is the direct sum of the
fields arising from left translations
and the Jacobi fields vanishing at both
endpoints.

By hypothesis, every Jacobi field
vanishing at both endpoints is a
linear combination of variational
fields obtained by conjugating
$\gamma_X$. Differentiating the
variation
\[
 \exp_G(sa)\gamma_X(t)\exp_G(-sa)
\]
with respect to $s$ at $s=0$ and
translating the resulting vector back
to the identity gives the field
\[
 e^{-t\ad_X}a-a.
\]
Thus both types of fields generating
the periodic kernel are expressed
in terms of $e^{-t\ad_X}a$ and
constant fields. Since $\ad_X=\ii K$,
the coefficient of $e^{\ii jt}$ in
$e^{-t\ad_X}a$ is precisely the
orthogonal projection of $a$ onto
$D_j=\ker(K+jI)$. The additional
constant term in the conjugation
fields contributes only to the
zeroth Fourier mode.
It follows that, after complexification,
the Fourier coefficient of any field
in the kernel of the periodic index
form belongs to $D_j$ whenever
$j\ne0$.
On the other hand, since $J$ commutes
with $K$, the expression in
\eqref{returnmode} vanishes on $D_j$.
Thus $D_j$ is contained in the kernel
of $M_X(j)$.

Conversely, if $b$ belongs to the
kernel of $M_X(j)$, then the field
$e^{\ii jt}b$ pairs to zero with every
field in the $j$-th Fourier mode.
Since distinct Fourier modes are
orthogonal with respect to the index
form, it also pairs to zero with
all other Fourier modes and hence,
by continuity, with every periodic
$H^1$ field in the complexified
space. By our description of the
periodic kernel, we must therefore
have $b\in D_j$.
We conclude that
\[
 \ker M_X(j)=D_j
 \qquad\text{for every }j\ne0.
\]

Since $M_X(j)$ is Hermitian and its
kernel is precisely $D_j$, it preserves
$D_j^\perp$ and its restriction to this
subspace is invertible.
Moreover, $D_j$ and its orthogonal
complement are preserved by both
$K$ and $J$, since these operators
are commuting Hermitian operators.
In particular, the restriction
$L_j$ of $K+jI$ to $D_j^\perp$
is invertible.
Using \eqref{returnmode}, we can
therefore express the restriction
of $M_X(j)$ to $D_j^\perp$ as
\[
 L_j\left(
 \Pi_{D_j^\perp}P|_{D_j^\perp}
 -J|_{D_j^\perp}L_j^{-1}
 \right)L_j.
\]
Since both this restriction and
$L_j$ are invertible, the operator
in parentheses must be invertible
as well. This proves the assertion.
Notice that the argument only
involves the compression of $P$
to $D_j^\perp$ and does not require
$P$ to preserve this subspace.
\end{proof}

\subsection{A varying frequency in a quaternionic two-plane}

There is also a direct way to use Proposition~\ref{iterates}.
We shall construct a family of
stationary vectors in a quaternionic subalgebra and find a real
two-dimensional invariant space of the linearized velocity equation
on which the eigenvalues vary. For this it is not necessary to
determine the remaining eigenvalues or to identify the entire based
kernel with conjugation fields.

Let $\mathfrak s\subseteq\g$ be a subalgebra identified with $\spp(2)$
and take the orthogonal complement with respect to $Q$. In the
quaternionic matrix description let $L=\diag(\alpha,\beta)$
with $\alpha,\beta>0$, and define $C$ by
\[
 C Y=\tfrac12(LY+YL).
\]
Write $c=\tfrac12(\alpha+\beta)$. Thus $C$ acts by $\alpha$ and $\beta$ on the two diagonal copies of
$\spp(1)$ and by their arithmetic mean $c$ on the off-diagonal space
\[
 \left\{Y_z=\begin{pmatrix}0&z\\-\bar z&0\end{pmatrix}
       \ \middle|\ z\in\HH\right\}.
\]
Here the norm and inner product on $\HH$ are the usual
Euclidean ones.

\begin{proposition}\label{quaternionic-return}
Suppose that for every $Y\in\mathfrak s$ we have
\begin{equation}\label{returninner}
 PY=CY+TY
 \quad\text{with}\quad
 TY\in\mathfrak s^\perp\quad\text{and}\quad [TY,\mathfrak s]=0 .
\end{equation}
Assume further that there is a real two-plane $H\subset\HH$
such that $TY_z=0$ for every $z\in H$.
Given an orthonormal basis $u,v$ of $H$, put $p=v\bar u$ and
$q=\bar u v$. For a unit vector $w\in H^\perp$ and $0\leq t\leq1$,
consider the arc
\begin{equation}\label{returnarc}
 X_t=\begin{pmatrix}
 tp & \sqrt{1-t^2}\,w\\
 -\sqrt{1-t^2}\,\bar w & tq
 \end{pmatrix}.
\end{equation}
If $\exp_G(2\pi X_t)=e$ on this arc and $\nu_{2\pi j}(X_t)$ is
constant in $t$ for each positive integer $j$, then $\alpha=\beta$.
\end{proposition}

\begin{proof}
Both $p$ and $q$ are imaginary unit quaternions. Left multiplication
by $\bar u$ identifies $H$ with $\operatorname{span}_{\R}\{1,q\}$.
In these coordinates the relation $pz=zq$ is commutation of
$\bar u z$ with $q$. On the orthogonal complement the corresponding
quaternions are imaginary and perpendicular to $q$, so they
anticommute with $q$. Thus
\[
 pz=zq\quad\text{for }z\in H
 \qquad\text{and}\qquad pz=-zq\quad\text{for }z\in H^\perp.
\]
Taking $z=w$ in the second relation shows that the off-diagonal
entries of $X_t^2$ vanish. The diagonal entries equal $-1$, since
$p^2=q^2=-1$ and $|w|=1$. Thus $X_t^2=-I$. By
\eqref{returninner},
\[
 [PY,Y]=[CY,Y]=\tfrac12[L,Y^2]
 \qquad\text{for all }Y\in\mathfrak s,
\]
and the arc consists of stationary vectors.

To apply the return spectrum obstruction, we now determine
the action of the linearized Euler--Arnold equation on the
two real directions selected by $H$. Although the metric
operator need not preserve $\mathfrak s$ as a whole,
the assumption $TY_z=0$ on $H$ makes the span of the $Y_z$ with
$z\in H$ invariant under $P$ and allows us to compute the
linearization on this space alone.
Differentiate the last identity at $X_t$ in the direction $Y_z$
for $z\in H$. The upper off-diagonal entry of $X_tY_z+Y_zX_t$ is
$t(pz+zq)$, and the commutator with $L$ has zero diagonal entries.
Consequently
\begin{align*}
 P\,df_{X_t}(Y_z)
 &=[PY_z,X_t]+[PX_t,Y_z]\\
 &=\tfrac12[L,X_tY_z+Y_zX_t]
   =Y_{(\alpha-\beta)t(pz+zq)/2}
   =Y_{(\alpha-\beta)t pz}.
\end{align*}
Left multiplication by $p$ preserves $H$, taking $u$ to $v$ and
$v$ to $-u$. The assumption $TY_z=0$ gives $PY_z=cY_z$ on this
plane as an equality in $\g$. We may therefore apply $P^{-1}$ to
the last display by multiplying by $1/c$ on its right hand side.
It follows that $df_{X_t}$ preserves the real plane of the $Y_z$
with $z\in H$ and has there the two eigenvalues
\begin{equation}\label{returnmoving}
 \pm\ii\,(\alpha-\beta)t/c .
\end{equation}
If $\alpha\ne\beta$, their exponentials after time $2\pi$ describe
a nontrivial arc in the spectrum of the full return map by
\eqref{returnflow}. This contradicts Proposition~\ref{iterates}.
\end{proof}

\subsection{A return test on two quaternionic lines}

A consequence of the preceding return spectrum obstruction
for quaternionic subalgebras will be useful at several stages
of our proofs. The following lemma allows us to compare the
metric on two quaternionic lines without assuming that the
metric operator preserves the entire subalgebra generated
by them.

\begin{lemma}\label{plane-return}
Let $G$ be compact and connected and let $g$ be a pointwise taut left invariant metric. Suppose
that a Lie subalgebra $\mathfrak l\subset\g$ is identified
with $\spp(2)$ and that there are positive real numbers
$\alpha,\beta$ such that, setting $L:=\diag(\alpha,\beta)$,
we have
\[
  PY=\tfrac12(LY+YL)+T'Y
\]
for every $Y\in\mathfrak l$, where $T'Y$ is orthogonal
to $\mathfrak l$ and centralizes $\mathfrak l$.
For $z\in\HH$ write
\[
 Y_z=\begin{pmatrix}0&z\\-\bar z&0\end{pmatrix}.
\]
If there is a real two-plane $H\subset\HH$ such that
$T'Y_z=0$ for every $z\in H$, then $\alpha=\beta$.
\end{lemma}

\begin{proof}
Consider the arc of stationary vectors $X_t$ defined
in \eqref{returnarc} using the plane $H$. As shown in
the proof of Proposition~\ref{quaternionic-return},
under the algebraic hypotheses of the present lemma
these vectors satisfy $X_t^2=-I$ in the quaternionic
matrix representation. It remains to verify the two
additional hypotheses of that proposition concerning
periodicity and nullity.

Since $\Sp(2)$ is simply connected, the inclusion of
$\mathfrak l$ into $\g$ integrates to a homomorphism
from $\Sp(2)$ to $G$. Together with $X_t^2=-I$,
this gives $\exp_G(2\pi X_t)=e$ for every $t$.
Since the metric is pointwise taut and the arc is
connected, the last assertion of Proposition~\ref{iterates}
implies that $\nu_{2\pi j}(X_t)$ is constant along the
arc for each positive integer $j$. We can therefore
apply Proposition~\ref{quaternionic-return} to conclude
that $\alpha=\beta$.
\end{proof}

\section{The first positive critical value}\label{firstval}

Having gathered the preliminary results needed for both
main theorems, we now turn to the proof of
Theorem~\ref{first-family}, beginning with the comparison
of the first critical manifolds of the two metrics.

Throughout this and the following two sections, we assume
that $G$ is compact and simply connected with simple Lie
algebra and that $g$ is a pointwise taut left invariant
metric. We compare the energies of $g$ and $Q$ on the same
space $\Omega G$ of based loops of period $2\pi$.
Recall from Section~\ref{sec:orbit} that the fixed loops
of the rebasing action are precisely the one-parameter
subgroups $\gamma_X(t)=\exp_G(tX)$ with
$\exp_G(2\pi X)=e$. They are all critical for $Q$,
whereas for $g$ they are critical precisely when
$[PX,X]=0$.

By Proposition~\ref{critical-manifolds}, each critical
component is compact and has homology concentrated in
even degrees, so its Euler characteristic is positive.
As shown in Section~\ref{sec:orbit}, the circle preserves
each component and acts smoothly on it. The vector field
generating the action must therefore have a zero on
each critical component. Consequently, every such component
contains a fixed point of the circle action and hence a
loop of the form $\gamma_X(t)=\exp_G(tX)$.

We will show that every critical loop at the first
positive critical value is of this form. As a first step, we determine
the number and the indices of the critical components
at this level. Although perfection of the energy
and the fact that $H_2(\Omega G;\Z)\cong\Z$ imply
that there is precisely one critical component of
index two, this does not yet ensure that it occurs
on the first positive critical level or that there
are no other components at that level. To overcome
this difficulty, we construct an equivariant cohomology
class of degree two which vanishes on the constant
loop but restricts nontrivially to every other fixed
point of the circle action.

\subsection{A class on the based loop space}\label{class}

We construct the class on the whole based loop space,
independently of either metric. This will allow us to
use the same class later to compare the negative
bundles of the first critical manifolds for $g$ and
$Q$. The idea of the construction is to use a unitary
representation of $G$ to associate with each based
loop a complex vector bundle over the two-sphere.
By considering the entire family of these bundles
over the loop space, we obtain the desired class
from an equivariant Chern class.

Let $\rho$ be a unitary representation of $G$ on
$\mathbb{C}^N$ with injective differential. For instance,
we can take the complexified adjoint representation,
which is unitary with respect to the Hermitian inner
product induced by $Q$ and has injective differential
since $\g$ has trivial center.
The differential of the character $\det\rho$ is given
by $X\mapsto\tr(d\rho(X))$. Since the trace of a matrix
commutator vanishes and $\g=[\g,\g]$, this differential
is identically zero. By connectedness of $G$, the
character is therefore trivial, so that $\det\rho=1$.

For each based loop $\gamma$, the representation $\rho$
gives us a loop $\rho\circ\gamma$ in $\SU(N)$, which we
use to construct a complex vector bundle over $S^2$.
To this end, we regard $S^2$ as the union of its northern
and southern hemispheres, take a trivial vector bundle
with fiber $\mathbb C^N$ over each hemisphere, and glue
the two bundles along the equator using the loop
$\rho\circ\gamma$.
Rather than carrying out this construction separately
for each loop, we let $\gamma$ vary over the whole based
loop space. We thus take trivial vector bundles over
the products of the two hemispheres with $\Omega G$ and
identify their fibers over each point $(t,\gamma)$ of
the product of the equator with $\Omega G$ by
\begin{equation}\label{first-transition}
 v_N=\rho(\gamma(t))v_S,
\end{equation}
where $t\in\R/2\pi\Z$ parametrizes the equator and
the subscripts refer to the northern and southern
hemispheres. In this way we obtain a complex vector
bundle over $S^2\times\Omega G$ whose restriction
to $S^2\times\{\gamma\}$ is precisely the bundle
associated with $\gamma$ by the above construction.

We now endow this vector bundle with an equivariant
structure for the circle action. On the sphere we let
the circle act by rotations about the axis through the
two poles, so that $s$ acts on the equator by
$t\mapsto t-s$. Together with the action $R_s$ on
the based loop space, this gives a diagonal action
on $S^2\times\Omega G$. To lift this action to the
vector bundle, we need to define an action on the
vector coordinates which is compatible with the
identification in \eqref{first-transition}. Since
\[
 (R_s\gamma)(t-s)=\gamma(s)^{-1}\gamma(t),
\]
we can achieve this by letting $s$ act on the vector
coordinates over the two hemispheres by
\[
 v_N\longmapsto\rho(\gamma(s))^{-1}v_N
 \qquad\text{and}\qquad
 v_S\longmapsto v_S.
\]
These transformations respect the identification
in \eqref{first-transition} and therefore give
well-defined maps on the total space of the bundle.
Moreover, the identity
\[
 \gamma(s)(R_s\gamma)(s')=\gamma(s+s')
\]
ensures that the group law holds over the northern
hemisphere, while over the southern hemisphere it
holds trivially on the vector coordinates. Note that
the sphere and loop coordinates transform over both
hemispheres.
We have thus obtained a circle action on the total
space which covers the diagonal action on
$S^2\times\Omega G$ and acts linearly on the fibers.
In particular, the fiber over any fixed point of the
base carries a representation of the circle.

For the subsequent calculations, we orient the sphere
so that the tangent weights at the north and south
poles are $-1$ and $1$, respectively, and write
$u\in H^2(BS^1;\Z)$ for the first Chern class of the
character of weight one.
Denote the resulting equivariant vector bundle by $V$.
To define its equivariant Chern classes, we use the
Borel construction. Recall that for a space $M$ with
a circle action, its equivariant cohomology is the
ordinary cohomology of the space
\[
 M_{S^1}=ES^1\times_{S^1}M,
\]
where $ES^1$ is a contractible space with a free
circle action. Applying this construction to the
equivariant vector bundle $V$, we obtain a complex
vector bundle over $(S^2\times\Omega G)_{S^1}$.
Its ordinary Chern classes are, by definition,
the equivariant Chern classes of $V$.
Since the rotations of the sphere preserve its
orientation, the projection
\[
 (S^2\times\Omega G)_{S^1}
 \longrightarrow (\Omega G)_{S^1}
\]
is an oriented sphere bundle. By integrating the
equivariant Chern classes of $V$ along its
two-dimensional fibers, we obtain the classes
\[
 a_j=\int_{S^2}c_{2j}^{S^1}(V)
     \in H^{4j-2}_{S^1}(\Omega G;\Z).
\]
We put $a=a_1$ and $b=a_2$ and denote by $a_0$ and
$b_0$ the corresponding ordinary classes obtained by
forgetting the circle action. These can equivalently
be obtained by integrating the ordinary Chern classes
of $V$ along the fibers of the projection
$S^2\times\Omega G\to\Omega G$.
While in this paper we only need the degree two
classes $a$ and $a_0$, the classes $b$ and $b_0$
will also be used in the companion paper \cite{Classification} to study
critical manifolds at higher energy levels.
Note that the vanishing of a Chern class on every
individual sphere $S^2\times\{\gamma\}$ does not
imply its vanishing on the product. Indeed, it is
the component of the class involving both factors
which can give a nonzero class on $\Omega G$ after
integration along the fibers.

We next explain how the fiber integrals can be
computed using the restrictions to the two poles
of the sphere. Since both poles are fixed under
the circle action, they give rise to sections of
the sphere bundle $(S^2)_{S^1}\to BS^1$. The section
corresponding to the north pole has an oriented
normal bundle of rank two. The image of its Thom
class in the cohomology of $(S^2)_{S^1}$ defines
a class $z\in H^2_{S^1}(S^2;\Z)$, which we call
the equivariant Poincar\'e dual of the north pole.
On each sphere fiber, $z$ restricts to the ordinary
Poincar\'e dual of the north pole, so its integral
over the sphere is one. Moreover, its restriction
to the section corresponding to the north pole is
the Euler class of the normal bundle of this section.
Since this bundle is associated with the circle
representation on the tangent plane at the north
pole, which has weight $-1$, its Euler class is $-u$.
The restriction of $z$ to the section corresponding
to the south pole vanishes, since the two sections
are disjoint.

The sphere bundle over $(\Omega G)_{S^1}$ is the
pullback of the corresponding sphere bundle over
$BS^1$, and we also denote the pullback of $z$
to its total space by $z$. Since $1$ and $z$
restrict to a basis of the integral cohomology
of each sphere fiber, the Leray--Hirsch theorem
implies that the cohomology of the total space
is a free module over the cohomology of the base
with basis $1$ and $z$. Thus every cohomology
class on the total space can be written uniquely
in the form $A+zB$, where $A$ and $B$ are classes
pulled back from $(\Omega G)_{S^1}$. Its integral
along the sphere is therefore $B$, whereas the
difference of its restrictions to the north and
south poles is $-uB$.

In particular, if we restrict the construction to
a family $F$ of loops fixed by the circle action,
the triviality of the action on $F$ gives
$F_{S^1}=BS^1\times F$. Since
$H^*(BS^1;\Z)=\Z[u]$, the K\"unneth theorem yields
\[
 H^*_{S^1}(F;\Z)\cong H^*(F;\Z)[u].
\]
We can thus recover the fiber integral by dividing
the difference of the two restrictions by $-u$,
since multiplication by $u$ is injective in this
polynomial ring. On the whole based loop space,
however, we use the coefficient of $z$ in the
Leray--Hirsch decomposition, without requiring
multiplication by $u$ to be injective.

We now use the preceding description of fiber
integration to compute the restriction of $a$ to
a fixed loop $\gamma_X$. Since $\gamma_X$ is fixed
by the circle action, this restriction is a class
in $H^2(BS^1;\Z)$. To determine it, we consider the
circle representations on the fibers of $V$ over
the two poles of $S^2\times\{\gamma_X\}$.
Recall that at the southern pole the circle acts
trivially on the vector coordinates. At the northern
pole, however, it acts by the inverse of the
representation
\[
 s\longmapsto\rho(\exp_G(sX)).
\]
To determine the weights of this representation,
we diagonalize the skew-Hermitian matrix $d\rho(X)$.
Writing its eigenvalues as $\ii k_1,\ldots,\ii k_N$,
we obtain $\exp(2\pi\ii k_j)=1$ for each $j$ from the
periodicity of $\gamma_X$. Hence the weights $k_j$
are integers. Moreover, since $\det\rho=1$, their
sum is zero.
The representation at the northern pole therefore
decomposes into one-dimensional representations of
weights $-k_j$. Under the Borel construction these
give rise to complex line bundles over $BS^1$ with
first Chern classes $-k_j u$. By the Whitney product
formula, the total Chern class of their direct sum
is consequently given by
\[
 \prod_{j=1}^N(1-k_j u).
\]
Its second Chern class is thus
\[
 \sum_{r<s}k_r k_s u^2
 =\tfrac12\left(
       \left(\sum_j k_j\right)^2-\sum_j k_j^2
   \right)u^2
 =-\tfrac12\sum_j k_j^2 u^2,
\]
where the last equality follows from the vanishing
of the sum of the weights.
Since the representation at the southern pole is
trivial, its second Chern class vanishes. By our
fiber integration formula, the restriction of $a$
to $\gamma_X$ is obtained by dividing the difference
of these two second Chern classes by $-u$. Hence
\begin{equation}\label{first-point}
 a|_{\gamma_X}=m(X)u
 \quad\text{where}\quad
 m(X)=\tfrac12\sum_j k_j^2
     =-\tfrac12\tr\bigl(d\rho(X)^2\bigr).
\end{equation}
Since $k_j^2\equiv k_j\pmod 2$ and the sum of the
weights is zero, $m(X)$ is an integer. Furthermore,
by injectivity of $d\rho$, at least one of the
weights is nonzero whenever $X\ne0$. Thus $m(X)$
is positive for every nonzero integral generator
and vanishes for $X=0$. Consequently, the class
$a$ vanishes on the constant loop but restricts
nontrivially to every other fixed loop, as desired.

\subsection{The index}

To apply the equivariant Thom isomorphism to the
first Morse--Bott attachment, we pass to finite
cyclic subgroups of the circle, whose actions on
$\Omega G$ are smooth. For each critical component
we choose the order of the subgroup in such a way
that the restriction of $a$ at a circle fixed point
of that component remains nonzero.

\begin{proposition}\label{SS1}
The critical points at the first positive critical
value of the based energy of $g$ form a single
critical component of index two.
\end{proposition}

\begin{proof}
The constant loop is an isolated nondegenerate
minimum of the energy. Since $H_2(\Omega G;\Z)\cong\Z$
by Lemma~\ref{C2-M1}, there must be a positive
critical value. Moreover, by Proposition~\ref{critical-manifolds}
there are only finitely many critical components
below any given energy bound. In particular, there
is a first positive critical level.

Let $D$ be an arbitrary critical component at this
level. As shown above, $D$ contains a fixed point
$\gamma_X$ of the circle action at which
$a|_{\gamma_X}=m(X)u$ with $m(X)>0$. Choose an odd
prime $p$ which does not divide $m(X)$ and denote
by $\Gamma$ the subgroup of $S^1$ of order $p$.
The restriction of $u$ to $B\Gamma$ generates
$H^2(B\Gamma;\Z)\cong\Z/p$. Continuing to denote the restrictions of the
equivariant classes $a$ and $u$ by the same symbols,
we therefore have
\[
 a|_{\gamma_X}=m(X)u\ne0
 \qquad\text{in }H^2(B\Gamma;\Z).
\]
Thus the restriction of $a$ to $\gamma_X$ remains
nontrivial when we replace the circle action by
that of $\Gamma$.

Choose regular sublevels $X_-$ and $X_+$ immediately
below and above the first positive critical level.
Since the constant loop is the only critical point
in $X_-$, the usual energy deformation shows that
$X_-$ is contractible. The projection of the Borel
fibration
\[
 X_-\longrightarrow (X_-)_{\Gamma}
     \longrightarrow B\Gamma
\]
therefore induces an isomorphism in cohomology.
Moreover, since the constant loop is fixed by
$\Gamma$, its inclusion in $X_-$ induces a section
of this projection and hence also an isomorphism
in cohomology.
Since the restriction of $a$ to the constant loop
vanishes, its restriction to $X_-$ vanishes as well.
Hence the restriction of $a$ to $X_+$ belongs to
the kernel of the second map in the exact sequence
\[
 H^2_\Gamma(X_+,X_-;\Z)
 \longrightarrow H^2_\Gamma(X_+;\Z)
 \longrightarrow H^2_\Gamma(X_-;\Z).
\]
By exactness, it must therefore lie in the image
of the first map and thus admits a lift to a
relative equivariant cohomology class in
$H^2_\Gamma(X_+,X_-;\Z)$.
This is where we use the fact that we are
considering the first positive critical level.
At a higher critical level the lower sublevel
already contains nonconstant critical loops,
and the restriction of $a$ to that sublevel
need not vanish.

To determine this relative cohomology group, we
use the Morse--Bott description of the pair
$(X_+,X_-)$ equivariantly. Since the action of
$\Gamma$ is smooth, we can average the auxiliary
Hilbert metric over $\Gamma$ and hence choose the
gradient deformation and the splitting into
positive and negative normal spaces equivariantly.
In equivariant Morse--Bott charts, the positive
normal directions can then be contracted, leaving
the disk and sphere bundles of the negative normal
bundles of the critical components at this level.

Recall from Proposition~\ref{critical-manifolds} that the negative
bundles are orientable. Since $\Gamma$ preserves
each connected critical component, every element
of $\Gamma$ either preserves or reverses the
orientation of the corresponding negative bundle.
The resulting sign defines a homomorphism from
$\Gamma$ to $\{1,-1\}$, which must be trivial
because $\Gamma$ has odd order. Thus the action
preserves the orientations of the negative bundles,
and we can apply the equivariant Thom isomorphism
with integral coefficients. Together with excision,
this gives
\begin{equation}\label{first-pair}
 H^2_\Gamma(X_+,X_-;\Z)
 \cong\bigoplus_{D'}
 H^{2-\lambda(D')}_\Gamma(D';\Z),
\end{equation}
where the sum is taken over all connected critical
components $D'$ at the first positive critical
level and $\lambda(D')$ denotes their respective
Morse indices.
The direct sum in \eqref{first-pair} arises from
excision using mutually disjoint neighborhoods of
the critical components. In the corresponding
description by negative disk and sphere bundles,
each summand represents relative cohomology classes
supported near the respective critical component.
Recall that our relative class maps to $a|_{X_+}$
under the first map in the exact sequence above.
Since $\gamma_X$ lies in the zero section of the
negative bundle over $D$, the restriction of $a$
to $\gamma_X$ is determined by the restriction
of this relative class to the disk and sphere
bundle pair over $D$. Under the identification
in \eqref{first-pair}, this corresponds to the
projection onto the summand associated with $D$.
Consequently, the summands corresponding to all
other critical components make no contribution
to the restriction of $a$ to $\gamma_X$.

If the index of $D$ were greater than two, the
corresponding summand in \eqref{first-pair} would
vanish, since cohomology in negative degrees is
zero. By the preceding argument, the restriction
of $a$ to $\gamma_X$ would then also vanish,
contrary to our choice of $\Gamma$. Hence
$\lambda(D)\leq2$.
Since all indices are even by Proposition~\ref{critical-manifolds}
and the constant loop is the only critical component
of index zero, we obtain $\lambda(D)=2$. As $D$
was chosen arbitrarily, every critical component
on the first positive critical level has index two.

To determine the number of these components, we
now return to ordinary homology. Since $X_-$ is
contractible, the long exact homology sequence of
the pair $(X_+,X_-)$ gives an isomorphism between
$H_2(X_+;\Z)$ and $H_2(X_+,X_-;\Z)$. Applying the
ordinary Thom isomorphism and using the fact that
all components at this level have index two, we
obtain
\[
 H_2(X_+;\Z)
 \cong H_2(X_+,X_-;\Z)
 \cong\bigoplus_{D'} H_0(D';\Z).
\]
Thus every connected critical component at the first
positive critical level contributes one generator to
$H_2(X_+;\Z)$. By Proposition~\ref{critical-manifolds}, the inclusion
of $X_+$ into $\Omega G$ induces an injection in
integral homology. Since $H_2(\Omega G;\Z)$ has
rank one, there can be only one such critical
component.
\end{proof}

\section{Comparison of the first critical components}

Let $C$ denote the critical manifold of
Proposition~\ref{SS1} and recall that $\OO$ denotes
the adjoint orbit of nonzero integral generators
of least $Q$-norm. We identify $\OO$ with the
corresponding critical manifold on the based
loop space.

The biinvariant metric $Q$ is pointwise taut by the
index calculation in Section~\ref{sec:energy}.
Thus Propositions~\ref{critical-manifolds} and~\ref{SS1}
apply to both metrics, and in particular both $C$
and $\OO$ have index two.

While every loop in $\OO$ is fixed by the rebasing
action, we know so far only that $C$ contains a
fixed point. We now show that the action on $C$
is also trivial and that this identifies $C$
with a submanifold of $\OO$.

\begin{proposition}\label{SS2U}
Every loop in $C$ is stationary, so that $C$ can be identified
with its generators, all of which lie in $\OO$. Moreover, the
restriction
\[
 H^*(\OO;\Q)\longrightarrow H^*(C;\Q)
\]
is surjective.
\end{proposition}

To prove this proposition, we begin by comparing
the fixed loops in $C$ with those in $\OO$. Using the equivariant cohomology class
$a$ constructed above, we determine the $Q$-norms
of the generators of the loops in the fixed point
set $F=C^{S^1}$ and thereby establish the inclusion
$F\subset\OO$. This gives us a common submanifold to
which we can restrict cohomology classes from both
critical manifolds. By comparing the images of these
restriction maps, we then show that $F=C$ and obtain
the asserted surjectivity in rational cohomology.

\subsection{The negative plane at a fixed loop}

To compare the restrictions of $a$ to the two first
critical manifolds, we will use the Thom isomorphism
to relate these restrictions to the equivariant Euler
classes of their negative bundles. At a fixed loop,
the equivariant Euler class of the negative bundle
is determined by the circle representation on its
fiber. Since both critical manifolds have index two,
this representation is given by rotations of a plane
with an integer weight. Although the index determines
the dimension of the representation, it does not
determine its weight. We show that the minimality
of the positive critical value forces the absolute
value of this weight to be one.

\begin{lemma}\label{first-weight}
At any fixed loop of the first positive critical component for either
metric, the negative plane has circle weight of absolute value one.
\end{lemma}

\begin{proof}
Let $\gamma_X$ be a fixed loop in the first
positive critical manifold for either metric.
As in the proof of Proposition~\ref{orbit-perfection}, we obtain
an invariant inner product on the tangent Hilbert
space at $\gamma_X$ by averaging over the circle.
Since the energy is invariant under the circle
action and $\gamma_X$ is a critical point,
differentiating $E\circ R_s=E$ twice at $\gamma_X$
shows that the Hessian is invariant as well.
Let $L$ be the self-adjoint operator representing
the Hessian with respect to the chosen inner product.
By invariance of both the inner product and the Hessian,
$L$ commutes with the circle representation on the
tangent Hilbert space. In particular, its spectral
subspaces are invariant under this representation.
Since the index of the critical manifold is two
by Proposition~\ref{SS1}, the negative spectral
space of $L$ is a two-dimensional invariant
subspace. Note that this plane is orthogonal to
the tangent space of the critical manifold, which
is the kernel of $L$ by Proposition~\ref{critical-manifolds}.
The circle acts on the negative plane by orthogonal
transformations, which preserve its orientation
by connectedness of the circle. Hence, after choosing
an oriented orthonormal basis, the action is given
by rotations through angles $ms$ for some integer
$m$.

Suppose that $m=0$ or $|m|>1$. In the first case
we may choose any integer $l>1$, while in the
second case we put $l=|m|$. In either case the
cyclic subgroup $\Gamma_l$ of order $l$ acts
trivially on the negative plane. Since $\Gamma_l$
acts smoothly on the based loop space, its fixed
point set is locally a smooth submanifold whose
tangent space at $\gamma_X$ consists precisely
of the vectors fixed by the differential of the
action. This follows, for instance, by using
the exponential chart of a locally defined
$\Gamma_l$-invariant Hilbert metric. In particular,
the entire negative plane is tangent to this
fixed point set at $\gamma_X$.
We can therefore choose a smooth curve $c(r)$
in the fixed point set of $\Gamma_l$ with
$c(0)=\gamma_X$ and with $c'(0)$ a nonzero vector
in the negative plane. Since $\gamma_X$ is a
critical point of the energy, Taylor's formula
gives
\[
 E(c(r))=E(\gamma_X)
 +\tfrac12r^2\Hess_{\gamma_X}E(c'(0),c'(0))
 +o(r^2).
\]
The Hessian is negative definite on the negative
plane, so $E(c(r))<E(\gamma_X)$ for sufficiently
small nonzero $r$. We can thus decrease the energy
without leaving the fixed point set of $\Gamma_l$.

The crucial point is now that, by imposing a
further condition on the fixed loops, we can
minimize the energy without reaching the constant
loop. Put $\tau=2\pi/l$ and let $\mathcal K$ be
the conjugacy class of $\gamma_X(\tau)$.
Since $\gamma_X(t)=\exp_G(tX)$, the assumption
$\gamma_X(\tau)=e$ would imply that $X/l$ is
again an integral generator. Moreover, $X/l$
would still be stationary for the metric in
question and would therefore generate a
nonconstant geodesic loop of strictly lower
energy, contradicting the minimality of the
positive critical value. Hence $\mathcal K$
does not contain the identity.
By the description of sectors in Section~\ref{sec:orbit},
the sector corresponding to $\mathcal K$ is both open
and closed in the fixed point set of $\Gamma_l$.
Since it contains $\gamma_X$, it also contains $c(r)$
for sufficiently small $r$.
Consequently, minimizing the loop energy on this
sector is equivalent to minimizing the energy on
the space of paths from $e$ to $\mathcal K$
parametrized on $[0,\tau]$.
Since $\mathcal K$ is compact and does not
contain the identity, the distance from $e$
to $\mathcal K$ is positive and is realized
by a minimizing geodesic. Parametrizing this
geodesic with constant speed and repeating it
by left translations gives a loop $\eta$
which minimizes the energy on the prescribed
subset of the fixed point set. Since this
subset contains the loops $c(r)$ for small
$r$, we have
\[
 0<E(\eta)<E(\gamma_X).
\]

Since the sector is open in the fixed point set
of $\Gamma_l$, the loop $\eta$ is a critical
point of the energy restricted to this fixed
point set. By Palais' principle of symmetric
criticality, using the averaging argument from
the proof of Proposition~\ref{C2-Sektor}, which
applies to any finite subgroup of the circle,
$\eta$ is also a critical point of the full
energy. We have thus found a nonconstant
geodesic loop whose energy is strictly below
the first positive critical value. This
contradicts our choice of $\gamma_X$ and
therefore shows that $|m|=1$.
\end{proof}

\subsection{A common orientation convention}\label{orientation}

In order to compare the equivariant Euler classes
of the two negative bundles, we first choose their
orientations in a compatible way. Write $C_P=C$
and $C_Q=\OO$ and, for $j=P,Q$, choose regular
sublevels $X_{j,-}$ and $X_{j,+}$ immediately below
and above the respective first positive critical
level, as in Proposition~\ref{SS1}.

Let $\alpha$ be a generator of $H^2(\Omega G;\Z)$
and write $a_0=k\alpha$ for some integer $k$.
Since $a_0$ is defined on the common based loop
space of the two metrics, the integer $k$ is
independent of the metric. We will see below that
$k$ is nonzero.
Since $X_{j,-}$ is contractible, the natural map
\[
 H^2(X_{j,+},X_{j,-};\Z)
 \longrightarrow H^2(X_{j,+};\Z)
\]
is an isomorphism. Moreover, since $C_j$ is connected
and has index two, the ordinary Thom isomorphism
identifies the relative cohomology group with
$H^0(C_j;\Z)\cong\Z$. By Proposition~\ref{critical-manifolds},
the restriction from $H^2(\Omega G;\Z)$ to
$H^2(X_{j,+};\Z)$ is surjective, so that
$\alpha|_{X_{j,+}}$ generates the latter group.
We therefore orient the negative bundle of $C_j$
in such a way that its ordinary Thom class maps
to $\alpha|_{X_{j,+}}$ under the above isomorphism.
In this way the orientations of the two negative
bundles are related through a common cohomology
class on $\Omega G$.

We now return to equivariant cohomology and let
$\Gamma$ be a cyclic subgroup of the circle of
odd prime order $p$. Unlike in the proof of
Proposition~\ref{SS1}, we impose no further
restriction on the choice of $p$.
As shown in the proof of Proposition~\ref{SS1},
the projection of the Borel construction of
$X_{j,-}$ onto $B\Gamma$ induces an isomorphism
in cohomology. Thus every equivariant cohomology
class on $X_{j,-}$ is obtained by pullback from
$B\Gamma$ and consequently extends to $X_{j,+}$
by pullback along the corresponding projection.
In the long exact cohomology sequence of the pair,
\begin{equation}\label{first-exact}
 H^{r-1}_\Gamma(X_{j,+};\Z)
 \longrightarrow H^{r-1}_\Gamma(X_{j,-};\Z)
 \longrightarrow H^r_\Gamma(X_{j,+},X_{j,-};\Z)
 \longrightarrow H^r_\Gamma(X_{j,+};\Z),
\end{equation}
the first map is therefore surjective in every
degree. By exactness, the second map must vanish,
which in turn implies that the last map is
injective.
In particular, the relative equivariant lift
of $a|_{X_{j,+}}$, whose existence follows as
in the proof of Proposition~\ref{SS1}, is unique.
Since the negative bundle of $C_j$ has rank two
and $C_j$ is connected, the equivariant Thom
isomorphism gives
\[
 H^2_\Gamma(X_{j,+},X_{j,-};\Z)
 \cong H^0_\Gamma(C_j;\Z)\cong\Z.
\]
Our relative class is therefore an integral
multiple of the equivariant Thom class.
To determine this multiple, we pass to ordinary
cohomology. Recall that forgetting the group action
corresponds to restricting the Borel construction
to a fiber over $B\Gamma$. Since the negative bundle
over this fiber is the original negative bundle
over $C_j$, the naturality of the Thom class under
pullback implies that the equivariant Thom class
maps to the ordinary Thom class. On the other hand,
$a$ maps to $a_0=k\alpha$. By our choice of
orientations, the multiple must therefore be $k$
for both negative bundles.
Recall that the pullback of the Thom class along
the zero section is the Euler class of the
corresponding bundle. Restricting our relative
class to the zero section $C_j$ thus gives
\begin{equation}\label{first-zero}
 a|_{C_j}=k e_j
 \quad\text{in }H^2_\Gamma(C_j;\Z),
\end{equation}
where $e_j$ denotes the equivariant Euler class
of the oriented negative plane bundle of $C_j$.

To compute the restriction of $e_j$ to a fixed
loop $\gamma_X\in C_j$, we first consider the
action of the entire circle on the negative plane.
The chosen orientation and an invariant inner
product allow us to regard this plane as a complex
line on which the circle acts by a character of
some weight $\ell\in\Z$. For the full circle
action, the restriction of the equivariant Euler
class to $\gamma_X$ is the ordinary Euler class
of the associated bundle over $BS^1$. As a complex line bundle, this is the $\ell$-th tensor
power of the line bundle associated with the character
of weight one, where negative powers are understood
as tensor powers of the dual bundle. Since the Euler class of a complex line bundle
is its first Chern class, and the latter is additive
under tensor products, this restriction is $\ell u$.
By Lemma~\ref{first-weight}, we have $\ell=\pm1$,
so the equivariant Euler class restricts to either
$u$ or $-u$ at $\gamma_X$. The same identity holds
after passing to the subgroup $\Gamma$.
Restricting \eqref{first-zero} to $\gamma_X$ and
using \eqref{first-point}, we obtain
\[
 m(X)\equiv k\ell\pmod p.
\]
Since the weight $\ell$ is determined by the circle
representation on the oriented negative plane, it
does not depend on the choice of $p$. The difference
$m(X)-k\ell$ is therefore divisible by every odd
prime and must consequently be zero. Together with
$\ell=\pm1$ and the positivity of $m(X)$, this gives
\begin{equation}\label{first-common-norm}
 m(X)=|k|>0.
\end{equation}
Thus the value of $m(X)$ is independent of the
choice of a fixed loop in either of the two critical
manifolds.

To interpret this equality geometrically, recall
from \eqref{first-point} that $m(X)$ is the value
at $X$ of the quadratic form
\[
 X\longmapsto-\tfrac12\tr(d\rho(X)^2).
\]
Since $d\rho$ is injective and takes values in the
skew-Hermitian matrices, this quadratic form is
positive definite. It is also invariant under the
adjoint action of $G$, as follows from the identity
\[
 d\rho(\Ad_{g_0}X)
 =\rho(g_0)d\rho(X)\rho(g_0)^{-1}
\]
and the invariance of the trace under conjugation.
Its polarization therefore defines an invariant
inner product on $\g$, which by simplicity of $\g$
must be a positive multiple of $Q$. Consequently,
there is a constant $c_\rho>0$, depending only on
the representation and the choice of $Q$, such that
\[
 m(X)=c_\rho Q(X,X)
\]
for every integral generator $X$.
By \eqref{first-common-norm}, the generators of
the fixed loops in $C$ thus have the same $Q$-norm
as the elements of $\OO$. In particular, they
are nonzero integral generators of least $Q$-norm
and hence belong to $\OO$. We have thereby shown
that
\[
 F\subset\OO.
\]

\subsection{Restriction to the common fixed set}

Having shown that the fixed point set $F$ of the circle
action on $C$ is contained in $\OO$, we can now compare
the restrictions of cohomology classes from the two
critical manifolds to $F$. Our aim is to show that the
restriction from $H^*(C)$ to $H^*(F)$ is injective.
By considering the top cohomology class of $C$, we can
then conclude that $F$ has a component of the same
dimension as $C$.

Although equivariant cohomology provides a way of
establishing injectivity by localization, injectivity
of the equivariant restriction alone does not imply
injectivity of the ordinary restriction. We will
therefore use the Thom isomorphisms for the two energy
filtrations to determine the image of the equivariant
restriction before forgetting the group action.

\begin{proof}[Completion of the proof of Proposition~\ref{SS2U}]

We first choose a finite subgroup $\Gamma$ of the circle
such that its fixed point set in $C$ coincides with $F$
and such that it acts freely on the complement of $F$.
Since the circle acts smoothly on the compact manifold
$C$, only finitely many isotropy types occur. In
particular, the orders of the stabilizers outside $F$
are bounded. If we choose a prime $p$ larger than all
these orders and let $\Gamma$ be the subgroup of order
$p$, we obtain $C^\Gamma=F$. Moreover, since a group of
prime order has no nontrivial proper subgroups, the
action of $\Gamma$ on $C\setminus F$ is free.
In view of \eqref{first-common-norm}, we can further
choose $p$ to be odd and not to divide $k$. We work
throughout this proof with coefficients in the field
$K=\F_p$ and write
\[
 R:=H^*(B\Gamma;K)=K[u]\otimes\Lambda(v),
\]
where $u$ is the reduction modulo $p$ of the restriction
of the circle class and $v$ is a generator of degree one.

To see this, recall that we can use $ES^1$ as a
universal space for the subgroup $\Gamma$ as well.
Hence $B\Gamma$ can be realized as $ES^1/\Gamma$,
and the natural projection $\pi\colon B\Gamma\to BS^1$
defines a fiber bundle with fiber $S^1/\Gamma$.
Since $\Gamma$ is precisely the kernel of the
character $z\mapsto z^p$, this fibration is the
circle bundle associated with the character of
weight $p$.
Its integral Euler class is therefore $p$ times the
generator of $H^2(BS^1;\Z)$ corresponding to the
character of weight one. In particular, its reduction
$e_\pi$ modulo $p$ vanishes. In the corresponding
part of the Gysin sequence
\[
 H^1(BS^1;K)\xrightarrow{\pi^*} H^1(B\Gamma;K)
 \xrightarrow{\pi_!} H^0(BS^1;K)
 \xrightarrow{\smile\, e_\pi} H^2(BS^1;K),
\]
the last map is thus zero. By exactness, the map
$\pi_!$, given by integration along the circle
fibers, is surjective. Hence there exists a class
$v\in H^1(B\Gamma;K)$ with $\pi_!(v)=1$.
In particular, its restriction to each fiber
generates the first cohomology group of that fiber.
By the Leray--Hirsch theorem, the classes $1$ and $v$
therefore form a basis over $K[u]$. Moreover, graded
commutativity implies that $v^2=0$ since $p$ is odd.
This explains the exterior algebra $\Lambda(v)$
in the above description.
Since $\Gamma$ acts trivially on both $\OO$ and
$F$, their equivariant cohomology is obtained by
tensoring their ordinary cohomology with $R$.
Let $D$ denote the image of the ordinary restriction
from $H^*(\OO;K)$ to $H^*(F;K)$. We will show that
\begin{equation}\label{first-image}
 \im\bigl(H^*_\Gamma(C;K)\longrightarrow
 H^*_\Gamma(F;K)\bigr)=R\otimes D.
\end{equation}
In particular, this will allow us to describe the image
of the restriction in terms of ordinary cohomology
classes on $F$.

To compare classes on the two critical manifolds by
means of the Thom isomorphisms, we first need to extend
equivariant cohomology classes on the upper sublevels
$X_{j,+}$ to the common loop space $\Omega G$.
Recall that the ordinary cohomology of $\Omega G$,
$X_{j,+}$ and $C$ is concentrated in even degrees.
For each of these spaces $Y$, we first consider
the Borel fibration
\[
 Y\longrightarrow Y_{S^1}\longrightarrow BS^1.
\]
Since $BS^1$ is simply connected, the $E_2$-page
of the corresponding Serre spectral sequence is
given by
\[
 E_2^{r,q}
 =H^r(BS^1;K)\otimes H^q(Y;K).
\]
As the cohomology of both $BS^1$ and $Y$ is
concentrated in even degrees, the only nonzero
terms occur in even total degrees. Since the
differentials increase the total degree by one,
they must all vanish, and the spectral sequence
therefore collapses at the $E_2$-page.
The edge homomorphism
\[
 H^q_{S^1}(Y;K)\longrightarrow H^q(Y;K)
\]
of the Serre spectral sequence is the restriction
to a fiber of the Borel fibration. Its image is
the limiting term $E_\infty^{0,q}$, viewed as a
subspace of $E_2^{0,q}=H^q(Y;K)$. Since all
differentials vanish, we have
$E_\infty^{0,q}=E_2^{0,q}$, so the restriction
is surjective. Thus every ordinary cohomology
class on $Y$ admits a circle equivariant lift.

By Proposition~\ref{critical-manifolds}, we can choose a basis of
$H^*(X_{j,+};K)$ consisting of restrictions of classes
on $\Omega G$. We lift the latter classes to circle
equivariant classes on $\Omega G$ and then restrict
the group action to $\Gamma$. Their restrictions to
the Borel construction of $X_{j,+}$ still induce the
chosen basis in ordinary cohomology.
The Leray--Hirsch theorem therefore implies that these
classes form a basis of $H^*_\Gamma(X_{j,+};K)$ as an
$R$-module. Since they are all restrictions of
equivariant classes on $\Omega G$, we obtain the
surjection
\begin{equation}\label{first-lift}
 H^*_\Gamma(\Omega G;K)\longrightarrow
 H^*_\Gamma(X_{j,+};K).
\end{equation}
Similarly, by lifting an ordinary cohomology basis
of $C$, we obtain a basis of $H^*_\Gamma(C;K)$
as a free $R$-module. Forgetting the group action
corresponds to restricting the equivariant classes
to a fiber of the Borel fibration. Since $u$ and $v$
are pulled back from $B\Gamma$, both vanish under
this restriction.

On the other hand, the chosen equivariant basis
restricts to a basis of $H^*(C;K)$. Hence an
equivariant class restricts to zero if and only if
all its coefficients with respect to the chosen
basis have vanishing constant term, or equivalently,
belong to the ideal $(u,v)$ of $R$. Consequently,
forgetting the group action induces an isomorphism
\[
 H^*_\Gamma(C;K)/(u,v)H^*_\Gamma(C;K)
 \cong H^*(C;K).
\]
The reason for considering the full circle before
passing to $\Gamma$ is that the cohomology of $B\Gamma$
also contains classes of odd degree, so the preceding
parity argument would not apply directly to its Borel
fibrations.

We now use these facts to prove the first inclusion
in \eqref{first-image}. By \eqref{first-zero}, the
equivariant Euler classes of the two negative bundles
have the same restriction to $F$. Since $p$ does not divide $k$, we can write this
common restriction as
\[
 e_P|_F=e_Q|_F=k^{-1}a|_F=\epsilon u+\omega,
\]
where $\epsilon=|k|/k\in\{1,-1\}$ and $\omega$
belongs to the degree two part of the subalgebra $D$.
Indeed, since the circle acts trivially on $F$, we have
$H^*_{S^1}(F;K)=K[u]\otimes H^*(F;K)$. Under
restriction from $S^1$ to $\Gamma$, this polynomial
algebra is mapped into
$R\otimes H^*(F;K)$ without introducing any terms
involving $v$. Since $a$ is obtained by such a
restriction, no term involving $v$ occurs in the
above expression. The coefficient of $u$ is
determined by \eqref{first-common-norm}, whereas
$\omega$ is obtained by restricting $k^{-1}a_0$
to $F$ through $\OO$.

Let $w\in H^*_\Gamma(C;K)$ be arbitrary and consider
its image under the Thom isomorphism for the pair
$(X_{P,+},X_{P,-})$. Mapping the resulting relative
class to $H^*_\Gamma(X_{P,+};K)$ by the last map
in \eqref{first-exact}, now with coefficients in $K$,
we obtain a class on $X_{P,+}$ which, by
\eqref{first-lift}, extends to a class
$A\in H^*_\Gamma(\Omega G;K)$.
As in the derivation
of \eqref{first-zero}, restriction to the zero
section of the negative bundle amounts to
multiplication by its Euler class. Restricting
further to $F$, we therefore obtain
\[
 A|_F=(\epsilon u+\omega)w|_F.
\]
On the other hand, since $A$ is defined on the whole
loop space, we can also restrict it to $F$ through
$\OO$. As the action on both $\OO$ and $F$ is trivial,
the equivariant restriction is, under the product
identifications above, the tensor product of the
identity on $R$ with the ordinary restriction from
$H^*(\OO;K)$ to $H^*(F;K)$. By our definition of $D$,
its image is therefore precisely $R\otimes D$.
Consequently,
\[
 (\epsilon u+\omega)w|_F\in R\otimes D.
\]
To conclude that $w|_F$ itself belongs to $R\otimes D$,
we compare the coefficients of the polynomials in $u$.
Write
\[
 w|_F=\sum_{i=0}^d u^i w_i,
\]
where the coefficients $w_i$ belong to
$\Lambda(v)\otimes H^*(F;K)$. Since
$(\epsilon u+\omega)w|_F$ belongs to $R\otimes D$,
all its coefficients lie in $\Lambda(v)\otimes D$.
In particular, its leading coefficient $\epsilon w_d$
belongs to $\Lambda(v)\otimes D$, and hence so does
$w_d$ since $\epsilon=\pm1$.
Now the coefficient of $u^i$ in the product is
\[
 \epsilon w_{i-1}+\omega w_i
\]
for $1\leq i\leq d$. Since $D$ is a subalgebra
containing $\omega$, whenever $w_i$ belongs to
$\Lambda(v)\otimes D$, so does $\omega w_i$.
It follows that $w_{i-1}$ belongs to
$\Lambda(v)\otimes D$ as well. By descending
induction, all the coefficients of $w|_F$ lie in
$\Lambda(v)\otimes D$, which proves that
$w|_F\in R\otimes D$.

For the reverse inclusion, we interchange the roles
of the two energy functionals. Let $x\in H^*(\OO;K)$
and regard it as an equivariant class by pulling it
back to $B\Gamma\times\OO$. Using the Thom isomorphism
for the pair $(X_{Q,+},X_{Q,-})$ and the surjectivity
in \eqref{first-lift}, we obtain a class
$B\in H^*_\Gamma(\Omega G;K)$ whose restriction to
$\OO$ is the product of $x$ with the equivariant
Euler class of its negative bundle.

By construction, the restriction of $B$ to
$X_{Q,-}$ vanishes. In particular, it vanishes on
the constant loop. Since restriction to the constant
loop induces an isomorphism in equivariant cohomology
on both lower sublevels, as shown in the preceding
section, the restriction of $B$ to $X_{P,-}$ vanishes
as well. By exactness of the long equivariant cohomology sequence
of the pair $(X_{P,+},X_{P,-})$ with coefficients in $K$,
the restriction of $B$ to $X_{P,+}$ therefore admits
a relative lift.
Under the Thom isomorphism for the negative bundle
of $C$, this relative class corresponds to some
$y\in H^*_\Gamma(C;K)$.
Restricting $B$ to $F$ through the two critical
manifolds and using the equality of their Euler
classes, we obtain
\[
 (\epsilon u+\omega)y|_F
 =B|_F
 =(\epsilon u+\omega)x|_F.
\]
As in the preceding coefficient comparison,
multiplication by $\epsilon u+\omega$ cannot
annihilate a nonzero polynomial in $u$, since
its leading coefficient is multiplied by
$\epsilon=\pm1$. Hence multiplication by
$\epsilon u+\omega$ is injective on
$R\otimes H^*(F;K)$, and we conclude that
$y|_F=x|_F$.
Thus every element of $D$ is the restriction of an
equivariant cohomology class on $C$, without any
additional terms involving $u$ or $v$. Since the
equivariant restriction is an $R$-module homomorphism,
its image also contains $R\otimes D$. This completes
the proof of \eqref{first-image}.

Having determined the image of the equivariant
restriction, we next show that the restriction itself
is injective. This is where we use the fact that
$\Gamma$ acts freely on $C\setminus F$.
Choose a closed invariant tubular neighborhood $N$
of $F$ in $C$. Since $N$ deformation retracts
equivariantly onto $F$, the inclusion of pairs
$(C,F)\to(C,N)$ induces an isomorphism in relative
equivariant cohomology. By excision, we can then
remove the interior of a smaller tubular neighborhood
contained in the interior of $N$. Radial deformation
in the normal bundle identifies the resulting pair,
up to equivariant homotopy equivalence, with
$(C\setminus\mathring N,\partial N)$. We thus obtain
\[
 H^*_\Gamma(C,F;K)
 \cong H^*_\Gamma(C\setminus\mathring N,\partial N;K).
\]
Both $C\setminus\mathring N$ and $\partial N$ carry
free actions of $\Gamma$. For a manifold $Y$ with
a free action of $\Gamma$, the natural projection
\[
 E\Gamma\times_\Gamma Y\longrightarrow Y/\Gamma
\]
is a fiber bundle associated with the principal
$\Gamma$-bundle $Y\to Y/\Gamma$. Its fiber over
an orbit is homeomorphic to $E\Gamma$, since the
stabilizer of every point is trivial. As $E\Gamma$
is contractible, the projection induces an
isomorphism in cohomology. Applying this to both
spaces of the pair and using the long exact
cohomology sequences of the pairs, we obtain
\[
 H^*_\Gamma(C\setminus\mathring N,\partial N;K)
 \cong
 H^*((C\setminus\mathring N)/\Gamma,
       \partial N/\Gamma;K).
\]
Since this quotient pair is finite-dimensional, its
cohomology vanishes in sufficiently high degrees.
The class $u$ has degree two, so multiplication
by $u^m$ increases the degree of a relative
cohomology class by $2m$. For sufficiently large
$m$, the resulting degree therefore lies beyond
the dimension of the quotient pair. Hence
multiplication by a sufficiently high power of $u$
annihilates $H^*_\Gamma(C,F;K)$.

In the following part of the long exact cohomology
sequence of the pair $(C,F)$,
\[
 H^*_\Gamma(C,F;K)\longrightarrow
 H^*_\Gamma(C;K)\longrightarrow H^*_\Gamma(F;K),
\]
both maps are $R$-module homomorphisms.
By exactness, every class in the kernel of the
restriction to $F$ is the image of a relative class
and, by $R$-linearity, is therefore also annihilated
by some power of $u$. On the other hand,
we have already shown that $H^*_\Gamma(C;K)$ is a
free $R$-module. Since $R$ is itself free as a
module over $K[u]$, multiplication by any power of
$u$ is injective on $H^*_\Gamma(C;K)$. Hence the
kernel of the restriction to $F$ is zero.
Together with \eqref{first-image}, this gives an
isomorphism
\[
 H^*_\Gamma(C;K)\longrightarrow R\otimes D
\]
induced by restriction.

We can now pass to ordinary cohomology. As shown
above, forgetting the group action identifies
\[
 H^*_\Gamma(C;K)/(u,v)H^*_\Gamma(C;K)
 \cong H^*(C;K).
\]
On the other hand, by the product structure of
$R\otimes D$, we have
\[
 (R\otimes D)/(u,v)(R\otimes D)\cong D.
\]
Passing to these quotients in the isomorphism
induced by equivariant restriction therefore gives
an isomorphism from $H^*(C;K)$ to $D$.
Since forgetting the group action commutes with
restriction, this isomorphism is precisely the
ordinary restriction with its image viewed as a
subspace of $H^*(F;K)$. In particular, the restriction
\[
 H^*(C;K)\longrightarrow H^*(F;K)
\]
is injective. This is precisely where we use the
description of the image in \eqref{first-image},
rather than merely the injectivity of the equivariant
restriction.

Since $C$ is compact, connected and orientable by
Proposition~\ref{critical-manifolds}, its top cohomology group
$H^{\dim C}(C;K)$ is nontrivial. By the injectivity
just established, its restriction to $F$ must be
nontrivial as well. If every connected component
of $F$ had smaller dimension than $C$, then
$H^{\dim C}(F;K)$ would vanish.
Hence there is a component of $F$ of the same
dimension as $C$. Since the components of the
fixed point set are closed submanifolds of $C$,
such a component is both open and closed in $C$
and must therefore coincide with $C$ by connectedness.
We have thus shown that
\[
 C=F\subseteq\OO.
\]
By this equality, the preceding identification of
$H^*(C;K)$ with $D$ shows that the restriction from
$H^*(\OO;K)$ to $H^*(C;K)$ is surjective.
By Proposition~\ref{critical-manifolds}, the integral cohomology
groups of both critical manifolds are free of
finite rank. The universal coefficient theorem
therefore identifies their cohomology with
coefficients in $K=\F_p$ with the reduction modulo
$p$ of their integral cohomology. In each degree,
the integral restriction can consequently be
represented by an integer matrix whose reduction
modulo $p$ represents the restriction with
coefficients in $K$.
Since the latter restriction is surjective, some
minor of maximal target size is nonzero modulo $p$
and hence also over $\Q$. Thus the matrix has full
target rank over $\Q$, which proves the asserted
surjectivity in rational cohomology.
\end{proof}
\subsection{The defining representations}

For the defining representations of $\SU(n)$ and
$\Sp(n)$, we can describe the restriction of $a$
to $\OO$ explicitly in terms of the first Chern
classes of the eigenline bundles. These expressions
will be useful for the cohomological computations
in the companion paper \cite{Classification}. In the proof we also obtain
a description of $\OO$ in terms of the eigenvalues
of its elements, which we will use in the following
section.

\begin{corollary}\label{clutch}
For the defining complex representation of either
$\SU(n)$ or $\Sp(n)$, the ordinary class $a_0$
is a generator of $H^2(\Omega G;\Z)$. Moreover,
on the first orbit $\OO$ we have
\[
 a|_{\OO}=
 \begin{cases}
  u+h_--h_+ & \text{for } G=\SU(n),\\[2pt]
  u-2h & \text{for } G=\Sp(n).
 \end{cases}
\]
Here $h_+$ and $h_-$ denote the first Chern classes
of the eigenline bundles corresponding to the
eigenvalues $\ii$ and $-\ii$ in the unitary case,
whereas $h$ denotes the first Chern class of the
$\ii$-eigenline bundle in the symplectic case.
\end{corollary}

\begin{proof}
Recall from \eqref{first-point} that for an integral
generator $X$ we have
\[
 m(X)=\tfrac12\sum_j k_j^2,
\]
where the $\ii k_j$ are the eigenvalues of $X$ in
the defining complex representation.

For $\SU(n)$, the integers $k_j$ have sum zero.
The smallest positive value of $m(X)$ is therefore
one, attained precisely when one eigenvalue is
$\ii$, another is $-\ii$ and all remaining
eigenvalues are zero.
For $\Sp(n)$, the elements of the Lie algebra
commute with the complex antilinear map $J$
defining the quaternionic structure. If $v$ is
an eigenvector of $X$ with eigenvalue $\ii k_j$,
then
\[
 X(Jv)=J(Xv)=-\ii k_j Jv.
\]
Thus $J$ maps the eigenspace corresponding to
$\ii k_j$ onto that corresponding to $-\ii k_j$.
In particular, the eigenvalues occur in opposite
pairs, so the smallest positive value of $m(X)$
is again one and is attained for the same
eigenvalue configuration.
Since $m(X)$ is proportional to the squared
$Q$-norm, these eigenvalues characterize the
elements of $\OO$ in the respective groups.
It follows from \eqref{first-common-norm} that
$|k|=1$ for both representations, so $a_0=k\alpha$
is a generator of $H^2(\Omega G;\Z)$.

To compute the restriction of $a$ to $\OO$, we
return to the construction of the equivariant
bundle $V$ used in its definition. Denote by
$L_+$ and $L_-$ the eigenline bundles over $\OO$
corresponding to the eigenvalues $\ii$ and $-\ii$,
respectively, and write $h_\pm=c_1(L_\pm)$.
Recall that at the north pole the circle acts
on these line bundles with weights $-1$ and $1$,
respectively, whereas at the south pole the
action on the vector coordinates is trivial.
Thus their equivariant first Chern classes at
the north pole are $h_+-u$ and $h_-+u$, while
at the south pole they are simply $h_+$ and $h_-$.
The equivariant Chern classes of the zero
eigenspace bundle are the same at both poles.
Moreover, the sum of the first Chern classes of
the two eigenline bundles is unchanged. By the
Whitney product formula, the difference between
the restrictions of the second equivariant Chern
class of $V$ to the north and south poles is
therefore precisely the difference
\[
 (h_+-u)(h_-+u)-h_+h_-
 =(h_+-h_-)u-u^2.
\]
Using our formula for integration along the sphere
fibers, we obtain
\[
 a|_{\OO}=u+h_--h_+.
\]
This proves the assertion for $\SU(n)$.

In the symplectic case, the map $J$ considered
above induces a complex antilinear bundle
isomorphism from $L_+$ onto $L_-$. Consequently,
$L_-$ is isomorphic to the complex conjugate of
$L_+$. Since the complex conjugate of a complex
line bundle is isomorphic to its dual and passage
to the dual changes the sign of the first Chern
class, we obtain $h_-=-h_+$. Substituting this
into the preceding formula and writing $h=h_+$
gives
\[
 a|_{\OO}=u-2h,
\]
as asserted.
\end{proof}
\section{Minimizing geodesics to a midpoint}
\label{sec:midpoints}

By Proposition~\ref{SS2U}, every shortest nonconstant
geodesic loop for $g$ is also a shortest nonconstant
geodesic loop for $Q$. We now compare the families of
minimizing geodesics from the identity to the midpoints
of these loops.
As in the introduction, we write $h(Y)=\exp_G(\pi Y)$ and parametrize
all paths to a midpoint on $[0,\pi]$. For a metric $g$, let
$\mathcal M_g(q)$ denote the family of constant speed minimizing
geodesics from $e$ to $q$ on this interval. Write $2r$ for the least
positive length of a geodesic loop at $e$ for $g$, so that $C$ consists
of the loops of this length parametrized on $[0,2\pi]$.

The main step is to show that every minimizing geodesic
to a point of $h(C)$ extends to a loop in $C$. The key
observation is that each such midpoint realizes the
distance from the identity to its entire conjugacy
class.

\begin{proposition}\label{SS3}
For every nonidentity involution $p$ we have $d_g(e,p)\ge r$,
with equality whenever $p\in h(C)$. For every $q\in h(C)$ the
family $\mathcal M_g(q)$ is a closed connected surface, and each
of its members doubles by left translation by $q$ to a loop in $C$.
Along every such loop the only interior conjugate time is $\pi$,
of multiplicity two. Moreover, the kernel of $dh$ on $C$ coincides
with the two-dimensional tangent space to the corresponding fiber.
\end{proposition}

\begin{proof}
Let $\mathcal K$ be the conjugacy class of a nonidentity involution.
Recall from the proof of Corollary~\ref{DY} that every shortest path
from $e$ to $\mathcal K$, parametrized on $[0,\pi]$, joins smoothly
with its left translate by its endpoint to form a nonconstant
geodesic loop. Indeed, the first variation with endpoint on
$\mathcal K$ and the conservation law \eqref{body} give equality of
the initial and terminal velocities after left translation to the
identity. The resulting loop has length $2d_g(e,\mathcal K)$, which
is at least $2r$. In particular, $d_g(e,p)\geq r$ for every
$p\in\mathcal K$.

Now let $q=h(Y)$ for $Y\in C$. Since $Y\in\OO$, we have $q^2=e$ and
$q\ne e$. Otherwise $Y/2$ would be a nonzero integral generator of
smaller $Q$-norm. The first half of $\gamma_Y$ has length $r$, so the
preceding inequality implies that $d_g(e,q)=r$ and that $q$ realizes
the distance from $e$ to its conjugacy class. Consequently every
minimizing geodesic from $e$ to $q$ is also a shortest path to this
class. The same doubling argument therefore applies to every such
geodesic and gives a loop of length $2r$ in $C$.
By Proposition~\ref{critical-manifolds}, the family $\mathcal M_g(q)$ is a compact
connected manifold of even dimension. Since $q$ is an involution,
reversing a path and left translating it by $q$ defines the involution
\[
 \eta(t)\longmapsto q\eta(\pi-t)
\]
on this family. It has no fixed points, since a fixed path would
satisfy $\eta(\pi/2)=q\eta(\pi/2)$ and hence $q=e$. In particular,
the family cannot consist of a single point and its dimension is at
least two.

At each $\eta\in\mathcal M_g(q)$ this dimension is, by
Proposition~\ref{critical-manifolds}, precisely the dimension of the space of Jacobi
fields along $\eta$ vanishing at $0$ and $\pi$. By existence and uniqueness of solutions of the Jacobi
equation, each of these fields extends uniquely to a
Jacobi field along the doubled loop vanishing at $0$
and $\pi$. Conversely, restricting any such field to
the first half of the loop gives a Jacobi field along
$\eta$ vanishing at both endpoints. Thus the dimension
of $\mathcal M_g(q)$ equals the multiplicity of the
conjugate point at time $\pi$ along the doubled loop.
The Morse index theorem expresses the
index of the loop as the sum of the multiplicities of its conjugate
points in the open interval $(0,2\pi)$. Since the index is two by
Proposition~\ref{SS1}, the dimension of $\mathcal M_g(q)$ must be
exactly two and there can be no other interior conjugate point.
Note that the nullity at $2\pi$, which determines the dimension of
$C$, does not enter this index calculation.
Restriction to the first half and doubling identify the fiber of
$h$ over $q$ with $\mathcal M_g(q)$. Since both critical manifolds
are embedded by their initial velocities, this identification is
smooth. A vector in the kernel of $dh$ on $C$ corresponds to a
Jacobi field along the whole loop which vanishes also at $\pi$.
Restriction to the first half is injective on such fields, again
by uniqueness for the Jacobi equation. The kernel of $dh$ therefore
has dimension at most two, and as it contains the tangent plane to
the fiber, the two spaces coincide.
\end{proof}

\begin{corollary}\label{SS2H}
For each $q\in h(C)$ one has
\[
 \mathcal M_g(q)=\mathcal M_Q(q)
 =\{\,t\mapsto\exp_G(tY)\text{ on }[0,\pi]\mid
                 Y\in\OO \text{ and }\ h(Y)=q\,\}.
\]
\end{corollary}

\begin{proof}
Since $Q$ satisfies the same hypotheses, we may apply
Proposition~\ref{SS3} to $Q$ with its own shortest positive loop
length. As $q\in h(\OO)$ by Proposition~\ref{SS2U}, the resulting
$Q$-minimum family is precisely the surface described on the right
hand side of the assertion. Every member of $\mathcal M_g(q)$
doubles to a loop in $C\subset\OO$ and therefore belongs to that
surface with the same parametrization. The two families are
embedded by their initial velocities in the same tangent space at
$e$ by Proposition~\ref{critical-manifolds}. Their inclusion is thus an embedding
between manifolds of equal dimension and has open image. Since
$\mathcal M_g(q)$ is compact and $\mathcal M_Q(q)$ is connected,
this image must be all of $\mathcal M_Q(q)$.
\end{proof}

Together, Propositions~\ref{SS1} and~\ref{SS2U} and
Corollary~\ref{SS2H} complete the proof of Theorem~\ref{first-family}.
Note that we compare the full families of parametrized
minimizing geodesics at each midpoint in $h(C)$, without
requiring their lengths to coincide for the two metrics.

The fibers of the midpoint map have a particularly
simple description in terms of the defining
representations of the unitary and symplectic groups
considered in Corollary~\ref{clutch}. We record this
description for later applications. For $\SU(n)$ and $q\in h(C)$,
the $(-1)$-eigenspace of $q$ is a complex two-plane $L$.
The generators $Y\in\OO$ with midpoint $q$ are precisely
those which vanish on $L^\perp$ and whose restrictions
to $L$ are traceless skew-Hermitian endomorphisms
satisfying $Y^2|_L=-I_L$. They thus form a two-sphere
in $\su(L)$.
Similarly, for $\Sp(n)$ the $(-1)$-eigenspace $L$ of $q$
is a quaternionic line. In this case the corresponding
two-sphere in $\spp(L)$ can be identified with the
unit imaginary quaternions by choosing a quaternionic
orthonormal basis of $L$.
By Corollary~\ref{SS2H} and Proposition~\ref{SS3},
the entire sphere of generators belongs to $C$ in
either case.

\subsection{The image of the midpoint map}
While we have determined the geometry of the individual
fibers of the midpoint map, we have not yet studied
the geometry of its image. In the proof of
Theorem~\ref{midpoint-rigidity}, we will need to consider
smooth families of shortest loops whose midpoints vary.
For this purpose, we show that the image of the midpoint
map is itself a smooth submanifold and that the map onto
its image is a submersion.

As before, we identify $C$ with its initial velocities and write
$h(X)=\exp_G(\pi X)$ on $\OO$.

\begin{lemma}\label{midpoint-image}
Let $M=h(C)$. Then
\[
 C=\{X\in\OO\mid h(X)\in M\}.
\]
Moreover, $M$ is a closed connected embedded submanifold of $G$ of
dimension $\dim C-2$, and $h\colon C\to M$ is a submersion.
\end{lemma}

\begin{proof}
Suppose $X\in\OO$ and $q=h(X)\in M$. Its first half is a
$Q$-minimizer to $q$ and therefore a $g$-minimizer by
Corollary~\ref{SS2H}. Doubling this very path by left translation
by $q$ recovers $\gamma_X$ and puts it in $C$ by
Proposition~\ref{SS3}. The other inclusion follows from
Proposition~\ref{SS2U}.

By Proposition~\ref{SS3}, each fiber of $h|_C$ is a connected
surface whose tangent plane is the kernel of $dh|_{TC}$. Thus
$h|_C$ has constant rank $\dim C-2$. Although the constant rank
theorem gives a locally embedded image, it does not by itself rule
out different local images passing through the same point of $M$.
To exclude this, fix $q\in M$ and cover its fiber by constant rank
charts. In each chart the map is a projection onto a local
embedded submanifold through $q$. If two of the charts have a
point of the fiber in common, their images agree in a neighborhood
of $q$, since the image of a smaller chart about the common point
is relatively open in both local submanifolds.
By compactness and connectedness of the fiber, we can choose a
finite such cover whose local images agree near $q$. The complement
of the union of the charts in $C$ is compact and its image does not
contain $q$. After shrinking the neighborhood of $q$, no point of
that complement contributes to the image. Therefore $M$ is an
embedded submanifold near $q$ of dimension $\dim C-2$ and $h|_C$
defines a submersion onto $M$. Finally, $M$ is compact and connected
as the image of $C$.
\end{proof}

\section*{Outline of the proof of Theorem~\ref{midpoint-rigidity}}

We start with the geometry of the two-sphere of minimizing
geodesics from the identity to a midpoint $q\in h(C)$
discussed in the introduction. Using the stationarity of
their generators, we describe the metric operator relative
to the long root subalgebra $\mathfrak s_q$, its centralizer
and the orthogonal complement of their sum
(Lemma~\ref{lem:midpoint-fiber}). In this decomposition,
the obstruction to conjugation by $q$ being an isometry
is given by a single mixed block of the metric operator.
In Proposition~\ref{prop:mixed-form} we show that the
vanishing of this block is equivalent to the condition
on the second fundamental form in the theorem.
It therefore suffices to prove biinvariance under the
assumption that conjugation by $q$ is an isometry.

Conjugation by $q$ fixes each geodesic in the sphere
pointwise. To obtain further information about the
metric, we will construct isometries that act
transitively on the sphere of geodesics. For this purpose we compare how
the energy changes when we move the common endpoint of
the minimizing geodesics or the endpoint of the
corresponding full loops. Pointwise tautness imposes
restrictions on the resulting second variations through
the evenness of the Morse indices
(Lemmas~\ref{lem:sphere-response} and~\ref{lem:middle-index}).
In comparing the two variational problems, we must also
take into account that a full loop can vary within the
first critical manifold while its midpoint moves.
Once these variations have been separated from those
within the midpoint fiber
(Lemmas~\ref{lem:moving-midpoints} and~\ref{lem:transverse-response}),
we can show that right translation by every element of
the connected subgroup with Lie algebra $\mathfrak s_q$
is an isometry (Proposition~\ref{prop:right-action}).
In particular, conjugation by this subgroup now acts
isometrically and transitively on the two-sphere.

These additional isometries allow us to obtain information
about the metric operator that is not directly accessible
from the quadratic form on the adjoint orbit alone.
By composing loops with suitable one-parameter subgroups,
we can interpret a modification of this quadratic form
by a linear term in terms of the energy on a path space
with different endpoints. We show in
Lemma~\ref{lem:shift-orbit} that the resulting functions
are again Morse--Bott with even indices and coindices,
and that every local extremum is global.

The freedom to choose the linear term is particularly
useful when studying the eigenvalues of the metric
operator. Given a direction corresponding to an
extreme eigenvalue on the orthogonal complement of the
Lie algebra of the centralizer of $q$, we choose the
linear term so that this direction belongs to the kernel
of the Hessian at a generator in $\mathfrak s_q$.
By the Morse--Bott property, the direction is then
tangent to a curve of critical points. Studying the
critical point equation along this curve and using the
global extremum property, we obtain bracket identities
as well as bounds on the shifted quadratic form
(Proposition~\ref{prop:extreme}).

It remains to show that all eigenvalues of the metric
operator on this orthogonal complement agree with its
normalized value on $\mathfrak s_q$. A crucial step
is to exclude a particular bracket relation for vectors
corresponding to an extremal eigenvalue different from
this value. Indeed, the relation would give rise to a
subalgebra isomorphic to $\spp(2)$ on which the induced
metric has different coefficients on two quaternionic
lines. The comparison of return maps along a family of
stationary geodesics established in
Lemma~\ref{plane-return} rules this out. The resulting algebraic obstruction
is established in Lemma~\ref{lem:one-bracket}.

For the unitary and symplectic groups, we use singular
values to show that the excluded bracket relation is
nevertheless forced by the assumption of such an
extremal eigenvalue. The group of type $G_2$ admits
a separate argument using the geometry of the centralizer
(Proposition~\ref{prop:acg}). For the remaining root
systems, the corresponding conclusion is obtained by
evaluating the bounds on the shifted quadratic form
at suitable double rotations in orthogonal subalgebras
(Propositions~\ref{prop:eight-roots} and~\ref{prop:seven-roots}).
Once the metric operator acts as the identity on the directions
transverse to the centralizer in our normalization, the Morse--Bott property
of the original quadratic form and the algebraic
structure of the long root orbit imply that it is scalar
on the entire Lie algebra (Lemma~\ref{lem:flat-orbit}).

\section{The sphere over a midpoint}\label{sec:midpoint-geometry}

We begin by studying the geometry of a single fiber of the
midpoint map on $C$. As explained in the outline of the proof,
we will need to distinguish between variations of a loop
within this fiber and those which move its midpoint.
The description of the fiber in terms of a long root
subalgebra will also provide a decomposition of the metric
operator adapted to the centralizer of the midpoint.

Let $\mathfrak t$ be the Lie algebra of a maximal torus of $G$.
Since $\mathfrak t$ is abelian and the operators $\ad_H$ for
$H\in\mathfrak t$ are skew-adjoint with respect to $Q$, the Lie
algebra $\g$ decomposes orthogonally into their common kernel
$\mathfrak t$ and two-dimensional invariant subspaces on which
the operators act as infinitesimal rotations.
The corresponding signed angular velocities depend linearly
on $H$ and, together with their negatives, define the roots
$\alpha\in\mathfrak t^*$.
We refer to the two-dimensional subspace associated with
a pair of opposite roots $\pm\alpha$ as the corresponding
real root plane.
The inner product $Q$ identifies each root $\alpha$ with a vector
$\alpha^\sharp\in\mathfrak t$ satisfying
$\alpha(H)=Q(\alpha^\sharp,H)$ for all $H\in\mathfrak t$.
By the length of a root $\alpha$ we mean the $Q$-norm of
$\alpha^\sharp$. The corresponding coroot is then given by
\[
 H_\alpha=\frac{2\alpha^\sharp}{|\alpha^\sharp|^2}.
\]
The root plane together with the line spanned by $H_\alpha$
forms a subalgebra isomorphic to $\su(2)$, which we call the
root subalgebra associated with $\alpha$. If $\g$ is simple,
the roots of maximal length are called long roots, including
the case in which all roots have the same length.

Unless otherwise indicated, throughout the proof of
Theorem~\ref{midpoint-rigidity} we assume that $G$ is
compact and simply connected with simple Lie algebra
and that $g$ is pointwise taut and left invariant. As in the introduction, we normalize $Q$ so that
the shortest nonzero integral generators have length one.
Identifying $C$ with its generators, we have
\[
 C=\{X\in\OO\mid q_P(X)=\min_{\OO}q_P\}.
\]
Indeed, every minimum of $q_P$ on $\OO$ is stationary and
therefore generates a nonconstant geodesic loop for $g$.
Conversely, the generators in $C$ belong to $\OO$ and realize
the first positive critical value of the based energy.
By rescaling $g$, we may assume that the common value of
$q_P$ on $C$ is one. Unless otherwise indicated, all norms,
orthogonal complements and adjoints in the Lie algebra
are taken with respect to $Q$.

\begin{lemma}\label{lem:midpoint-fiber}
For every $q\in h(C)$ the fiber of $h$ in $C$ is the unit
sphere of a long root subalgebra
$\mathfrak s=\mathfrak s_q$ isomorphic to $\su(2)$.
Denote by $\mathfrak z=Z_{\g}(\mathfrak s)$ its centralizer
in the Lie algebra and put
\[
 \mathfrak k=\mathfrak s\oplus\mathfrak z
 \qquad\text{and}\qquad
 \mathfrak m=\mathfrak k^\perp.
\]
Then $\mathfrak k$ is the Lie algebra of $Z_G(q)$, and
with respect to the decomposition
$\g=\mathfrak s\oplus\mathfrak z\oplus\mathfrak m$ we have
\begin{equation}\label{eq:midpoint-block}
 \Ad_q=\diag(I,I,-I)
 \qquad\text{and}\qquad
 P=\begin{pmatrix}
 I&T^*&0\\
 T&A&R^*\\
 0&R&B
 \end{pmatrix}.
\end{equation}
Whenever the dependence on the midpoint needs to be
made explicit, we write $R(q)$ for the mixed block $R$.
Moreover, the operators $U_X=\ad_X|_{\mathfrak m}$ for
$X\in\mathfrak s$ satisfy the identity
\[
 U_XU_Y=-Q(X,Y)I+U_{[X,Y]/2}
 \qquad\text{for all }X,Y\in\mathfrak s.
\]
\end{lemma}

\begin{proof}
Fix $X\in C$ with $h(X)=q$ and choose a maximal torus
whose Lie algebra contains $X$. By
Proposition~\ref{SS1}, the loop generated by
$X$ has index two for the biinvariant metric $Q$.
On a real rotation plane of $\ad_X$ with positive
angular speed $j$, the conjugate times in the interior
of the loop are given by $2\pi l/j$ for $0<l<j$.
This follows from the differential of the group
exponential. Moreover, the angular speeds are integers
since $\exp_G(2\pi X)=e$ and hence
$\exp(2\pi\ad_X)=I$.
As each such plane contributes $2(j-1)$ to the index,
there is precisely one rotation plane of speed two,
whereas all other nonzero speeds are one.

In terms of the root decomposition just described,
the distinguished plane
corresponds to a pair of opposite roots $\pm\alpha$.
Choose the sign so that $\alpha(X)=2$ and let $H_\alpha$
be the corresponding coroot. The coroot formula gives
\[
 Q(H_\alpha,X)
 =\frac{2\alpha(X)}{|\alpha^\sharp|^2}
 =|H_\alpha|^2.
\]
Since $|X|=1$, the Cauchy--Schwarz inequality implies
that $|H_\alpha|\leq1$.
On the other hand, we can identify the corresponding
root subalgebra with $\su(2)$ in such a way that
$H_\alpha$ corresponds to the diagonal matrix with
entries $\ii$ and $-\ii$. Integrating this identification
to a homomorphism from $\SU(2)$ into $G$ therefore gives
$\exp_G(2\pi H_\alpha)=e$.
By the minimality of the norm of $X$, we must therefore
have $|H_\alpha|=1$ and hence $H_\alpha=X$.
As the lengths of the coroots are inversely proportional
to the lengths of the corresponding roots, the same
minimality implies that $\alpha$ is a long root.

Let $\mathfrak s$ be the corresponding root subalgebra.
Choose an orthonormal basis $Y,Z$ of the distinguished
root plane such that $[X,Y]=2Z$.
Since $\mathfrak s$ is a root subalgebra and $Q$ is
invariant, we also have $[Y,Z]=2X$ and $[Z,X]=2Y$.
Every vector commuting with $X$ preserves the
distinguished rotation plane of $\ad_X$ and acts on it
by an infinitesimal rotation. For $V\in Z_{\g}(X)$
the coefficient of this rotation is
\[
 Q([V,Y],Z)=Q(V,[Y,Z])=2Q(V,X).
\]
Consequently, a vector commuting with $X$ and orthogonal
to it also commutes with $Y$ and $Z$, and hence with
$\mathfrak s$. We thus obtain
\[
 Z_{\g}(X)=\R X\oplus\mathfrak z.
\]

Since $\Ad_q=\exp(\pi\ad_X)$, the description of the
angular speeds shows that $\Ad_q$ acts as the identity
on $\mathfrak s\oplus\mathfrak z$ and as minus the
identity on $\mathfrak m$.
In particular, $\mathfrak k$ is the Lie algebra of
$Z_G(q)$. Moreover, $\mathfrak m$ is invariant under
the adjoint action of $\mathfrak s$, and on this space
we have $U_X^2=-I$.
Since the adjoint action of the connected subgroup
with Lie algebra $\mathfrak s$ is transitive on its
unit sphere, the same identity holds for every unit
vector in $\mathfrak s$. By homogeneity and polarization
we obtain
\[
 U_XU_Y+U_YU_X=-2Q(X,Y)I.
\]
Together with the commutator identity
$[U_X,U_Y]=U_{[X,Y]}$, this proves the asserted product
formula.

It remains to identify the whole midpoint fiber and
to describe the metric operator. The conjugates of
$X$ under the connected subgroup with Lie algebra
$\mathfrak s$ form its unit sphere $S(\mathfrak s)$.
All these generators have the same midpoint $q$,
since $q$ is the image of the central element $-I$
under the homomorphism from $\SU(2)$ described above.
Moreover, $q\ne e$ since otherwise $X/2$ would be
integral, contrary to the minimality of the norm of $X$.
As any nontrivial kernel of this homomorphism would
contain $-I$, the homomorphism is injective.

By Proposition~\ref{SS3} and
Corollary~\ref{SS2H}, the initial velocities
of the minimizing geodesics from $e$ to $q$ coincide
for the two metrics and form a connected
two-dimensional manifold.
The sphere $S(\mathfrak s)$ is contained in this
manifold. Since it is compact and has the same
dimension, it is both open and closed in the manifold.
It therefore coincides with the whole midpoint fiber.
In particular, the restriction of $q_P$ to
$S(\mathfrak s)$ is one. By homogeneity and polarization,
the orthogonal projection of $P|_{\mathfrak s}$
onto $\mathfrak s$ is the identity.
Furthermore, every unit vector $V\in\mathfrak s$
is stationary, so that
\[
 PV\in Z_{\g}(V)=\R V\oplus\mathfrak z.
\]
Thus $P$ has no component from $\mathfrak s$ to
$\mathfrak m$. Since $P$ is self-adjoint with respect
to $Q$, the component in the opposite direction
vanishes as well. This gives the asserted form of $P$
in \eqref{eq:midpoint-block}.
\end{proof}

If $\mathfrak m=0$, then $\g=\mathfrak s\oplus\mathfrak z$
with $\mathfrak s$ an ideal in $\g$. By simplicity we
have $\g=\mathfrak s$, and Lemma~\ref{lem:midpoint-fiber}
already gives $P=I$.
Otherwise, the action of $\mathfrak z$ on $\mathfrak m$
is faithful. Indeed, since $[\mathfrak k,\mathfrak m]
\subseteq\mathfrak m$, the subalgebra generated by
$\mathfrak m$ is invariant under the adjoint action
of $\mathfrak k$. As it contains $\mathfrak m$ and
$\g=\mathfrak k\oplus\mathfrak m$, it is a nonzero
ideal in $\g$. By simplicity, it therefore coincides
with $\g$. Consequently, any element of $\mathfrak z$
acting trivially on $\mathfrak m$ centralizes the
entire Lie algebra and must vanish.

So far we have considered variations of a loop which
leave its midpoint fixed. To describe those which
move the midpoint, we use the local parametrization
of the conjugacy class of $q$ given by
\[
 u\longmapsto\exp_G(u)q\exp_G(-u)
 \qquad\text{for }u\in\mathfrak m
\]
in a neighborhood of the origin.
Translating the differential at the origin back to
the identity by left translation gives
$\Ad_{q^{-1}}-I=-2I$ on $\mathfrak m$.

Recall from Lemma~\ref{midpoint-image} that $h(C)$
is an embedded submanifold of the conjugacy class of $q$.
In the above chart it can therefore be described locally
as the graph of a smooth map over a subspace
$W\subset\mathfrak m$.
Writing $N=\mathfrak m\ominus W$, we denote this graph
by $\xi(w)$, where $\xi(w)-w\in N$ and
$\xi(w)=w+O(|w|^2)$.
For every midpoint represented by a point $\xi(w)$
of this graph, the corresponding fiber is obtained
from the fiber over $q$ by conjugation with
$\exp_G(\xi(w))$.
Since $C$ contains the entire fiber over each of its
midpoints, we obtain the local parametrization
\begin{equation}\label{eq:midpoint-chart}
 (X,w)\longmapsto\Ad_{\exp_G(\xi(w))}X
 \qquad\text{for }X\in S(\mathfrak s)
 \text{ and }w\text{ near }0\text{ in }W.
\end{equation}
Its inverse is obtained by first determining the
midpoint and then conjugating the corresponding
generator back into $S(\mathfrak s)$.

This parametrization allows us to distinguish the
Jacobi fields arising from the two kinds of variations.
For the geodesic generated by $X\in S(\mathfrak s)$,
denote by $\mathcal K_b(X)$ the initial covariant
derivatives of the Jacobi fields vanishing at both
$0$ and $b$.
By the description of the midpoint fiber, the space
$\mathcal K_\pi(X)$ is identified with the tangent
space to $S(\mathfrak s)$ at $X$.
For the full loop, Proposition~\ref{critical-manifolds}
identifies $\mathcal K_{2\pi}(X)$ with the tangent
space to $C$ at $X$.
Differentiating \eqref{eq:midpoint-chart} in the
second variable at $w=0$ gives the map
$w\mapsto[w,X]=-U_Xw$.
Consequently,
\begin{equation}\label{eq:midpoint-kernels}
 \begin{aligned}
 \mathcal K_\pi(X)&=\mathfrak s\ominus\R X,\\
 \mathcal K_{2\pi}(X)&=
 (\mathfrak s\ominus\R X)\oplus U_XW.
 \end{aligned}
\end{equation}
At this stage we do not yet know whether $W$ is
invariant under the operators $U_X$ and hence whether
the subspace $U_XW$ is independent of the choice of
$X\in S(\mathfrak s)$.

\subsection{The second fundamental form of the centralizer}

We now return to the geometric conditions in
Theorem~\ref{midpoint-rigidity}.
By \eqref{eq:midpoint-block}, conjugation by $q$ is
an isometry precisely when the mixed block
$R\colon\mathfrak z\to\mathfrak m$ of the metric
operator vanishes.
The following proposition shows that this block
can already be detected by evaluating the second
fundamental form of the centralizer at the identity
on the initial velocity of a single minimizing
geodesic to $q$ and vectors in $\mathfrak z$.

\begin{proposition}\label{prop:mixed-form}
Let $q\in h(C)$ and put $K=Z_G(q)^0$.
For any fixed $X\in S(\mathfrak s)$, the condition
\[
 \mathrm{II}_q(X,Y)=0
 \qquad\text{for all }Y\in\mathfrak z
\]
is equivalent to $R=0$ and hence to conjugation by
$q$ being an isometry. In this case $K$ is totally
geodesic.
\end{proposition}

\begin{proof}
Fix $X\in S(\mathfrak s)$ and use the decomposition
of the metric operator in \eqref{eq:midpoint-block}.
Write $J=\ad_X|_{\mathfrak s}$ and put $D=A-TT^*$.
The operator $D$ is positive definite by the positive
definiteness of $P$. We will also use the operator
\[
 L_X:=\ad_{TX}|_{\mathfrak z}+TJT^*,
\]
which is skew-adjoint with respect to $Q$.

Since $[X,Y]=0$ for every $Y\in\mathfrak z$,
the Koszul formula for the corresponding left
invariant vector fields gives
\[
 2P\nabla_XY=[X,PY]+[Y,PX].
\]
The second fundamental form $\mathrm{II}_q(X,Y)$
vanishes precisely when $\nabla_XY$ belongs to
the tangent space $\mathfrak k$ of $K$ at the
identity. By the above formula, this is equivalent to
\[
 [X,PY]+[Y,PX]\in P\mathfrak k.
\]
Using the form of $P$ and the definition of $J$,
we can write the left-hand side as
\[
 (JT^*Y,-[TX,Y],U_XRY)
\]
with respect to the decomposition
$\g=\mathfrak s\oplus\mathfrak z\oplus\mathfrak m$.
A vector $(b,c,d)$ belongs to $P\mathfrak k$ precisely
when $d=RD^{-1}(c-Tb)$, as follows by solving for
the first two components of a vector in
$P(\mathfrak s\oplus\mathfrak z)$.
Consequently, the condition on the second fundamental
form for all $Y\in\mathfrak z$ is equivalent to
\begin{equation}\label{eq:normal-test}
 U_XR+RD^{-1}L_X=0.
\end{equation}

To conclude from this identity that $R=0$, we will
use the fact that the full loop generated by $X$
has index two. More precisely, we show that
\[
 \kappa_X:=\|D^{-1/2}L_XD^{-1/2}\|<1.
\]
Here and in what follows we may assume that
$\mathfrak z\ne0$, since otherwise $R=0$ already.

Consider the loop $\gamma_X$ on $[0,2\pi]$ and
a variation of the form
$\gamma_X(t)\exp_G(\epsilon v(t))$, where $v$
vanishes at both endpoints.
As in the derivation of the index form in
Section~\ref{stationaryreturn}, the first derivative
of the left-trivialized velocity with respect to
$\epsilon$ at zero is $w=\dot v+[X,v]$ and its
second derivative is $[w,v]$. Hence the integrand
of the index form is
\begin{equation}\label{eq:body-index}
 Q(Pw,w)+Q(PX,[w,v]).
\end{equation}

We first restrict the index form to vector fields
of the form $v=a+z$, where $a$ takes values in
$\mathfrak s$ and $z$ in $\mathfrak z$, with both
vanishing at the endpoints.
Since $w$ also takes values in $\mathfrak k$,
the mixed component $R\dot z$ of $Pw$ does not
contribute to the first term of \eqref{eq:body-index}.
This does not require the full Jacobi equation
to preserve $\mathfrak k$.
Putting $u=a+T^*z$, we can write the first term
of \eqref{eq:body-index} as
\[
 |\dot u+Ja|^2+Q(D\dot z,\dot z),
\]
whereas the second term becomes
\[
 -Q(\dot a,Ja)-|Ja|^2+Q([TX,\dot z],z).
\]
Combining these expressions and substituting
$a=u-T^*z$ gives
\begin{align*}
 &|\dot u|^2+Q(\dot u,Ju)
   +Q(D\dot z,\dot z)+Q(L_X\dot z,z)\\
 &\hspace{35mm}
   -\frac{d}{dt}Q(u,JT^*z).
\end{align*}
The last term integrates to zero because the
fields vanish at both endpoints. In particular,
the contributions involving $u$ and $z$ separate
in the resulting index form.

On the plane $\mathfrak s\ominus\R X$, the operator
$J$ generates rotations of angular speed two.
Hence the substitution $u=e^{-tJ/2}b$ transforms
the first two terms into $|\dot b|^2-|b|^2$.
For fields vanishing at both endpoints of
$[0,2\pi]$, the first sine mode has frequency
$1/2$. Allowing its coefficient to vary in
$\mathfrak s\ominus\R X$ therefore gives a
two-dimensional negative definite subspace
of the index form.
Since the full loop has index two, this subspace
already accounts for all negative directions.

As the contributions from $u$ and $z$ separate,
every field satisfying $u=0$ is orthogonal to
this negative subspace with respect to the index
form. Consequently, the index form is nonnegative
on such fields.
In fact, we claim that the index form is strictly
positive on every nonzero field of this kind.
Otherwise, by polarization on the nonnegative
orthogonal complement of the negative subspace,
a field with value zero would belong to the
kernel of the full index form and thus be a
Jacobi field vanishing at both endpoints.
Since it takes values in $\mathfrak k$,
its initial derivative belongs to
\[
 \mathcal K_{2\pi}(X)\cap\mathfrak k
 =\mathfrak s\ominus\R X
\]
by \eqref{eq:midpoint-kernels}.
It follows that $\dot z(0)=0$ and, since $u=0$,
also that $\dot a(0)=0$.
By uniqueness for the Jacobi equation the field
must vanish identically, proving strict positivity.

We can now derive the required bound on $\kappa_X$.
If $\kappa_X=0$, there is nothing to prove.
Otherwise, since $D^{-1/2}L_XD^{-1/2}$ is skew-adjoint,
there is an invariant two-dimensional subspace on
which it acts as $\kappa_XJ_0$, with $J_0$ an
orthogonal complex structure.
For a nonzero vector $b$ in this subspace we
consider the field determined by
\[
 u=0
 \qquad\text{and}\qquad
 D^{1/2}z=e^{tJ_0}b-b.
\]
It vanishes at both endpoints and its index form
has value
\[
 2\pi(1-\kappa_X)|b|^2.
\]
By the strict positivity established above,
this value must be positive, which proves
$\kappa_X<1$.

Finally, multiplying \eqref{eq:normal-test} on
the right by $D^{-1/2}$ and using that $U_X$
is orthogonal, we obtain
\[
 \|RD^{-1/2}\|
 \leq\kappa_X\|RD^{-1/2}\|.
\]
As $\kappa_X<1$ and $D$ is invertible, this is
only possible if $R=0$.
By \eqref{eq:midpoint-block}, the vanishing of
$R$ is equivalent to $P$ commuting with $\Ad_q$
and hence to conjugation by $q$ being an isometry.
Conversely, if conjugation by $q$ is an isometry,
the identity component of its fixed point set
is totally geodesic.
In particular, $\mathrm{II}_q$ vanishes identically.
\end{proof}

\section{Varying the endpoint of a sphere of geodesics}\label{sec:endpoint-variation}

Having described the sphere of minimizing geodesics
over a midpoint, we now study how the energy changes
when their common endpoint is varied.
If we move the common endpoint in a direction in which
the first variation vanishes for every geodesic in the
sphere, we need to consider the second-order term in
the variation of the energy. This gives rise to a family
of quadratic forms parametrized by the sphere of
geodesics.
We will use the evenness of the Morse indices to obtain
restrictions on the dependence of these forms on the
individual geodesic.

The endpoint calculation also applies to a sphere of higher
index. Until we return to the first critical manifold below, we
require neither that the sphere lie in $C$ nor that its midpoint
act isometrically by conjugation.
We retain the hypotheses on $G$ and $g$ of
Section~\ref{sec:midpoint-geometry} and normalize $Q$
so that the coroots associated with long roots have
length one.
We consider a long root subalgebra $\mathfrak s$ and
assume that $P$ has the form in \eqref{eq:midpoint-block},
where the normalization of $P$ is relative to the sphere
under consideration.

\subsection{The action of a long root subgroup}\label{root-action}
Write $\mathfrak z$ for the centralizer of $\mathfrak s$,
$\mathfrak m$ for the orthogonal complement of their sum and
$q=\exp_G(\pi X)$ for $X\in S(\mathfrak s)$. This element is
independent of $X$ since it is the image of the central
involution in the corresponding simply connected root group.
We first explain why the description of the
adjoint action of $\mathfrak s$ obtained in
Lemma~\ref{lem:midpoint-fiber} remains valid
for an arbitrary choice of a long root.
Every unit vector $H\in\mathfrak s$ is conjugate
to the coroot $H_\alpha$ associated with the chosen
long root $\alpha$, so it suffices to study the
eigenvalues of $\ad_{H_\alpha}$.
By the coroot formula, for any root $\beta$ we have
\[
 |\beta(H_\alpha)|
 =\frac{2|Q(\beta^\sharp,\alpha^\sharp)|}
        {|\alpha^\sharp|^2}
 \leq 2.
\]
Here we have used the Cauchy--Schwarz inequality
and the maximality of the length of $\alpha$.
Equality holds only for $\beta=\pm\alpha$.
Moreover, the root values on $H_\alpha$ are integers
since $H_\alpha$ is an integral generator.

Thus, in the decomposition of the complexified
Lie algebra into irreducible representations
of $\mathfrak s$, the adjoint representation
occurs only once and is given by the
complexification of $\mathfrak s$ itself.
The trivial representations correspond to
$\mathfrak z$, whereas all remaining
irreducible representations have highest
weight one.
In particular, for every unit vector
$H\in\mathfrak s$, the operator
$U_H=\ad_H|_{\mathfrak m}$ satisfies $U_H^2=-I$.
As in Lemma~\ref{lem:midpoint-fiber},
polarization and the commutator identity
give
\[
 U_XU_Y=-Q(X,Y)I+U_{[X,Y]/2}
 \qquad\text{for all }X,Y\in\mathfrak s.
\]
Moreover, the adjoint action of $\exp_G(\pi H)$
is the identity on $\mathfrak s\oplus\mathfrak z$
and minus the identity on $\mathfrak m$.
In particular,
$[\mathfrak m,\mathfrak m]\subset
\mathfrak s\oplus\mathfrak z$.

\subsection{The second variation with respect to the endpoint}\label{endpoint-response}
To describe the endpoint variations for which the
first variation of the energy vanishes, put
$\mathcal V=\mathfrak z\oplus\mathfrak m$ and define
\[
 \iota(z,y):=(-T^*z,z,y)
 \qquad\text{for }(z,y)\in\mathcal V.
\]
By the form of $P$ in \eqref{eq:midpoint-block},
the image of $\iota$ is precisely
$(P\mathfrak s)^\perp$.
Moreover, writing $\Sigma=\diag(I,-I)$ on $\mathcal V$,
we have $\Ad_q\iota=\iota\Sigma$.

For either $b=\pi$ or $b=2\pi$, the geodesics generated
by the vectors $X\in S(\mathfrak s)$ have a common
endpoint $q_b=\exp_G(bX)$.
To describe the adjoint action of this endpoint on
the directions of variation, we write
$\Sigma_\pi=\Sigma$ and $\Sigma_{2\pi}=I$.

\begin{lemma}\label{lem:sphere-response}
Suppose that, for a given $b\in\{\pi,2\pi\}$, the
geodesics parametrized by $S(\mathfrak s)$ form a
connected component of the critical set of the energy
on paths from $e$ to $q_b$.
For $Y\in\mathcal V$ and $a\in\mathfrak s$, vary
the terminal endpoint according to
\begin{equation}\label{eq:moving-end}
 q_b\exp_G(\epsilon\iota Y+\epsilon^2 a).
\end{equation}
After solving the normal critical point equations,
the resulting reduced energy on $S(\mathfrak s)$
is given by
\begin{equation}\label{eq:sphere-variation}
 E_0+\epsilon^2
 \bigl(\tfrac12Q(B_b(X)Y,Y)+Q(X,a)\bigr)
 +O_{C^2}(\epsilon^3),
\end{equation}
where $E_0$ is the energy of the original geodesics
and $B_b(X)$ is a self-adjoint operator on $\mathcal V$.

For $b=2\pi$, the operator $B_b(X)$ is independent
of $X$ and will be denoted by $\Lambda$.
For $b=\pi$, it has the form
\[
 B_\pi(X)=E+W_X
 \qquad\text{with}\qquad
 E=E_{\mathfrak z}\oplus E_{\mathfrak m},
\]
where $E$ is independent of $X$ and $W_X$ depends
linearly on $X$ and has only off-diagonal components
with respect to $\mathcal V=\mathfrak z\oplus\mathfrak m$.
If, in addition, conjugation by $q$ is an isometry,
then $W_X=0$ for every $X\in S(\mathfrak s)$.
\end{lemma}

\begin{proof}
As in the proof of Proposition~\ref{critical-manifolds},
we use a finite-dimensional approximation of the path
space by broken geodesics. By compactness of the sphere
of geodesics, a single sufficiently fine subdivision of
$[0,b]$ can be chosen so that every segment of every
geodesic in the family lies in a convex normal
neighborhood and has no conjugate points.
We can then regard the energy as a function of the
interior vertices, with the terminal endpoint as an
additional parameter.
The index and nullity are unchanged by this reduction
since the fields vanishing at all subdivision points
are orthogonal to the piecewise Jacobi fields with
respect to the index form and the restriction of the
index form to these fields is positive definite.

For $\epsilon=0$, the kernel of the Hessian is precisely
the tangent space to the sphere by
Proposition~\ref{critical-manifolds}.
In a tubular neighborhood of the sphere, we can therefore
solve the normal critical point equations for small
$\epsilon$ by the implicit function theorem.
The Hessian $D_\perp$ in the normal directions is
invertible, and its index is even.

The first variation of the energy in the endpoint
direction $\iota Y$ vanishes for every $X$ in the sphere,
since
\[
 Q(PX,\iota Y)=0.
\]
If we denote the coefficient of $\epsilon^2$ in the
reduced energy for $a=0$ by $f_Y(X)$, then the
corresponding coefficient for arbitrary $a$ is
$f_Y(X)+Q(X,a)$ since $Q(PX,a)=Q(X,a)$.
Smooth dependence of the solutions of the normal
critical point equations on $\epsilon$ and $X$,
together with compactness of the sphere, gives the
remainder estimate in \eqref{eq:sphere-variation}
in the $C^2$-norm.

To compare the endpoint variations on the half and
full intervals, it will be useful to express $f_Y(X)$
in terms of Jacobi fields.
Denote by $b_Y$ the mixed derivative of the energy
in the normal and endpoint directions.
Solving the normal critical point equations changes
the second derivative of the energy with the interior
vertices fixed by the term
$-b_Y^*D_\perp^{-1}b_Y$.
Since $b_Y$ depends linearly on $Y$, it follows that
$f_Y(X)$ is quadratic in $Y$.

The infinitesimal variation obtained by solving the
normal equations also satisfies the linearized
critical point equations in the tangential directions
of the sphere.
Indeed, the mixed derivative in these directions is
the differential on the sphere of the first variation
in the endpoint direction $\iota Y$, which vanishes
identically.
Thus the linearized critical point equations hold
at all interior subdivision points. They express
the agreement of the derivatives of the piecewise
Jacobi field on either side of each subdivision
point, so the resulting field is a Jacobi field
on the entire interval $[0,b]$.

Any two Jacobi fields with the prescribed endpoint
values differ by a field in the kernel of the index
form.
Adding such a field does not change the second
derivative of the energy, since the mixed derivative
in the tangent directions of the sphere vanishes.
Consequently, $2f_Y(X)$ can be computed as the second
derivative of the energy using any Jacobi field with
the prescribed endpoint values.

We now use the evenness of the Morse indices to
restrict the dependence of $f_Y$ on $X$.
Suppose that the Hessian of $f_Y$ with respect to the
round metric on the sphere has two distinct eigenvalues
at some point $X$.
By choosing the tangential component of $a$ suitably,
we can arrange that $X$ is a critical point of the
function
\[
 f_Y+Q(\,\cdot\,,a).
\]
Moreover, the Hessian of the linear height function
$Q(\,\cdot\,,a)$ at $X$ is $-Q(X,a)$ times the round
metric.
We may therefore choose the remaining component of
$a$ so that $Q(X,a)$ lies strictly between the two
eigenvalues of the Hessian of $f_Y$.

With this choice, $X$ is a nondegenerate saddle point
of $f_Y+Q(\,\cdot\,,a)$.
Since the reduced energy, after subtraction of $E_0$
and division by $\epsilon^2$, converges to this function
in the $C^2$-norm, the saddle persists for sufficiently
small nonzero $\epsilon$.
The corresponding critical point of the full energy
has index equal to the sum of the normal index and one.
Since the normal index is even, this contradicts the
evenness of the indices for arbitrary prescribed endpoints
established in Proposition~\ref{critical-manifolds}.
It follows that the Hessian of $f_Y$ is a multiple of
the round metric at every point, that is,
$\nabla^2f_Y=\psi g_{S^2}$ for some smooth function $\psi$.
Taking the divergence of this identity and using
$\operatorname{Ric}=g_{S^2}$ gives
$d(\psi+f_Y)=0$.
After subtracting a constant, we may thus assume that
$\nabla^2f_Y=-f_Yg_{S^2}$.
Along every unit speed great circle, the resulting
function satisfies the differential equation $f''=-f$.
Its value and gradient at one point determine it on
the entire sphere and agree with those of the restriction
of a suitable linear function on $\mathfrak s$.
Hence $f_Y$ is the restriction of an affine function.
Since $f_Y(X)$ is quadratic in $Y$, polarization
gives a self-adjoint operator $B_b(X)$ satisfying
$2f_Y(X)=Q(B_b(X)Y,Y)$ and depending affinely on $X$.

To determine its constant and linear parts, we use
reversal of the paths followed by left translation
of their new initial point to $e$.
This operation preserves the energy and replaces the
terminal endpoint by its inverse.
For the variation \eqref{eq:moving-end} with $a=0$,
it therefore replaces $X$ by $-X$ and $Y$ by
$-\Sigma_bY$.
Since the second derivative of the reduced energy is
independent of the choice of Jacobi field, we obtain
\[
 B_b(-X)=\Sigma_bB_b(X)\Sigma_b.
\]

For $b=2\pi$ we have $\Sigma_b=I$, so that the linear
part of $B_b(X)$ vanishes.
For $b=\pi$, the constant part commutes with $\Sigma$,
whereas the linear part anticommutes with $\Sigma$.
Thus the constant part preserves $\mathfrak z$ and
$\mathfrak m$, while the linear part has only
off-diagonal components, as asserted.

Finally, if conjugation by $q$ is an isometry, it
preserves each of the geodesics in the sphere and
replaces the endpoint direction $\iota Y$ by
$\iota\Sigma Y$.
Invariance of the energy then gives
$B_\pi(X)=\Sigma B_\pi(X)\Sigma$, so that the
off-diagonal part vanishes.
\end{proof}

\subsection{The linearized endpoint equations}\label{endpoint-differential}
In order to compare the quadratic forms obtained on
the half and full intervals, we now express them
in terms of the solutions of the Jacobi equation.
In particular, we will need to relate the initial
momentum variation of a Jacobi field to its
terminal value and terminal momentum variation.

Put $D=A-TT^*$ and
$L_X=\ad_{TX}|_{\mathfrak z}+T\ad_X|_{\mathfrak s}T^*$.
On $\mathcal V$ we define $U=0\oplus U_X$ and
on $\mathfrak m$ we put $j_X=U_X+\ad_{TX}|_{\mathfrak m}$.
The operators occurring in the reduced Jacobi equation
will be
\begin{equation}\label{eq:transverse-system}
 S:=\iota^*P\iota=
 \begin{pmatrix}
 D&R^*\\
 R&B
 \end{pmatrix}
 \qquad\text{and}\qquad
 \mathcal J:=\iota^*\ad_{PX}\iota=L_X\oplus j_X.
\end{equation}
In particular, $S$ is positive definite, whereas
$U$ and $\mathcal J$ are skew-adjoint.

\begin{lemma}\label{lem:endpoint-equations}
Let $v$ be a Jacobi field along $\gamma_X$, translated
to the identity by left translations, with $v(0)=0$.
Denote the corresponding momentum variation by
$p=P(\dot v+[X,v])$ and put $r=\iota^*p$.
Then $r$ satisfies the differential equation
$\dot r=\mathcal A r$, where
$\mathcal A=\mathcal JS^{-1}-U$.
Moreover,
\begin{equation}\label{eq:reduced-evolution}
 (v_{\mathfrak z},v_{\mathfrak m})(b)=M_b r(0)
 \qquad\text{with}\qquad
 M_b=\int_0^b e^{(t-b)U}S^{-1}e^{t\mathcal A}\,\dd t.
\end{equation}
For $b=\pi$ or $b=2\pi$, the endpoint condition
$v(b)=\iota Y$ is equivalent to
$p_{\mathfrak s}(0)\perp X$ and $M_b r(0)=Y$.

On any subspace of endpoint directions in $\mathcal V$
for which there exist Jacobi fields with the prescribed
endpoint values, the corresponding second variation
satisfies
\begin{equation}\label{eq:endpoint-momentum}
 \begin{aligned}
 r(b)-\Sigma_b r(0)&=\mathcal JY,\\
 Q(B_b(X)Y,Y')&=
 Q\bigl(r(b)-\tfrac12\mathcal JY,Y'\bigr).
 \end{aligned}
\end{equation}
Here the second equation describes the bilinear form
on the chosen subspace.
If the hypotheses of Lemma~\ref{lem:sphere-response}
are satisfied, then $M_b$ is invertible and the second
equation gives the bilinear form in
\eqref{eq:sphere-variation} on all of $\mathcal V$.
\end{lemma}

\begin{proof}
Writing $w=\dot v+[X,v]$ and $J=\ad_X|_{\mathfrak s}$,
we recall from the linearization of the geodesic
equation that the momentum variation $p=Pw$
satisfies
\[
 \dot p=[p,X]+[PX,w].
\]
With respect to the decomposition
$\g=\mathfrak s\oplus\mathfrak z\oplus\mathfrak m$,
this equation reads
\begin{align*}
 \dot p_{\mathfrak s}&=-JT^*\dot v_{\mathfrak z},\\
 \dot p_{\mathfrak z}&=[TX,\dot v_{\mathfrak z}],\\
 \dot p_{\mathfrak m}&=-U_Xp_{\mathfrak m}
                       +j_Xw_{\mathfrak m}.
\end{align*}
By the definition of $\iota$ and the block
decomposition of $P$, we have
\[
 r=(p_{\mathfrak z}-Tp_{\mathfrak s},p_{\mathfrak m})
   =S(w_{\mathfrak z},w_{\mathfrak m}).
\]
Consequently, the above equations give
\[
 \dot r
 =-Ur+\mathcal J(w_{\mathfrak z},w_{\mathfrak m})
 =(\mathcal JS^{-1}-U)r.
\]
This proves the asserted differential equation for $r$.
Since
\[
 (\partial_t+U)(v_{\mathfrak z},v_{\mathfrak m})
 =S^{-1}r,
\]
the solution $r(t)=e^{t\mathcal A}r(0)$ together
with the initial condition $v(0)=0$ yields
\eqref{eq:reduced-evolution} by integration.

To recover the remaining component of the endpoint
value, we use the first equation for
$\dot p_{\mathfrak s}$ above and the identity
$p_{\mathfrak s}=w_{\mathfrak s}+T^*w_{\mathfrak z}$.
Together they give
\[
 (\partial_t+J)(v_{\mathfrak s}+T^*v_{\mathfrak z})
 =p_{\mathfrak s}(0).
\]
On $\mathfrak s\ominus\R X$, the operator $J$
generates rotations with angular speed two, whereas
it vanishes on $\R X$.
Solving this equation with zero initial value,
we therefore obtain, at either $b=\pi$ or $b=2\pi$,
\[
 (v_{\mathfrak s}+T^*v_{\mathfrak z})(b)
 =b\,\pr_{\R X}p_{\mathfrak s}(0).
\]
It follows from the definition of $\iota$ that
$v(b)=\iota Y$ if and only if
$p_{\mathfrak s}(0)\perp X$ and $M_b r(0)=Y$.

Together, $p_{\mathfrak s}(0)$ and $r(0)$ determine
the initial momentum variation uniquely and can be
chosen independently.
When $r(0)=0$, varying $p_{\mathfrak s}(0)$ in
$\mathfrak s\ominus\R X$ gives precisely the Jacobi
fields arising from variations within the sphere.
If these fields exhaust the kernel of the index form,
as in Lemma~\ref{lem:sphere-response}, there can be no
nonzero $r(0)$ with $M_b r(0)=0$.
Hence $M_b$ is injective and, being an endomorphism
of $\mathcal V$, is invertible.

We next express the second variation in terms of
the momentum variation at the endpoint.
Differentiating conservation of spatial momentum
along a variation with $v(b)=\iota Y$ gives
\[
 p(0)=\Ad_{q_b}\bigl(p(b)+[\iota Y,PX]\bigr).
\]
Applying $\iota^*$ to this identity and using
$\Ad_{q_b}\iota=\iota\Sigma_b$ gives the first
equation of \eqref{eq:endpoint-momentum}.

To obtain the second equation, we differentiate
the terminal first variation of the energy in
another endpoint direction $\iota Y'$.
Since the endpoint is varied in the exponential
chart used in \eqref{eq:moving-end}, we must also
take into account the change of this direction
under the differential of the group exponential.
After translation back to the identity by left
translation, the differential of $\exp_G$ at
$\epsilon\iota Y$ in the direction $\iota Y'$ is
given by
\[
 \iota Y'-\tfrac{\epsilon}{2}
 [\iota Y,\iota Y']+O(\epsilon^2).
\]
Thus the derivative of the terminal first variation
has the contribution $Q(p(b),\iota Y')$ from the
momentum variation and the additional contribution
\[
 -\tfrac12Q(PX,[\iota Y,\iota Y'])
\]
from the variation of the endpoint direction.
Using invariance of $Q$ and the definitions of
$r$ and $\mathcal J$, their sum is
\[
 Q\bigl(r(b)-\tfrac12\mathcal JY,Y'\bigr).
\]
This proves the second equation in
\eqref{eq:endpoint-momentum}.

Equivalently, this expression can be obtained from
the polarized second variation by pairing the Jacobi
field with a field attaining the terminal value
$\iota Y'$.
Since both endpoint directions are attainable, we may
choose Jacobi fields vanishing at the initial endpoint
in both arguments.
Integration by parts then gives the same expression.

To see that the result does not depend on the choice
of these Jacobi fields, recall that for two Jacobi
fields $J_1$ and $J_2$ the Wronskian
\[
 g(J_1,\nabla_t J_2)-g(\nabla_t J_1,J_2)
\]
is constant along the geodesic by the Jacobi equation.
In particular, it vanishes if both fields vanish
at the initial endpoint.
If we replace either field by another one with the
same endpoint values, their difference is a Jacobi
field vanishing at both endpoints.
The vanishing of the Wronskian with the Jacobi field
in the other argument then shows that the corresponding
boundary term is zero.
The terms coming from the variation of the endpoint
depend only on the prescribed endpoint directions.
Thus the resulting bilinear form is independent of
the choice of Jacobi fields, and its symmetry follows
from the second variation formula.
\end{proof}

\subsection{The moving midpoint}\label{moving-endpoint}
We now return to a midpoint $q\in h(C)$.
Recall from \eqref{eq:midpoint-kernels} that the
Jacobi fields vanishing at both endpoints of the
full loop need not all vanish at its midpoint.
This distinction is reflected in the relation
between the quadratic forms obtained by varying
the endpoints of the half and full intervals.
The following lemma identifies the kernel of the
constant part $E$ of the half-interval form with
the directions in which the midpoint can move.

\begin{lemma}\label{lem:middle-index}
In the notation of Lemma~\ref{lem:sphere-response}
for $b=\pi$, the operator $E$ is positive semidefinite
and satisfies $\ker E=W\subset\mathfrak m$, where
$W$ is the subspace appearing in
\eqref{eq:midpoint-chart}.
Moreover, the operators $M_\pi$ and $M_{2\pi}$
are related by
\[
 M_{2\pi}=2M_\pi E M_\pi.
\]
In particular, if $W=0$, then $E$ is positive
definite and the full-period form $\Lambda$
satisfies
\begin{equation}\label{eq:common-kernel}
 V_X^*E^{-1}V_X=E-2\Lambda,
 \qquad\text{where }V_X:=W_X-\tfrac12\mathcal J.
\end{equation}
\end{lemma}

\begin{proof}
We first derive the relation between the two
operators $M_\pi$ and $M_{2\pi}$.
For this purpose put $D_X=E+W_X-\mathcal J/2$.
Since the sphere is the entire critical component
for the half interval, $M_\pi$ is invertible by
Lemma~\ref{lem:endpoint-equations}.
Applying the endpoint equations
\eqref{eq:endpoint-momentum} with $b=\pi$,
we therefore obtain
\begin{equation}\label{eq:half-evolution}
 M_\pi^{-1}=\Sigma D_X
 \qquad\text{and}\qquad
 e^{\pi\mathcal A}=(D_X+\mathcal J)M_\pi.
\end{equation}
Splitting the integral in \eqref{eq:reduced-evolution}
at $\pi$ and using $e^{-\pi U}=\Sigma$, we obtain
\begin{align*}
 M_{2\pi}
 &=\Sigma M_\pi+M_\pi e^{\pi\mathcal A}\\
 &=M_\pi(\Sigma D_X\Sigma+D_X+\mathcal J)M_\pi\\
 &=2M_\pi E M_\pi.
\end{align*}
In the last equality we have used that $E$ and
$\mathcal J$ commute with $\Sigma$, whereas $W_X$
anticommutes with $\Sigma$.

Since $M_\pi$ is invertible, this identity gives
$\ker E=M_\pi\ker M_{2\pi}$.
By Lemma~\ref{lem:endpoint-equations}, the latter
space consists precisely of the midpoint values
of the Jacobi fields vanishing at both endpoints
of the full loop, projected onto $\mathcal V$.
The variations within the sphere in
\eqref{eq:midpoint-chart} leave the midpoint fixed,
whereas the variations in the second variable
give the midpoint values $-2w$ after translation
to the identity.
Hence $\ker E=W$.

To prove that $E$ is positive semidefinite, we
once more use the index two of the full loop.
For $Y\in\mathcal V$, choose on the first half
a Jacobi field with initial value zero and terminal
value $\iota Y$, after translation to the
identity.
On the second half, take the reversal of a
corresponding Jacobi field along the geodesic
generated by $-X$.
The two fields have the same value at the
midpoint and thus define a piecewise Jacobi field
vanishing at both endpoints of the full loop.

We can realize this piecewise Jacobi field by
varying the common midpoint along
$\epsilon\mapsto q\exp_G(\epsilon\iota Y)$
while keeping the initial and terminal points of
the full loop fixed. Adding the second variations
of the energies on the two halves therefore gives
the value of the index form of the full loop on
this field, namely
\[
 Q(B_\pi(X)Y,Y)+Q(B_\pi(-X)Y,Y)
 =2Q(EY,Y).
\]
We will show that this value cannot be negative.

The two-dimensional space of Jacobi fields
obtained by varying $X$ within $S(\mathfrak s)$
on the first half consists of fields vanishing
at $0$ and $\pi$.
Extending these fields by zero on the second
half gives a two-dimensional totally isotropic
subspace of the full index form.

Let $V\in\mathfrak s\ominus\R X$ be the initial
velocity variation of such a Jacobi field.
Since this field arises from a variation through
stationary geodesics, the corresponding momentum
variation is constant and equal to $PV$.
By integration by parts on the first half, its
pairing with any field attaining the value $h$
at the midpoint, after translation to the
identity, is therefore given by $Q(PV,h)$.

Since $P$ is invertible and we may prescribe the
midpoint value of a variation of the full loop
arbitrarily, we can choose two additional fields
whose pairings with a basis of the isotropic
subspace form the identity matrix.
On the resulting four-dimensional subspace,
the index form has a matrix of the form
\[
 \begin{pmatrix}
 0&I\\
 I&*
 \end{pmatrix}.
\]
It is nondegenerate and has index two, and
therefore already accounts for the entire index
of the full loop.

The piecewise Jacobi field constructed above
is orthogonal, with respect to the index form,
to the two isotropic fields, since its midpoint
value belongs to
$\iota\mathcal V=(P\mathfrak s)^\perp$.
By adding a suitable linear combination of
these isotropic fields, we can also make it
orthogonal to the other two fields without
changing its value under the index form.
It then belongs to the orthogonal complement
of the four-dimensional subspace.
Since this subspace already has index two,
the index form must be nonnegative on its
orthogonal complement.
Consequently, $2Q(EY,Y)\geq0$, as desired.

Finally, suppose that $W=0$.
By Lemma~\ref{midpoint-image} and connectedness
of $C$, the midpoint fiber then coincides with
the entire first critical manifold.
We can therefore apply Lemma~\ref{lem:sphere-response}
also at $b=2\pi$.
By \eqref{eq:endpoint-momentum}, we have
$\Lambda=M_{2\pi}^{-1}+\mathcal J/2$.
Since $D_X=E+V_X$ and
$\Sigma D_X\Sigma=E-V_X^*$, inverting the
identity $M_{2\pi}=2M_\pi E M_\pi$ and using
\eqref{eq:half-evolution} gives
\[
 2\Lambda-\mathcal J
 =(E-V_X^*)E^{-1}(E+V_X).
\]
Expanding the right-hand side and using
$V_X-V_X^*=-\mathcal J$, we obtain
\eqref{eq:common-kernel}.
\end{proof}

\section{From one midpoint to a group of isometries}\label{sec:right-action}

We now assume that conjugation by a midpoint $q\in h(C)$
is an isometry.
Although this conjugation fixes each of the geodesics
in the midpoint fiber pointwise, we will show that it
already implies the existence of further isometries
which act transitively on the fiber.
More precisely, we establish the following properties
of the metric operator.

\begin{proposition}\label{prop:right-action}
Let $q\in h(C)$ and suppose that $P$ commutes with $\Ad_q$.
Then, in the normalization of Lemma~\ref{lem:midpoint-fiber},
the metric operator has the form
\[
 P=I_{\mathfrak s}\oplus A\oplus B,
\]
where $B\geq I$ and $[B,U_X]=0$ for every $X\in\mathfrak s$.
In particular, the connected subgroup with Lie algebra
$\mathfrak s$ acts isometrically by right translations.
\end{proposition}

To prove the proposition, recall first that our assumption
implies $R=0$ by \eqref{eq:midpoint-block}.
Thus it remains to show that the other mixed block $T$
vanishes and to establish the asserted properties of $B$.
We may assume that $\mathfrak m\ne0$, since otherwise
$P=I$ by the observations following
Lemma~\ref{lem:midpoint-fiber}.

By Lemma~\ref{lem:sphere-response}, conjugation by $q$
being an isometry also implies that $W_X=0$.
Consequently, the second variation on the half interval
is described by the same operator $B_\pi(X)=E$ for
every $X\in S(\mathfrak s)$.
The kernel $W$ of $E$, however, may be nontrivial.
We first investigate its behavior under the
adjoint action of $\mathfrak s$ in order to separate
the corresponding Jacobi fields from the other
variations of the full loop.

\subsection{The directions in which the midpoint moves}

Before investigating the subspace $W$, we derive a
restriction on the mixed block $T$ from the minimizing
property of the geodesics on the half interval.
For this purpose we compare the second variation along
a particularly simple field with that along a Jacobi
field having the same endpoint values.

For $z\in\mathfrak z$ consider the field
$v(t)=t\iota(z,0)/\pi$ on $[0,\pi]$.
Writing $a=T^*z$ and using the notation of
Lemma~\ref{lem:endpoint-equations}, we obtain
\[
 \pi w=(-a-tJa,z,0)
 \qquad\text{and}\qquad
 \pi p=(-tJa,Dz-tTJa,0).
\]
Substituting these expressions into
\eqref{eq:body-index}, the two terms containing
$t^2|Ja|^2$ cancel and integration gives the value
$Q(Dz,z)/\pi$ for the second variation.
On the other hand, the second derivative of the
energy along a Jacobi field with the same endpoint
values is $Q(E_{\mathfrak z}z,z)$.

The difference between these two values is the index
form evaluated on the difference of the two fields.
Indeed, this difference vanishes at both endpoints
and is therefore orthogonal to the Jacobi field with
respect to the index form.
Since the geodesic on the half interval is minimizing,
the difference of the two values is nonnegative.
Moreover, equality holds precisely when the difference
of the fields belongs to the kernel of the index form,
or equivalently when $v$ itself is a Jacobi field.

We can characterize the latter condition directly
by substituting the above expressions for $w$ and $p$
into the linearized geodesic equation, which gives
\[
 \pi(\dot p-[p,X]-[PX,w])=(0,-L_Xz,0).
\]
By the preceding comparison of the second variations,
the operator $D/\pi-E_{\mathfrak z}$ is positive
semidefinite, and its quadratic form vanishes at $z$
precisely when $v$ is a Jacobi field.
Together with the above characterization of this
condition, we obtain
\[
 \ker L_X=\ker(D/\pi-E_{\mathfrak z}).
\]
In particular, the kernel of $L_X$ is independent
of the choice of unit vector $X\in\mathfrak s$.

We use this independence to study the possible ranks
of $T$.
Choose an oriented orthonormal eigenbasis $e_1,e_2,e_3$
of $T^*T$ in $\mathfrak s$ such that
$[e_i,e_j]=2e_k$ for cyclic permutations $(i,j,k)$.
For each $i$ we put $t_i=Te_i$, denote $U_{e_i}$ by
$U_i$ and write $G_i=\ad_{t_i}|_{\mathfrak m}$.
Since $t_i\in\mathfrak z$, each $G_i$ commutes with
all the operators $U_j$.
By the definition of $L_X$ and our choice of basis,
we have $L_{e_i}t_i=0$.
Since the kernel of $L_X$ is independent of $X$,
each $t_i$ belongs to the kernel of every $L_{e_j}$.
Evaluating these identities gives
\begin{equation}\label{eq:coupled-brackets}
 [t_i,t_j]=-2|t_j|^2t_k=-2|t_i|^2t_k
 \qquad\text{for cyclic }(i,j,k).
\end{equation}

It follows that $T$ cannot have rank two.
Indeed, if one of the vectors $t_i$ vanishes,
the identities in \eqref{eq:coupled-brackets}
force at least one of the other two to vanish as well.
If $T$ has rank three, all the vectors $t_i$ have
the same squared norm $c>0$.
In this case we can write
\[
 T=-c\phi
 \qquad\text{with}\qquad
 \phi^*\phi=I/c,
\]
where $\phi\colon\mathfrak s\to\mathfrak z$ is a Lie
algebra homomorphism by \eqref{eq:coupled-brackets}.
Thus, apart from the case $T=0$, we need only consider
the cases of rank one and rank three.

\begin{lemma}\label{lem:moving-midpoints}
Under the assumptions of Proposition~\ref{prop:right-action},
the subspace $W$ introduced in \eqref{eq:midpoint-chart}
is invariant under the adjoint action of $\mathfrak s$.
Moreover, $B$ restricts to the identity on $W$ and
$G_iW=0$ for every $i$.
\end{lemma}

\begin{proof}
Since conjugation by $q$ is an isometry fixing the
identity, it preserves $C$ and hence also $h(C)$.
In the conjugacy chart used in
\eqref{eq:midpoint-chart}, conjugation by $q$ acts
as minus the identity on $\mathfrak m$.
Consequently, the graph parametrization $\xi$ is odd
and in particular satisfies $d^2\xi(0)=0$.

We will use two different Hessians to obtain
information about $W$.
We first study height functions on $C$, using the
evenness of their Morse indices.
We then consider the Hessian of $q_P$ on $\OO$,
whose kernel along $C$ identifies the additional
directions in which the midpoint can move.

For $n\in N$ and a unit vector $X\in\mathfrak s$,
consider the height function on $C$ defined by
the inner product with $U_Xn$ with respect to $Q$.
Recall that the differential of the parametrization
in \eqref{eq:midpoint-chart} at $(X,0)$ is
\[
 (v,w)\longmapsto v-U_Xw
 \qquad\text{for }v\in T_XS(\mathfrak s)
 \text{ and }w\in W.
\]
Since $U_X$ is orthogonal on $\mathfrak m$ and
$N=W^\perp\cap\mathfrak m$, the vector $U_Xn$ is
orthogonal to $T_XC$.
Thus the height function is critical at $X$.
Moreover, the above differential identifies the
metric induced by $Q$ with the product metric
on $T_XS(\mathfrak s)\oplus W$.

The restriction of the Hessian to the sphere
directions vanishes because the height function
vanishes on the entire sphere.
Its restriction to the $W$ directions vanishes
as well, since $d^2\xi(0)=0$ and
$[\mathfrak m,\mathfrak m]\subset\mathfrak k$.
For the mixed term of the Hessian we obtain
\[
 Q(-U_vw,U_Xn)=Q(w,U_{[v,X]/2}n)
 \qquad\text{for }v\perp X.
\]

Every eigenvalue of this Hessian has even
multiplicity.
Indeed, since $C$ is contained in the unit sphere
of $\g$, adding the height function with direction
$sX$ leaves $X$ critical and subtracts $sI$ from
the Hessian.
As $s$ passes through an eigenvalue, the change
in index is precisely the multiplicity of that
eigenvalue.
Since the indices on either side are even by
Proposition~\ref{critical-manifolds}, the multiplicity
must be even as well.
Here we may use height functions defined by $Q$,
since the invertibility of $P$ identifies them
with the height functions defined by $g_e$.
As the Hessian has only mixed terms with respect
to $T_XS(\mathfrak s)\oplus W$, its positive
eigenvalues are precisely the positive singular
values of the mixed block, with the same
multiplicities.
There are only two sphere directions, so the two
singular values must coincide, including the
possibility that both vanish.
The map $v\mapsto[v,X]/2$ restricts to an
orthogonal transformation of
$\mathfrak s\ominus\R X$.
Hence, as $X$ varies over the unit sphere, the
above conclusion applies to the restriction of
the map $v\mapsto\pr_W U_vn$ to every two-plane
in $\mathfrak s$.
Putting
\[
 A_i:=\pr_W U_i|_N,
\]
we conclude that the three vectors $A_i n$ have
the same length and are pairwise orthogonal for
every $n\in N$.

We now turn to the Hessian of $q_P$ on $\OO$.
For $w\in\mathfrak m$, differentiating $q_P$ twice
along the curve $\Ad_{\exp_G(tw)}e_i$ gives
\[
 \left.\tfrac12\frac{d^2}{dt^2}\right|_{t=0}
 q_P(\Ad_{\exp_G(tw)}e_i)
 =
 Q(BU_iw,U_iw)-Q((U_i+G_i)w,U_iw).
\]
Since the operators $G_i$ commute with the
operators $U_j$, this expression is the quadratic
form of the operator $B-I+U_iG_i$ evaluated at
$U_iw$.

Recall that $C$ is the minimum set of $q_P$ on
$\OO$ and that $q_P|_{\OO}$ is Morse--Bott by
Proposition~\ref{orbit-perfection}.
Its Hessian is therefore positive semidefinite
along $C$ and its kernel is precisely the tangent
space to $C$.
Using \eqref{eq:midpoint-kernels} to identify the
part of this kernel lying in $\mathfrak m$, we
obtain
\begin{equation}\label{eq:horizontal-hessian}
 \begin{gathered}
 F_i:=B-I+U_iG_i\geq0
 \qquad\text{with}\qquad
 \ker F_i=U_iW,\\
 BU_iw=U_iw+G_iw
 \qquad\text{for every }w\in W.
 \end{gathered}
\end{equation}

We use these identities together with the
properties of the operators $A_i$ to prove the
assertion, distinguishing the possible ranks
of $T$.

Suppose first that the rank of $T$ is at most
one, so that we may take $t_2=t_3=0$.
Then $F_2=F_3=B-I$ and
\eqref{eq:horizontal-hessian} implies
$U_2W=U_3W$.
By the quaternion relations this gives
$U_1W=W$, and therefore $A_1=0$.
Since the vectors $A_i n$ have equal length for
every $n\in N$, we also have $A_2=A_3=0$.
It follows that $W$ and $N$ are invariant under
all three operators $U_i$.
Equation~\eqref{eq:horizontal-hessian} now gives
$B|_W=I$ and $G_iW=0$ for every $i$.

Suppose next that $T$ has rank three.
As shown above, we can then write $T=-c\phi$
for a Lie algebra homomorphism
$\phi\colon\mathfrak s\to\mathfrak z$ and $c>0$.
Put $H_i=\ad_{\phi(e_i)}|_{\mathfrak m}$, so that
$G_i=-cH_i$.
We first consider the part of $W$ on which
the operators $H_i$ act trivially, that is,
\[
 W_0:=W\cap\bigcap_i\ker H_i.
\]
For $w\in W_0$, equation
\eqref{eq:horizontal-hessian} gives
$BU_iw=U_iw$.
Since the operators $H_j$ commute with $U_i$,
we also have $H_jU_iw=0$ for every $j$.
Thus $U_iw$ belongs to
$\ker F_j=U_jW$ for every $j$.
Equivalently, $-U_jU_iw\in W$.
Taking distinct $i,j$ and using the quaternion
relations shows that $W_0$ is invariant under
all the operators $U_k$.

We next show that, conversely, if both $w$ and
$U_1w$ belong to $W$, then $w\in W_0$.
Applying \eqref{eq:horizontal-hessian} to $w$
and $U_1w$ and using the quaternion relations,
we obtain the identities
\[
 H_3w=-U_1H_2w
 \qquad\text{and}\qquad
 H_2w=U_1H_3w.
\]
For $a_i:=Q(w,U_iH_iw)$ these identities imply
$a_3=-a_2$.
On the other hand, the positive semidefiniteness
of $F_j$ gives, for distinct $i,j$,
\[
 0\leq Q(U_iw,F_jU_iw)=c(a_i+a_j),
\]
where the equality follows from
\eqref{eq:horizontal-hessian} and
$U_iU_j=-U_jU_i$.
In particular, taking $i=1$ and adding the
inequalities for $j=2,3$ gives $a_1\geq0$.

Since $\phi$ is a Lie algebra homomorphism,
we have $[H_2,H_3]=2H_1$.
Together with the above identities and the
commutation of the operators $H_i$ with $U_j$,
this yields
\[
 2H_1w=[H_2,H_3]w
      =-U_1(H_2^2+H_3^2)w.
\]
Taking the inner product with $w$ after applying
$U_1$ gives
\[
 2a_1=-|H_2w|^2-|H_3w|^2.
\]
As $a_1\geq0$, both $H_2w$ and $H_3w$ must
vanish.
The commutator identity then also gives $H_1w=0$,
proving the claim.
The same argument applies with $U_2$ or $U_3$
in place of $U_1$.

It remains to show that the whole of $W$ is
contained in $W_0$.
Analogously, let
\[
 N_0:=\bigcap_i\ker A_i\subset N.
\]
If $n\in N_0$, then $U_i n\in N$ for every $i$.
The quaternion relations imply that $U_i n$
also belongs to $N_0$, so $N_0$ is invariant
under all the operators $U_i$.

Write $W=W_0\oplus W_1$ and $N=N_0\oplus N_1$
for the orthogonal decompositions.
Since $W_0$ and $N_0$ are invariant and the
operators $U_i$ are skew-adjoint,
$W_1\oplus N_1$ is invariant as well.
In particular, the operators $A_i$ restrict to
maps from $N_1$ to $W_1$.
Each of these maps is injective, since the equal
length property implies that $\ker A_i=N_0$.
Their adjoints are injective as well.
Indeed, if $w\in W_1$ and $A_i^*w=0$, then
$U_iw\in W$ by skew-adjointness of $U_i$.
By the claim just proved, this implies
$w\in W_0$ and hence $w=0$.
Consequently, each $A_i\colon N_1\to W_1$
is an isomorphism.

We will show that this is incompatible with
the equal length and orthogonality relations
unless both $N_1$ and $W_1$ are trivial.
Suppose otherwise and extend the inner products
and the operators complex linearly, using the
complex bilinear extensions of the inner
products.
For $A_+=A_1+\ii A_2$, polarization of the
equal length and orthogonality identities gives
\[
 A_+^tA_+=0,
\]
where the transpose is taken with respect to
the complex bilinear inner products.
Since $A_+$ is a square matrix on the
complexified spaces, it cannot be invertible.
Choose a nonzero vector $n$ in its kernel.
Then $v=(U_1+\ii U_2)n$ has zero component in
the complexification of $W_1$ and therefore
belongs to the complexification of $N_1$.
The quaternion relations give $U_3v=-\ii v$.
Consequently, $A_3v=0$, and injectivity of $A_3$
implies $v=0$.
Applying $U_1$ to $(U_1+\ii U_2)n=0$ gives
$U_3n=-\ii n$, which in turn implies $A_3n=0$.
This contradicts our choice of $n$.
Hence $W_1=N_1=0$.
In particular, $W=W_0$ is invariant under the
operators $U_i$ and $G_iW=0$ for every $i$.
Finally, \eqref{eq:horizontal-hessian} gives
$B|_W=I$.
\end{proof}

\subsection{The second variation on the full interval}

By Lemma~\ref{lem:moving-midpoints}, the subspace $W$
is invariant under the operators occurring in the
reduced Jacobi equation.
In particular, since $R=0$, we can restrict
\eqref{eq:transverse-system} and
\eqref{eq:reduced-evolution} to its orthogonal
complement
$\mathcal V'=\mathfrak z\oplus N$.
Moreover, the restriction $E':=E|_{\mathcal V'}$
is positive definite by Lemma~\ref{lem:middle-index}.

We now show that, for endpoint variations in these
remaining directions, we can recover the same
relation between the second variations on the half
and full intervals as in the case where the midpoint
fiber is the entire critical manifold $C$.

\begin{lemma}\label{lem:transverse-response}
For the endpoint variation $\exp_G(\epsilon\iota Y)$
with $Y\in\mathcal V'$, the second derivative of
the reduced energy obtained by solving the normal
critical point equations along $C$ is given on
$S(\mathfrak s)$ by a single self-adjoint operator
$\Lambda'$ on $\mathcal V'$, independent of the
generator $X\in S(\mathfrak s)$.
Moreover, this operator satisfies
\begin{equation}\label{eq:transverse-response}
 \Lambda'=\tfrac12 E'
 +\tfrac18\mathcal J(E')^{-1}\mathcal J,
\end{equation}
where $\mathcal J$ is restricted to $\mathcal V'$.
\end{lemma}

\begin{proof}
If $W=0$, the assertion follows immediately from
\eqref{eq:common-kernel} with $W_X=0$.
Suppose therefore that $W\ne0$.
In this case, when varying the endpoint of the
full loop, we must also account for the critical
directions in $C$ which move its midpoint.
Our aim is to eliminate these directions while
keeping the sphere of generators as the domain
of the reduced energy.

For $Z\in\mathfrak z$, consider the operator
\[
 C_Z:=\pr_W\ad_Z|_W.
\]
Since $W$ is invariant under the operators $U_i$,
each $C_Z$ commutes with these operators on $W$.
Moreover, it is skew-adjoint with respect to $Q$.
We first show that $C_Z$ is invertible for an
open dense set of $Z\in\mathfrak z$.
This will allow us to solve the critical point
equations in the additional directions.

Choose $Z$ such that $C_Z$ has maximal rank
and write $K_0=\ker C_Z$.
With respect to the orthogonal decomposition
$W=K_0\oplus K_0^\perp$, the restriction of
$C_Z$ to $K_0^\perp$ is invertible.
For any $Z'\in\mathfrak z$, the corresponding
block of $C_Z+tC_{Z'}$ remains invertible for
sufficiently small $t$.
By eliminating this invertible block, the
remaining contribution to the rank is
determined by the Schur complement on $K_0$.
Maximality of the rank of $C_Z$ implies that
this Schur complement vanishes for all sufficiently
small $t$.
Since both off-diagonal blocks of $C_Z+tC_{Z'}$
vanish at $t=0$, their contribution to the Schur
complement is of order $t^2$.
Thus its derivative at $t=0$ is precisely the
orthogonal compression of $C_{Z'}$ to $K_0$.
Consequently, this compression vanishes for every
$Z'\in\mathfrak z$.

Since $C_Z$ commutes with every $U_i$, its
kernel is invariant under these operators.
Hence, for $w\in K_0$ and every $i$, we obtain
\[
 Q(Z',[w,U_iw])=Q(C_{Z'}w,U_iw)=0
 \qquad\text{for all }Z'\in\mathfrak z.
\]
On the other hand,
$[w,U_iw]\in\mathfrak k$ because
$[\mathfrak m,\mathfrak m]\subset\mathfrak k$.
By taking its inner product with each of the
basis vectors $e_j$, we therefore obtain
\[
 [w,U_iw]=|w|^2e_i.
\]
For cyclic permutations $(i,j,k)$, conjugating
this identity by $\exp_G(\pi e_j/2)$ gives
\[
 [U_jw,U_kw]=|w|^2e_i,
\]
since this conjugation acts on $\mathfrak m$
by $U_j$ and sends $e_i$ to $-e_i$.

We now apply the Jacobi identity to the three
vectors $w,U_1w,U_2w$.
Using the two preceding bracket identities,
each of its three terms, with the inner brackets
taken first on the left, is equal to
$|w|^2U_3w$.
Consequently, $w=0$ and hence $K_0=0$.
This proves the claim, since $\det C_Z$ is a
polynomial in $Z$ and is therefore nonzero
on an open dense subset of $\mathfrak z$.

We use this claim to study the first variation
of the energy on the whole critical manifold $C$.
Write $Y=(z,n)\in\mathcal V'$ and consider
the endpoint variation
$\exp_G(\epsilon\iota Y+\epsilon^2a)$
for $a\in\mathfrak s$.
The first variation on $C$ is the height
function with direction
\[
 P\iota Y=(0,Dz,Bn).
\]
Denote this height function by $h_1$.
It vanishes on $S(\mathfrak s)$, and its
differential vanishes there in all tangent
directions of $C$.
Indeed, by \eqref{eq:midpoint-kernels}, the
additional tangent directions are contained
in $W$, whereas $Bn\in N$ by
Lemma~\ref{lem:moving-midpoints}.

Using the graph parametrization
\eqref{eq:midpoint-chart} and the fact that
$d^2\xi(0)=0$, we obtain for the Hessian of
$h_1$ in the $W$ directions
\[
 Q(Dz,[w,[w,X]])=Q(w,C_{Dz}U_Xw).
\]
Since $D$ is invertible, our claim implies
that for an open dense set of $Y\in\mathcal V'$
this Hessian is nondegenerate for every
$X\in S(\mathfrak s)$.
For such a choice of $Y$, its index is constant
on the connected sphere.
On replacing $X$ by $-X$, the Hessian changes
sign and hence its index changes to its
coindex.
Therefore both are equal to $\dim W/2$.
This number is even, since $W$ is invariant
under the operators $U_i$ satisfying the
quaternion relations and thus has real
dimension divisible by four.

We can now apply the reduction argument
from Lemma~\ref{lem:sphere-response} in two
successive steps.
Fix an endpoint direction $Y$ for which the
above Hessian is nondegenerate.
We first solve the normal critical point
equations along the entire critical manifold
$C$, whose Morse index is two.
In the local coordinates from
\eqref{eq:midpoint-chart}, the difference
between the resulting reduced energy and
the original critical value is of the form
\[
 \epsilon h_1(X,w)+\epsilon^2 f_2(X,w)
 +O_{C^2}(\epsilon^3).
\]
Since $dh_1(X,0)=0$ on all tangent directions
of $C$, the first order variation obtained
by solving the normal equations satisfies
the full linearized critical point equations
at $(X,0)$.
It therefore gives a Jacobi field, just as
in Lemma~\ref{lem:sphere-response}.
In particular, $f_2(X,0)$ consists of half
the second derivative along this Jacobi field
and the additional term $Q(X,a)$.

In the second step, we solve the critical
point equations in the $W$ directions.
After dividing the reduced energy by
$\epsilon>0$, the implicit function theorem
applies because the Hessian of $h_1$ in
these directions is nondegenerate.
The resulting solution is given by
\[
 w=-\epsilon
 \bigl(\Hess_W h_1(X,0)\bigr)^{-1}
 \nabla_Wf_2(X,0)+O(\epsilon^2).
\]
Substituting this expression into the
original reduced energy changes it only
in order three, since both $h_1(X,0)$
and $dh_1(X,0)$ vanish.
By smooth dependence, the estimate holds
locally in the $C^2$-norm on the sphere.

The normal Hessians in both steps of the reduction
have even index. In the first step the index is two,
whereas in the second it is $\dim W/2$.
Consequently, the evenness of the indices
of the full energy again excludes
nondegenerate saddles of the remaining
function on the sphere.
The argument of Lemma~\ref{lem:sphere-response}
therefore shows that its quadratic term
in $Y$ depends affinely on $X$.
Reversing the paths, as in the proof of that
lemma for $b=2\pi$, shows that the dependence
on $X$ is in fact constant.

So far we have used the nondegeneracy of
the Hessian of $h_1$ in the $W$ directions.
However, the second derivative obtained
by solving only the normal equations along
$C$ depends continuously on all directions
$Y\in\mathcal V'$ and is quadratic in $Y$
when $a=0$.
Since the endpoint directions for which
the Hessian is nondegenerate are dense,
this second derivative is independent of
$X$ for every $Y\in\mathcal V'$.
By polarization we thus obtain a single
self-adjoint operator $\Lambda'$ on
$\mathcal V'$ without having to solve the
critical point equations in the $W$
directions for the exceptional values of $Y$.

It remains to relate $\Lambda'$ to the
second variation on the half interval.
Since $W_X=0$, the operators occurring in
\eqref{eq:half-evolution} commute with
$\Sigma$.
Restricting the identity in
Lemma~\ref{lem:middle-index} to $\mathcal V'$
therefore gives
\[
 M_{2\pi}
 =2(E'-\mathcal J/2)^{-1}
 E'(E'-\mathcal J/2)^{-1}.
\]
All operators on the right-hand side are
invertible, since $E'$ is positive definite
and $\mathcal J$ is skew-adjoint.
By \eqref{eq:endpoint-momentum}, we have
$\Lambda'=M_{2\pi}^{-1}+\mathcal J/2$.
Inverting the above identity and expanding
the resulting product gives
\[
 \begin{aligned}
 \Lambda'
 &=\tfrac12(E'-\mathcal J/2)(E')^{-1}
                (E'-\mathcal J/2)+\tfrac12\mathcal J\\
 &=\tfrac12 E'+\tfrac18\mathcal J(E')^{-1}\mathcal J,
 \end{aligned}
\]
as asserted.
\end{proof}

\begin{proof}[Proof of Proposition~\ref{prop:right-action}]
We first show that the mixed block $T$ vanishes.
By Lemma~\ref{lem:transverse-response}, the
operator $\Lambda'$ in \eqref{eq:transverse-response}
is independent of the unit vector $X\in\mathfrak s$.
Since $E'$ is independent of $X$ as well, the
same is true of
$\mathcal J(E')^{-1}\mathcal J$.
Since both $E'$ and $\mathcal J$ preserve the
summands $\mathfrak z$ and $N$, we can study
the restrictions of this product to the two
summands separately.
Writing $F_X=L_X$ on $\mathfrak z$ or
$F_X=j_X|_N$ on $N$ and denoting the corresponding
restriction of $E'$ by $E'_{\rm block}$, we
conclude that
\[
 F_X(E'_{\rm block})^{-1}F_X
\]
is independent of the unit vector $X$ on the
respective subspace.
Since $(E'_{\rm block})^{-1}$ is positive definite
and $F_X$ is skew-adjoint, the kernel of this
product coincides with $\ker F_X$.
Thus $\ker F_X$ is independent of the choice of
unit vector $X$.

Recall from \eqref{eq:coupled-brackets} that
$T\ne0$ would have rank one or rank three.
We show that neither possibility is compatible
with the above properties of the operators $F_X$.

Suppose first that $T$ has rank one, so that
we may take $t_2=t_3=0$.
Then $j_{e_2}=U_2$ is invertible on $N$.
As the kernel of $j_X|_N$ is independent of
$X$, all these operators are invertible.
Moreover, taking determinants of the constant
product
$j_X(E'_N)^{-1}j_X$ shows that
the absolute value of $\det(j_X|_N)$ is constant.

To use this information, consider the
complexification of $N$ and decompose it
into the eigenspaces of the skew-adjoint
operator $G_1$.
Since $G_1$ commutes with the operators $U_X$,
each of its $\ii\beta$-eigenspaces is invariant
under them.
For a unit vector $X\in\mathfrak s$, the
eigenvalues of $U_X$ on such an eigenspace
are $\ii$ and $-\ii$ with equal multiplicity
$m_\beta$.
Indeed, if $X'$ is a unit vector perpendicular
to $X$, then $U_{X'}$ anticommutes with $U_X$
and commutes with $G_1$, so it interchanges
the two eigenspaces.

For $X=xe_1+\sqrt{1-x^2}\,e_2$ we have
$j_X=U_X+xG_1$.
It follows from the above decomposition that
\[
 \det(j_X|_N)
 =\prod_\beta(1-\beta^2x^2)^{m_\beta}.
\]
As the determinant is nonzero and has constant
absolute value, it is constant.
The polynomial on the right can only be constant
if every $\beta$ is zero.
Thus $G_1$ vanishes on $N$.
By Lemma~\ref{lem:moving-midpoints}, it also
vanishes on $W$ and hence on all of $\mathfrak m$.
Since the action of $\mathfrak z$ on
$\mathfrak m$ is faithful, this implies $t_1=0$,
contrary to the assumption that $T$ has rank one.

Suppose now that $T$ has rank three.
We can then write $T=-c\phi$ with $c>0$,
where $\phi\colon\mathfrak s\to\mathfrak z$
is a Lie algebra homomorphism satisfying
$\phi^*\phi=I/c$.
As in the proof of
Lemma~\ref{lem:moving-midpoints}, put
$H_i=\ad_{\phi(e_i)}|_{\mathfrak m}$.

We first determine the common kernels of
the families $j_X|_N$ and $L_X$.
For the former, suppose that a vector $v\in N$
belongs to the kernel of $j_{e_i}$ for all $i$.
Then $U_i v=cH_i v$ for every $i$.
Since the two Lie algebra actions commute,
taking commutators gives
\[
 2U_kv=-2c^2H_kv
 \qquad\text{for cyclic }(i,j,k).
\]
Using again $U_kv=cH_kv$ and $c>0$, we obtain
$U_kv=0$ and hence $v=0$.
Thus every $j_X|_N$ is invertible.

For $L_X$, the identity $\phi^*\phi=I/c$
implies that it vanishes on $\phi(\mathfrak s)$.
On the orthogonal complement of
$\phi(\mathfrak s)$ in $\mathfrak z$,
it is given by $-c\ad_{\phi(X)}$.
Consequently, its common kernel is the sum
of $\phi(\mathfrak s)$ and the centralizer
of $\phi(\mathfrak s)$ in $\mathfrak z$.

In both cases we now restrict $F_X$ to the
orthogonal complement of its fixed kernel,
where it is invertible.
Let $H$ be the orthogonal compression of
$(E'_{\rm block})^{-1}$ to this complement.
Then $H$ is positive definite.
Moreover, since $F_X$ is skew-adjoint and
preserves the complement, the product
$F_XHF_X$ is still independent of the
unit vector $X$.

Writing $F_i=F_{e_i}$ for this calculation,
we see that the operators
$H^{1/2}F_iH^{1/2}$ have a common square.
Polarization of the constancy of $F_XHF_X$
shows that they anticommute in pairs.
Their common square is invertible because
each $F_i$ is invertible on the chosen
subspace.
Consequently, the complex combinations of
the first two operators with coefficients
$1,\pm\ii$ have square zero and anticommute
with the third operator and its inverse.
Removing the factors $H^{1/2}$ gives
\begin{equation}\label{eq:two-raising}
 F_\pm F_3^{-1}F_\pm=0
 \qquad\text{where}\qquad
 F_\pm:=F_1\pm\ii F_2.
\end{equation}

We next interpret this identity in terms of
the irreducible representations of
$\su(2)$.
Recall that, in our normalization, the
complex irreducible representation $V_j$
of highest weight $j$ has weights
$j,j-2,\ldots,-j$.
These are the eigenvalues of the third
generator after removing the factor $\ii$.
One of the combinations of the first two
generators with coefficients $1,\pm\ii$
raises the weight by two and is nonzero
at every step up to the highest weight.

Consider first the orthogonal complement
of the common kernel of $L_X$ in
$\mathfrak z$.
There the operators $F_i$ are given by
$-c\ad_{\phi(e_i)}$.
Since $F_3$ is invertible, the representation
cannot contain a weight zero.
Moreover, \eqref{eq:two-raising} excludes
any two consecutive raising steps, since
the inverse of $F_3$ between these steps
acts by a nonzero scalar on the intermediate
weight space.
Consequently, only copies of the
representation $V_1$ can occur on this
complement.

On the complexification of $N$, we must
consider the two commuting $\su(2)$ actions
given by the operators $U_i$ and $H_i$.
Since $U_3^2=-I$, their irreducible summands
are of the form $V_1\otimes V_j$, and
$F_i=U_i-cH_i$.
We show that here, too, only $j\leq1$ is
possible.

Suppose that a summand with $j\geq2$ occurs.
In \eqref{eq:two-raising}, consider the
matrix entry from the joint weight space
of weight $(-1,j-2)$ to that of weight
$(1,j)$, choosing the sign corresponding
to the raising operators.
To pass from the first weight to the second,
each factor in the tensor product must
be raised once.
The two possible orders of these steps
give the same nonzero numerator, including
the factor $-c$, since the two Lie algebra
actions commute.
On the two intermediate weight spaces, the
eigenvalues of $F_3$, after removal of
the factor $\ii$, are respectively
\[
 1-c(j-2)
 \qquad\text{and}\qquad
 -1-cj.
\]
Neither of these numbers is zero by
invertibility of $F_3$, and their sum
is $-2c(j-1)\ne0$.
Their reciprocals therefore cannot cancel,
contrary to \eqref{eq:two-raising}.
It follows that $j\leq1$.

These restrictions on the representations
allow us to return to the geometry of the
biinvariant metric.
Indeed, integrating the Lie algebra
homomorphism $\phi$ to a homomorphism
from $\SU(2)$ into $G$ shows that
$\phi(e_3)$ is an integral generator.
On its own three-dimensional subalgebra
$\phi(\mathfrak s)$ the adjoint action has
one rotation plane of angular speed two.
On $\mathfrak s$ and on $W$ its action
is trivial.
By the restrictions on the representations
just established, all other nonzero
angular speeds are one.

As in the proof of Lemma~\ref{lem:midpoint-fiber},
the corresponding geodesic loop for $Q$
therefore has index two.
Recall from Proposition~\ref{SS1} that the first
positive critical manifold for $Q$ has index two.
By perfection and the fact that
$H_2(\Omega G;\Z)\cong\Z$, it is also the only
critical component of index two, as discussed
at the beginning of Section~\ref{firstval}.
Consequently, the loop generated by $\phi(e_3)$
belongs to the first positive critical manifold
for $Q$.
By our normalization of $Q$, we thus have
$|\phi(e_3)|=1$ and consequently
$1/c=|\phi(e_3)|^2=1$.

Since the action of $\mathfrak z$ on
$\mathfrak m$ is faithful and the operators
$H_i$ vanish on $W$, their action on $N$
is nontrivial.
Hence there must be a summand
$V_1\otimes V_1$ in the complexification
of $N$.
For $c=1$, the operator $j_{e_3}=U_3-H_3$
vanishes on the joint weight spaces in
which the two weights agree.
This contradicts the invertibility of
$j_{e_3}|_N$ established above and completes
the proof that $T=0$.

It remains to establish the asserted
properties of $B$.
By Lemma~\ref{lem:moving-midpoints},
we already know that $B|_W=I$.
Since $T=0$, equation
\eqref{eq:horizontal-hessian} reduces to
$F_i=B-I$, with kernel $W$.
Thus $B\geq I$ on $\mathfrak m$ and
$B>I$ on $N$.
In particular, if $N=0$, the desired
commutation relations already follow.

Assume therefore that $N\ne0$.
Since $T=0$, the constancy of
$\mathcal J(E')^{-1}\mathcal J$ implies
that the operator $U_X(E'_N)^{-1}U_X$
is independent of the unit vector $X$.
Comparing its values at $e_i$ and $e_j$
shows that $E'_N$ commutes with
$U_i^{-1}U_j$.
By the quaternion relations, it therefore
commutes with all the operators $U_k$ and
hence with every $U_X$.
Equation~\eqref{eq:half-evolution} then
implies that the restriction of
$e^{\pi\mathcal A}$ to $N$ also commutes
with $U_X$.

To conclude that $B$ itself commutes with
$U_X$, we recover the generator
$\mathcal A|_N$ from its exponential.
Put $\Delta=I-B^{-1}$ on $N$.
Since $B>I$ on $N$, we have $0<\Delta<I$.
Moreover, by the definition of $\mathcal A$,
\[
 \mathcal A|_N=-U_X\Delta.
\]
This operator is similar to the skew-adjoint
operator
$-\Delta^{1/2}U_X\Delta^{1/2}$, whose norm
is strictly less than one.
Consequently, $\mathcal A|_N$ is
diagonalizable over $\mathbb C$ with
spectrum contained in $\ii(-1,1)$.

On this interval of the imaginary axis,
the map $z\mapsto e^{\pi z}$ is injective.
Hence different eigenvalues of
$\mathcal A|_N$ give different eigenvalues
of its exponential.
By polynomial interpolation on this finite
set of exponential values, we can therefore
express $\mathcal A|_N$ as a polynomial
in the restriction of $e^{\pi\mathcal A}$
to $N$.
Since the latter commutes with $U_X$,
the same holds for $\mathcal A|_N$.
As $\mathcal A|_N=-U_X\Delta$ and $U_X$
is invertible, it follows that $\Delta$
and hence $B|_N$ commute with $U_X$.

Together with $B|_W=I$ and the invariance
of the decomposition $\mathfrak m=W\oplus N$,
this gives $[B,U_X]=0$ on $\mathfrak m$.
Consequently, $[P,\ad_X]=0$ for every
$X\in\mathfrak s$.
Conjugation by each element of the connected
subgroup with Lie algebra $\mathfrak s$
is therefore an isometry.
Since left translations are isometries,
so are right translations by the elements
of this subgroup.
\end{proof}

\section{Moving the endpoint by right translations}\label{sec:shifted}

By Proposition~\ref{prop:right-action}, we now have
a connected subgroup acting isometrically by right
translations. We will use this additional symmetry to extend our
previous results on the restriction of the energy
to adjoint orbits of integral generators.

For $U\in\mathfrak s$, multiplication by
$\exp_G(tU)$ from the right transforms a based
loop into a path from $e$ to $\exp_G(2\pi U)$.
We will see that, through this correspondence,
the circle action on the based loop space considered
in Proposition~\ref{orbit-perfection} also induces an
energy-preserving circle action on the latter
path space. Up to a constant factor and an additive
constant, the restrictions of the energy to the
components of its fixed point set are now obtained
from the original quadratic form on the respective
adjoint orbits by adding linear terms.

The freedom to choose these terms will be useful
when studying the eigenvalues of the metric operator.
In particular, we will be able to choose $U$ so that
a given eigendirection of $B$ belongs to the kernel
of the Hessian of the resulting function and hence,
by the Morse--Bott property, is tangent to a
critical manifold.

\begin{lemma}\label{lem:shift-orbit}
Let $G$ be a compact connected Lie group with a
pointwise taut left invariant metric given by $P$.
Suppose that $U\in\g$ satisfies $[P,\ad_U]=0$.
Then, on every adjoint orbit containing a nonzero
multiple of an integral generator, the function
\[
 f_U(X):=Q(PX,X)+2Q(PU,X)
\]
is Morse--Bott with even indices, nullities and
coindices.
Moreover, its local minima and local maxima each
form a single connected critical manifold.
In particular, every local extremum is global.
\end{lemma}

\begin{proof}
Since a simultaneous scaling of $X$ and $U$
multiplies $f_U(X)$ by the square of the scaling
factor, it suffices to consider the case where
the elements of the orbit are integral generators.
Put $a_t=\exp_G(tU)$ and denote by $b$ the endpoint
$a_{2\pi}$.
The correspondence
\[
 \eta(t)\longmapsto\gamma(t):=\eta(t)a_t
\]
defines a diffeomorphism from the space of
based loops of period $2\pi$ to the space
$\mathcal P(e,b)$ of paths parametrized on
$[0,2\pi]$.

Write $v(t)$ for the velocity of $\eta$ translated
to the identity by left translation.
The corresponding velocity of $\gamma$ is then
\[
 \gamma^{-1}\dot\gamma
 =\Ad_{a_t^{-1}}(v+U).
\]
Since $P$ commutes with $\ad_U$, it also commutes
with $\Ad_{a_t}$ for every $t$.
Consequently, the energy of $\gamma$ can be
expressed in terms of $\eta$ as
\[
 E(\gamma)=\tfrac12\int_0^{2\pi}
 Q(P(v+U),v+U)\,\dd t.
\]

Recall that the circle action on the based loop
space given by
\[
 (R_s\eta)(t)=\eta(s)^{-1}\eta(t+s)
\]
replaces the translated velocity $v(t)$ by
$v(t+s)$.
It therefore preserves the above expression
for the energy.
Via the correspondence between loops and paths,
we thus obtain an energy-preserving circle action
on $\mathcal P(e,b)$ given by
\[
 \gamma(t)\longmapsto
 a_s\gamma(s)^{-1}\gamma(t+s)a_s^{-1},
\]
where $\gamma$ is extended to $\R$ by the rule
$\gamma(t+2\pi)=\gamma(t)b$.
Since this action is obtained from the circle
action on the based loop space, it is periodic
in $s$ even when $b$ has infinite order.

The fixed loops of the action $R_s$ are precisely
the one-parameter subgroups of the form
$\eta(t)=\exp_G(tX)$ with $X$ an integral generator.
The corresponding fixed paths are therefore
\[
 \gamma(t)=\exp_G(tX)\exp_G(tU),
\]
and their energy is given by
\[
 E(\gamma)=\pi\bigl(f_U(X)+Q(PU,U)\bigr).
\]
As in Proposition~\ref{orbit-perfection}, the
connected components of the fixed point set
are parametrized by the adjoint orbits of
integral generators.
It thus remains to study the restriction of
the energy to these components.

The circle action on the based loop space is
the same as in the proof of Proposition~\ref{orbit-perfection},
although the energy is now that of the corresponding
paths from $e$ to $b$. We may therefore use the
regularity of the action and the description of the
fixed tangent spaces established there. In particular,
each fixed tangent space is the tangent space to the
corresponding adjoint orbit of integral generators.

By the same averaging argument for the differential
and the index form, a critical point of the restricted
energy is also critical for the full energy, and the
kernel of the restricted Hessian at such a point is
the fixed subspace of the full kernel.

By Proposition~\ref{critical-manifolds}, the
full kernel is the tangent space to the
critical manifold of the energy in
$\mathcal P(e,b)$.
The circle preserves each connected critical
component and acts smoothly on it.
To see the latter, observe that every element
of the circle maps critical paths to critical
paths, since it preserves the energy.
For $0<s<2\pi$, the joining point of the
extended path $\gamma$ at time $2\pi$
corresponds to the interior point at time
$2\pi-s$ of the transformed path.
Since the latter is a geodesic, the formula
for the action shows that the extension of
$\gamma$ is smooth across the joining point.
Smooth dependence of geodesics on their
initial velocities then gives smoothness
of the action on the critical component.
An invariant Riemannian metric on this
component identifies its fixed point set
locally with the fixed subspace of its
tangent space by means of the exponential
map.
This proves the Morse--Bott property of
the restricted energy.

To determine the parities of the index and
nullity, we use an invariant Hilbert inner
product at a fixed point, obtained by averaging
as in Proposition~\ref{orbit-perfection}.
With respect to this inner product, the
negative eigenspace and the kernel of the
Hessian of the restricted energy are the
fixed subspaces of the corresponding spaces
for the full energy.
Both full spaces have even dimension by
Proposition~\ref{critical-manifolds}.
For the kernel, this follows from the fact
that the compact critical component has
homology over $\Z_2$ concentrated in even
degrees and hence has even dimension.
Since every nontrivial irreducible real
representation of the circle is
two-dimensional, the fixed subspaces
also have even dimension.
The adjoint orbit itself has even dimension,
since its dimension is the rank of the
skew-adjoint operator $\ad_X$.
Thus the coindex of the restricted energy
is even as well.

Finally, we use the evenness of the indices
and the connectedness of the adjoint orbit
to study the local extrema of $f_U$.
Every connected critical manifold of index
zero gives rise to a new connected component
of a sublevel.
For each critical manifold of positive
index, the index is at least two, so that
the sphere bundle of its negative bundle
is connected.
Hence attaching the corresponding disk
bundle cannot join two previously distinct
components of a sublevel.
This remains true when several critical
manifolds occur at the same critical value.
Since the orbit is compact and connected
and $f_U$ is Morse--Bott, there are only
finitely many connected critical manifolds.
It follows that there can be only one
critical manifold of index zero and hence
that every local minimum is a global minimum.
Applying the same argument to $-f_U$,
whose indices are even by the coindex
assertion, gives the corresponding result
for the local maxima.
\end{proof}

We now return to the case where $G$ is compact
and simply connected with simple Lie algebra.
In addition to pointwise tautness, we assume
that the connected subgroup corresponding to
a long root acts isometrically by right
translations.
In particular, for the following arguments we
do not need to assume that the central involution
of this subgroup is attained as a midpoint of
a shortest nonconstant geodesic loop.

We normalize $Q$ so that the coroots associated
with long roots have length one.
As before, we denote the corresponding root
subalgebra by $\mathfrak s$, its centralizer
in $\g$ by $\mathfrak z$ and the orthogonal
complement of their sum by $\mathfrak m$.
Since the connected subgroup with Lie algebra
$\mathfrak s$ acts isometrically by right
translations, the metric operator commutes
with its adjoint action. By the description
of this action in Section~\ref{root-action},
it preserves each of the three subspaces
$\mathfrak s$, $\mathfrak z$ and $\mathfrak m$
and is scalar on $\mathfrak s$.
After rescaling the metric, we therefore have
\begin{equation}\label{eq:right-blocks}
 P=I_{\mathfrak s}\oplus A\oplus B
 \qquad\text{with}\qquad
 [B,U_H]=0
 \quad\text{for every }H\in\mathfrak s.
\end{equation}

Denote by $\OO$ the adjoint orbit of a unit
vector $H\in\mathfrak s$.
We would like to compare the eigenvalues of
$B$ with the normalized value of $P$ on
$\mathfrak s$.
For this purpose, let $y\in\mathfrak m$ be
a unit eigenvector of $B$ with eigenvalue
$\beta$ and put $N=P-\beta I$.

Since $U_H^2=-I$ on $\mathfrak m$, the vector
$u:=U_Hy$ satisfies $[u,H]=y$.
Thus the curve
\[
 s\longmapsto\Ad_{\exp_G(su)}H
\]
in $\OO$ has initial velocity $y$.
Its second derivative at zero is given by
$[u,[u,H]]=-[y,u]$.
We will also need the brackets of $u$ with
this second derivative and its image under
$N$.

For the following computations we put
\begin{equation}\label{eq:bracket-data}
 K:=[y,u]=H+Z
 \qquad\text{and}\qquad
 D:=[u,K],
\end{equation}
and denote $[u,NK]$ by $w$.
Here $Z\in\mathfrak z$.
Indeed, since
$[\mathfrak m,\mathfrak m]\subset
\mathfrak s\oplus\mathfrak z$, it suffices
to identify the projection of $K$ onto
$\mathfrak s$.
For every $H'\in\mathfrak s$, invariance
of $Q$ and the product formula for the
operators $U_H$ give
\[
 Q(K,H')=Q(u,U_{H'}y)=Q(H,H').
\]
Moreover, both $D$ and $w$ belong to
$\mathfrak m$.

\begin{proposition}\label{prop:extreme}
Under the preceding assumptions, for every
unit vector $H\in\mathfrak s$ and every unit
eigenvector $y$ of $B$ as above, we have
\begin{equation}\label{eq:shift-identity}
 Q(NK,K)=0
 \qquad\text{and hence}\qquad
 Q((A-\beta I)Z,Z)=\beta-1.
\end{equation}
If $\beta=\max\operatorname{spec}B>1$,
then
\begin{equation}\label{eq:shift-support}
 Q(PX,X)+2(\beta-1)Q(H,X)\leq 2\beta-1
 \qquad\text{for all }X\in\OO.
\end{equation}
Moreover, in this case
\begin{equation}\label{eq:shift-sign}
 Q(w,D)\leq0,
 \qquad\text{with equality only if }w=0.
\end{equation}
If $\beta=\min\operatorname{spec}B<1$,
both inequalities are reversed, with
equality in \eqref{eq:shift-sign} again
implying $w=0$.
\end{proposition}

\begin{proof}
We first choose the linear term in $f_U$
in such a way that $y$ belongs to the kernel
of the Hessian at $H$.
For this purpose take $U=(\beta-1)H$.
Since $U\in\mathfrak s$, our assumption on the
right translations allows us to apply
Lemma~\ref{lem:shift-orbit}.

For $X\in\OO$, put $\delta=X-H$.
Since $X$ and $H$ both have norm one with
respect to $Q$, we have
$2Q(H,\delta)=-|\delta|^2$.
Using also $PH=H$, we obtain the exact
identity
\begin{equation}\label{eq:shift-difference}
 f_U(X)-f_U(H)=Q(N\delta,\delta).
\end{equation}
In particular, $H$ is a critical point of
$f_U$ on $\OO$, and half its Hessian at $H$
is given by the restriction of the quadratic
form of $N$ to
\[
 T_H\OO=(\mathfrak s\ominus\R H)\oplus
 \mathfrak m.
\]
Since $Ny=0$, the vector $y$ belongs to
the kernel of this Hessian.

By the Morse--Bott property established in
Lemma~\ref{lem:shift-orbit}, this kernel is
precisely the tangent space to the critical
manifold containing $H$.
Consequently, there exists a smooth curve
$X(s)$ of critical points of $f_U$ with
$X(0)=H$ and $X'(0)=y$.
We use this curve to derive the identity
\eqref{eq:shift-identity}.

Consider the local parametrization of $\OO$
near $H$ given by
\[
 v\longmapsto\Ad_{\exp_G(v)}H
 \qquad\text{for }v\in(\ker\ad_H)^\perp
 \text{ near }0.
\]
Since $[u,H]=y$, the curve $X(s)$ in these
coordinates has the form $su+O(s^2)$.
Writing $\delta(s)=X(s)-H$, we thus obtain
\[
 \delta(s)=sy+s^2(-K/2+z)+O(s^3),
\]
where $z\in T_H\OO$ comes from the
second-order term in the local coordinates.
The normal contribution $-K/2$ follows
from the identity
$[u,[u,H]]/2=-K/2$.

Since every point $X(s)$ is critical for
$f_U$ on $\OO$, we have
\[
 [P(X(s)+U),X(s)]=0.
\]
By the choice of $U$, this equation is
equivalent to $[N\delta(s),X(s)]=0$.
Since $Ny=0$ and $NK$ commutes with $H$,
the coefficient of order two in this
equation gives $[Nz,H]=0$.
On the other hand, $N$ preserves
$T_H\OO=(\ker\ad_H)^\perp$.
Thus $Nz$ belongs to both $\ker\ad_H$
and its orthogonal complement and
must therefore vanish.

We now return to
\eqref{eq:shift-difference}.
Since $Ny=0$ and $Nz=0$, the coefficient
of order four in its right-hand side is
$Q(NK,K)/4$.
In particular, no knowledge of the
third-order term in the expansion of
$\delta(s)$ is needed, since it would
only contribute to this coefficient
through pairing with $Ny$.
As $f_U$ is constant along the curve
of critical points, this coefficient
must vanish.
Hence $Q(NK,K)=0$, which also gives
\[
 Q((A-\beta I)Z,Z)=\beta-1.
\]
This proves \eqref{eq:shift-identity}
for every eigenvalue $\beta$, including
the case $\beta=1$.

Suppose now that
$\beta=\max\operatorname{spec}B>1$.
Then $N$ is negative semidefinite on
$T_H\OO$, since its restriction to
$\mathfrak s\ominus\R H$ is
$(1-\beta)I$.
Consequently, the Hessian of $f_U$ at
$H$ is negative semidefinite.
By the Morse--Bott property, this
implies that $H$ is a local maximum
of $f_U$ on $\OO$.
Lemma~\ref{lem:shift-orbit} therefore
shows that it is also a global maximum.
Since $f_U(H)=2\beta-1$, we obtain
\eqref{eq:shift-support}.
Similarly, if
$\beta=\min\operatorname{spec}B<1$,
the Hessian at $H$ is positive
semidefinite and $H$ is a global
minimum, giving the reversed inequality.

We now use the extremal property of
$H$ to obtain \eqref{eq:shift-sign}.
Unlike in the first part of the proof,
we no longer need to consider curves
contained in the critical manifold.
Instead, we choose curves in $\OO$
whose third-order term can be varied
freely in $\mathfrak m$.
For an arbitrary $v\in\mathfrak m$,
put
\[
 X(s)=\Ad_{\exp_G(su+s^3U_Hv)}H.
\]
The term $s^3U_Hv$ in the exponent
contributes $v$ to the third-order
term of $X(s)$, since $[U_Hv,H]=v$.
Expanding the adjoint action and
using $[u,y]=-K$ and $[u,K]=D$ gives
\[
 \begin{aligned}
 X(s)-H
 ={}&sy-\tfrac12s^2K+s^3(v-D/6)\\
 &-s^4\left(
 \tfrac12([v,u]+[y,U_Hv])
 +\tfrac1{24}[u,D]\right)+O(s^5).
 \end{aligned}
\]
Here the two mixed brackets in the
fourth-order term come from the second
power of $\ad_{su+s^3U_Hv}$ in the
exponential series.

Conjugation by $\exp_G(\pi H)$ fixes
$H$ and acts as minus the identity
on $\mathfrak m$.
It therefore replaces $X(s)$ by
$X(-s)$.
Since this conjugation preserves $f_U$,
the function $f_U(X(s))-f_U(H)$ is even
in $s$.
Moreover, by \eqref{eq:shift-difference}
and \eqref{eq:shift-identity}, its
coefficients of orders two and four
vanish.
Thus its first possibly nonzero
coefficient is that of order six.
To compute this coefficient, the above
expansion of $X(s)-H$ to order four
suffices, since the unknown fifth-order
term would only contribute through
pairing with $Ny=0$.

Recall that $w=[u,NK]$.
By invariance of $Q$, we have
\[
 Q(NK,[v,u])=Q(w,v)
 \qquad\text{and}\qquad
 Q(NK,[u,D])=-Q(w,D).
\]
Furthermore, since $NK$ commutes
with $H$, its adjoint action on
$\mathfrak m$ commutes with $U_H$.
Consequently,
\[
 \begin{aligned}
 Q(NK,[y,U_Hv])
 &=Q([NK,y],U_Hv)\\
 &=-Q([NK,U_Hy],v)\\
 &=Q(w,v).
 \end{aligned}
\]

Substituting the expansion of
$X(s)-H$ into
\eqref{eq:shift-difference} and using
these identities, we obtain the
coefficient of order six
\[
 Q(N(v-D/6),v-D/6)
 +Q(w,v)-\tfrac1{24}Q(w,D).
\]
In terms of $t=v-D/6$, this can be
written as
\[
 Q(Nt,t)+Q(w,t)+\tfrac18Q(w,D).
\]

If $H$ is a global maximum, this
expression must be nonpositive for
every $t\in\mathfrak m$.
If $H$ is a global minimum, it must
be nonnegative for every such $t$.
In particular, taking $t=0$ gives
the asserted sign of $Q(w,D)$.

Finally, if $Q(w,D)=0$, the above
quadratic polynomial in $t$ has an
extremum at $t=0$.
Its differential at this point,
given by $Q(w,\cdot)$, must therefore
vanish on all of $\mathfrak m$.
Since $w\in\mathfrak m$, we conclude
that $w=0$, proving the last assertion.
\end{proof}

\section{From one bracket to a family of geodesics}\label{sec:root-return}

In view of the decomposition \eqref{eq:right-blocks},
biinvariance of the metric is equivalent to both $A$
and $B$ being the identity.
We first show that it actually suffices to establish
this property for $B$.
Indeed, once $B=I$, the Morse--Bott property of $q_P$
on $\OO$, together with the algebraic structure of
this orbit, also determines the restriction of $P$
to $\mathfrak z$.

\begin{lemma}\label{lem:flat-orbit}
Under the assumptions and in the normalization of
\eqref{eq:right-blocks}, if $B=I$, then $P=I$.
\end{lemma}

\begin{proof}
If $B=I$, the identity \eqref{eq:shift-difference}
with $\beta=1$ and $U=0$ shows that the Hessian
of $q_P$ on $\OO$ vanishes at $H$.
Since $q_P|_{\OO}$ is Morse--Bott by
Proposition~\ref{orbit-perfection}, the critical
manifold containing $H$ has the same dimension
as $\OO$ and is therefore open in $\OO$.
The function $q_P$ is thus constant on an open
subset of the orbit.
By analyticity and connectedness of $\OO$, it
follows that $q_P$ is constant on the entire orbit,
with value one by our normalization.

We now show that constancy on this particular orbit
already determines the metric operator on all of $\g$.
For this purpose consider the symmetric bilinear form
\[
 S(X,Y):=Q((P-I)X,Y).
\]
Since the unit sphere of $\mathfrak s$ is contained
in $\OO$, homogeneity and polarization imply that
$S$ vanishes on $\mathfrak s\times\mathfrak s$.
The same is true on every conjugate of
$\mathfrak s$.

Extend $S$ complex bilinearly to the complexified
Lie algebra $\g_{\mathbb C}$.
Choose a system of positive roots and denote its
highest root by $\theta$.
Let $e_\theta$ and $f_\theta$ be nonzero vectors
in the complex root spaces corresponding to
$\theta$ and $-\theta$, respectively.
Since the highest root is long, these two vectors
belong to the complexification of a conjugate of
$\mathfrak s$.
The preceding observation therefore gives
\[
 S(ae_\theta,af_\theta)=0
\]
for every element $a$ of the compact adjoint group.

In fact, the same identity holds for every element
$a$ of the connected complex adjoint group.
To see this, choose a real basis of $\g$ and
consider products of exponentials of the adjoint
operators associated with its elements.
The identity holds when all the parameters in
these products are real.
Since the corresponding expression depends
holomorphically on the parameters, the identity
extends to complex parameters.
Such products give local coordinates near the
identity in the complex adjoint group, and
connectedness then gives the assertion.

Consider now the subgroup generated by the
exponentials of the positive root spaces.
This subgroup fixes $e_\theta$, since $\theta$
is the highest root.
We claim that the linear span of its translates
of $f_\theta$ is the whole of $\g_{\mathbb C}$.
Indeed, by differentiating products of
exponentials associated with positive simple
roots, we see that this span contains every
vector obtained from $f_\theta$ by successive
applications of the corresponding adjoint
operators.
Let $V$ denote the span of all these vectors,
including $f_\theta$ itself.
By construction, $V$ is invariant under the
positive simple root operators.
It is also invariant under the complexified
torus algebra, since the nonzero vectors
obtained in this way are weight vectors.
Moreover, $V$ is invariant under the negative
simple root operators.
To see this, one may commute such an operator
successively through the positive simple root
operators.
The commutators that occur are either zero or
operators associated with the complexified
torus algebra, and the negative simple root
operator annihilates $f_\theta$.
Since the positive and negative simple root
spaces generate $\g_{\mathbb C}$, the subspace
$V$ is a nonzero ideal in $\g_{\mathbb C}$.
As $\g_{\mathbb C}$ is simple, we conclude that
$V=\g_{\mathbb C}$, proving the claim.

Since the subgroup considered above fixes
$e_\theta$, it follows from
$S(ae_\theta,af_\theta)=0$ that
$S(e_\theta,Y)=0$ for every $Y\in\g_{\mathbb C}$.
Thus $e_\theta$ belongs to the radical of $S$.
Applying the same argument to the form obtained
by conjugation with any element of $G$ shows
that every compact conjugate of $e_\theta$
belongs to the radical of $S$ as well.
The complex linear span of these conjugates
is invariant under the adjoint action of $G$
and hence is a nonzero ideal in $\g_{\mathbb C}$.
By simplicity, this span is the entire
complexified Lie algebra.
Consequently, $S=0$, which implies $P=I$.
\end{proof}

By Lemma~\ref{lem:flat-orbit}, it remains to exclude
the possibility that $B$ has an eigenvalue different
from one.
To this end we consider an extremal eigenvalue as
in Proposition~\ref{prop:extreme}.

The following lemma provides an obstruction that
will allow us to reduce this problem to computations
in comparatively small root subalgebras.
Its proof shows how a single bracket identity
would give rise to a family of stationary
geodesics whose return maps detect a difference
between two metric coefficients.

\begin{lemma}\label{lem:one-bracket}
Suppose that $y\in\mathfrak m$ is a unit eigenvector
of $B$ with eigenvalue $\beta$, where either
$\beta=\max\operatorname{spec}B>1$ or
$\beta=\min\operatorname{spec}B<1$.
Then
\[
 [U_Hy,[y,U_Hy]]\ne 2y
 \qquad\text{for every unit vector }H\in\mathfrak s.
\]
More generally, we have $\|\ad_y\|>\sqrt2$, where
the operator norm is taken on $\g$ with respect
to $Q$.
\end{lemma}

\begin{proof}
We first show that the bracket identity excluded
in the statement would imply the estimate
$\|\ad_y\|\leq\sqrt2$.
Suppose that $D=2y$ for a unit vector
$H\in\mathfrak s$, where we use the notation
introduced in \eqref{eq:bracket-data}.
Then $[y,u]=K$ and $[u,K]=2y$.
Since $K\in\mathfrak s\oplus\mathfrak z$
commutes with $H$ and $[H,u]=-y$, applying
$\ad_H$ to the latter identity gives
$[K,y]=2u$.
Consequently, the vectors $K,\sqrt2y,\sqrt2u$
have the brackets of the standard basis of
$\su(2)$ with structure constant two.

As in the proof of Lemma~\ref{lem:midpoint-fiber},
we integrate the corresponding Lie algebra
homomorphism to a homomorphism from $\SU(2)$
into $G$. Since $\sqrt2y$ corresponds to a
standard unit imaginary quaternion, we obtain
$\exp_G(2\pi\sqrt2y)=e$.
Thus $\sqrt2y$ is an integral generator.
Recall that, in our normalization, the long
roots have length two since the corresponding
coroots have length one.
After conjugating $\sqrt2y$ into the Lie algebra
of a maximal torus, we see that the rotation
speeds of $\ad_{\sqrt2y}$ are integers of
absolute value at most
$2|\sqrt2y|=2\sqrt2<3$.
They therefore have absolute value at most two,
which gives $\|\ad_y\|\leq\sqrt2$.

It therefore suffices to exclude the possibility that
$\|\ad_y\|\leq\sqrt2$. We first show that this bound
forces the bracket identity $D=2y$ simultaneously
for three orthogonal directions in $\mathfrak s$.

Choose an oriented orthonormal basis
$H_1,H_2,H_3$ of $\mathfrak s$ such that
$[H_i,H_j]=2H_k$ for cyclic permutations
$(i,j,k)$, and put $U_i=U_{H_i}$.
Using the notation of \eqref{eq:bracket-data}
for each of these vectors, we write
$u_i=U_i y$ and
\[
 K_i=[y,u_i]=H_i+Z_i
 \qquad\text{as well as}\qquad
 D_i=[u_i,K_i].
\]
For cyclic permutations $(i,j,k)$, the
adjoint action of $\exp_G(\pi H_i/2)$
sends $y$ and $u_k$ to $u_i$ and $-u_j$,
respectively.
On $\mathfrak s$ this action sends $H_k$
to $-H_k$, whereas it fixes $Z_k$.
Applying it to $K_k=[y,u_k]=H_k+Z_k$,
we obtain
\[
 [u_i,u_j]=H_k-Z_k.
\]

Pairing the Jacobi identity for $y,u_1,u_2$
with $u_3$ and using invariance of $Q$
together with the preceding bracket identities,
we obtain
\[
 0=\sum_{i=1}^3Q(H_i+Z_i,H_i-Z_i).
\]
Since $\mathfrak s$ and $\mathfrak z$ are
orthogonal, this gives
\begin{equation}\label{eq:three-brackets}
 \sum_{i=1}^3|Z_i|^2=3
 \qquad\text{and hence}\qquad
 \sum_{i=1}^3|K_i|^2=6.
\end{equation}
Note that these identities hold for every
unit vector $y\in\mathfrak m$, independently
of our assumption on the norm of $\ad_y$.

Under this additional assumption, however,
we have
$|K_i|^2=|[y,u_i]|^2\leq2$ for every $i$.
The second identity in
\eqref{eq:three-brackets} therefore forces
$|K_i|^2=2$ for all three indices.
Moreover, each $u_i$ is conjugate to $y$
and hence satisfies the same bound on the
norm of its adjoint operator.
In particular, $-\ad_{u_i}^2\leq2I$.
Since
\[
 Q(-\ad_{u_i}^2y,y)=|K_i|^2=2,
\]
equality in this bound implies
\[
 D_i=-\ad_{u_i}^2y=2y
 \qquad\text{for every }i.
\]

We now apply the identities from
Proposition~\ref{prop:extreme}.
Writing $w_i=[u_i,NK_i]$, where
$N=P-\beta I$, we have
\[
 Q(w_i,y)=Q(NK_i,K_i)=0
\]
by \eqref{eq:shift-identity}.
Since $D_i=2y$, it follows that
$Q(w_i,D_i)=0$.
The equality assertion in
\eqref{eq:shift-sign} therefore gives
$w_i=0$ for every $i$.

These relations allow us to describe both
the Lie subalgebra generated by $\mathfrak s$
and $y$ and the restriction of the ambient
metric operator to it.
Since $D_i=2y$ and $[u_i,H_i]=y$, we have
$[u_i,Z_i]=y$.
Bracketing this identity with $H_i$ gives
$[Z_i,y]=u_i$.
As $Z_i$ commutes with $\mathfrak s$,
we also obtain
\[
 [Z_i,u_j]=U_jU_i y
 \qquad\text{for all }i,j.
\]
Since $y$ is a unit vector, the quaternion relations
for the operators $U_i$ imply that $y,u_1,u_2,u_3$
are orthonormal. Together with the invariance of $Q$,
this gives
\[
 Q(Z_i,Z_j)=Q([Z_i,y],u_j)=Q(u_i,u_j)
 =\delta_{ij}.
\]
Moreover, for cyclic permutations $(i,j,k)$,
the Jacobi identity yields
\[
 \begin{aligned}
 \relax[Z_i,Z_j]
 &=[Z_i,[y,u_j]]\\
 &=[u_i,u_j]+[y,U_jU_i y]\\
 &=-2Z_k.
 \end{aligned}
\]
Thus the vectors $-Z_i$ satisfy the same
bracket relations as the basis vectors $H_i$
of $\mathfrak s$.

We identify the resulting subalgebra with
$\spp(2)$ as follows.
Let $\mathbf e_1,\mathbf e_2,\mathbf e_3$
be the standard imaginary quaternion units.
The vectors $H_i$ and $-Z_i$ correspond to
the diagonal matrices with a single nonzero
entry $\mathbf e_i$ in the first and second
positions, respectively.
For $z\in\HH$, write
\[
 Y_z=\begin{pmatrix}
 0&z\\
 -\bar z&0
 \end{pmatrix}.
\]
We identify $Y_{1/\sqrt2}$ with $y$ and
$Y_{\mathbf e_i/\sqrt2}$ with $u_i$.

Indeed, in these coordinates the bracket
of $Y_{1/\sqrt2}$ and
$Y_{\mathbf e_i/\sqrt2}$ is the diagonal
matrix with entries $\mathbf e_i$ and
$-\mathbf e_i$.
Similarly, for cyclic permutations $(i,j,k)$,
the bracket of $Y_{\mathbf e_i/\sqrt2}$
and $Y_{\mathbf e_j/\sqrt2}$ is the
diagonal matrix with both entries equal
to $\mathbf e_k$.
These agree with the identities
$[y,u_i]=H_i+Z_i$ and
$[u_i,u_j]=H_k-Z_k$.
The actions of the diagonal matrices on
the off-diagonal ones agree as well, by
the relations
$[H_i,u_j]=U_iU_jy$ and
$[Z_i,u_j]=U_jU_i y$.
It follows that the ten vectors
$H_i,-Z_i,y,u_i$ span a Lie subalgebra
$\mathfrak l$ isomorphic to $\spp(2)$.
Furthermore, since $u_i=[H_i,y]$ and
$Z_i=[y,u_i]-H_i$, this is precisely
the subalgebra generated by $\mathfrak s$
and $y$.

To apply the return test of
Lemma~\ref{plane-return}, it is not
sufficient to determine the orthogonal
compression of $P$ to $\mathfrak l$.
We also need to control the components
of $P$ sending vectors in $\mathfrak l$
outside this subalgebra.
For this purpose put
\[
 J_i:=AZ_i-(2\beta-1)Z_i.
\]
Since $w_i=[u_i,NK_i]=0$ and
$[u_i,H_i]=[u_i,Z_i]=y$, we obtain
$[u_i,J_i]=0$.
Moreover, $J_i\in\mathfrak z$ and hence
commutes with every element of
$\mathfrak s$.
Since $y=-[H_i,u_i]$, it follows that
$J_i$ also commutes with $y$.
Consequently, $J_i$ centralizes the
subalgebra $\mathfrak l$ generated by
$\mathfrak s$ and $y$.

By invariance of $Q$ and simplicity
of $\mathfrak l$, we therefore have
$J_i\perp\mathfrak l$.
In particular,
\[
 2\beta-1=Q(AZ_i,Z_i)>0.
\]
Recall also that $By=\beta y$ and
that $B$ commutes with all the operators
$U_i$.
Thus $y$ and all the $u_i$ are
eigenvectors of $P$ with eigenvalue
$\beta$.

In the above identification of
$\mathfrak l$ with $\spp(2)$, put
$L=\diag(1,2\beta-1)$.
The restriction of $P$ to $\mathfrak l$
can then be written as
\begin{equation}\label{eq:ambient-two-lines}
 PY=\tfrac12(LY+YL)+J(Y)
 \qquad\text{for every }Y\in\mathfrak l,
\end{equation}
where $J$ is a linear map satisfying
\[
 J(\mathfrak l)\subset
 \mathfrak l^\perp\cap Z_{\g}(\mathfrak l)
 \qquad\text{and}\qquad
 J(Y_z)=0
 \quad\text{for every }z\in\HH.
\]
In particular, all the hypotheses of
Lemma~\ref{plane-return} are satisfied.
Applying that lemma to the two diagonal
coefficients of $L$, we obtain
$1=2\beta-1$ and hence $\beta=1$.
This contradicts our assumption on
the extremal eigenvalue $\beta$ and
completes the proof.
\end{proof}

\subsection{The unitary and symplectic groups and the group of type
\texorpdfstring{$G_2$}{G2}}

For the unitary and symplectic groups, we will
show that the bracket identity excluded in
Lemma~\ref{lem:one-bracket} is forced by the
existence of an extremal eigenvalue different
from one.
In these cases the relevant brackets can be
computed using the corresponding matrix
representations.
For the group of type $G_2$, a more direct
argument is available because the centralizer
of a long root subalgebra is three-dimensional.

\begin{proposition}\label{prop:acg}
Let $G$ be a compact simply connected Lie group
with simple Lie algebra of type $A$, $C$ or $G_2$,
and let $g$ be a pointwise taut left invariant
metric on $G$.
If the connected subgroup corresponding to a
long root acts isometrically by right translations,
then $g$ is biinvariant.
\end{proposition}

\begin{proof}
We use the normalization introduced in
\eqref{eq:right-blocks}.
If $\mathfrak m=0$, then
$\g=\mathfrak s\oplus\mathfrak z$
and $\mathfrak s$ is an ideal in $\g$.
By simplicity, we obtain
$\g=\mathfrak s$, so the assertion follows
from the normalization.
This includes the case of rank one.

Otherwise, by Lemma~\ref{lem:flat-orbit},
it suffices to show that $B=I$.
Suppose therefore that $B\ne I$.
If $B$ has an eigenvalue greater than one,
we let $\beta$ be its largest eigenvalue.
Otherwise, we take its smallest eigenvalue
$\beta<1$.
In either case, let $y\in\mathfrak m$ be
a corresponding unit eigenvector.

We first consider the unitary groups.
In the matrix representation of $\su(2+d)$
we use the normalization
$Q(X,X)=-\tr(X^2)/2$ and take
$\mathfrak s$ to be the subalgebra
$\su(2)$ on the first two coordinates.
Since $y\in\mathfrak m$, it has the form
\[
 y=\begin{pmatrix}
 0&Y\\
 -Y^*&0
 \end{pmatrix},
\]
where the upper right block $Y$ has
Frobenius norm one.
Choosing suitable unitary bases on the
two summands, we may assume that $Y$
is in singular value form, with $P$
expressed in the same coordinates.
For $d\geq2$, we can thus write
\[
 Y=(\diag(a,b),0),
\]
where $a,b\geq0$ and $a^2+b^2=1$.

Choose a unit vector $H\in\mathfrak s$
whose two diagonal entries vanish.
The upper right block of $u=U_Hy$
is then $HY$.
Consequently, the diagonal blocks of
$K=[y,u]$ are given by
\[
 YY^*H+HYY^*=H
\]
on the first summand and by
\[
 -2Y^*HY=2abS
\]
on the second summand, where $S$ is
the matrix $-H$ on the first two
coordinates of that summand, extended
by zero.
It follows that $Z=2abS$ in the
decomposition $K=H+Z$ of
\eqref{eq:bracket-data}.

For $d=1$, the same calculation with
$Y=(1,0)^{\mathsf t}$ shows that
$Z=0$.
Equation~\eqref{eq:shift-identity}
would then imply $\beta=1$,
contrary to our choice of $\beta$.

Suppose therefore that $d\geq2$.
The matrix $S$ is conjugate to $H$
and hence belongs to $\OO$.
Moreover, $S$ is orthogonal to $H$.
We can therefore apply the global
bound \eqref{eq:shift-support}
to $S$.
When $\beta$ is the largest eigenvalue
and $\beta>1$, this gives
$Q(AS,S)\leq2\beta-1$.
Together with the identity
\eqref{eq:shift-identity} and the
expression $Z=2abS$, we obtain
\[
 \begin{aligned}
 \beta-1
 &=4a^2b^2\bigl(Q(AS,S)-\beta\bigr)\\
 &\leq4a^2b^2(\beta-1)
 \leq\beta-1.
 \end{aligned}
\]
Here the last inequality follows from
$4a^2b^2\leq(a^2+b^2)^2=1$.
When $\beta$ is the smallest eigenvalue
and $\beta<1$, both inequalities are
reversed.

In either case, equality must hold
throughout.
In particular, $4a^2b^2=1$, which
together with $a^2+b^2=1$ gives
$a=b=1/\sqrt2$.
Consequently, $Z=S$.
The upper right block of $[u,Z]$
on the two chosen coordinates is
then
$HY(-H)=Y$, and it vanishes on the
remaining coordinates.
Hence $[u,Z]=y$.
Since also $[u,H]=y$, we obtain
$D=[u,K]=2y$.
This contradicts Lemma~\ref{lem:one-bracket}
and proves the assertion for the
unitary groups.

For the symplectic groups, the
corresponding bracket identity follows
directly from the matrix representation.
In $\spp(1+d)$, use the normalization
$Q(X,X)=-\operatorname{Re}\tr(X^2)$
and take $\mathfrak s$ to be the
subalgebra acting on the first
quaternionic line.
The upper right row $Y$ of $y$
has squared norm $1/2$.
By choosing a suitable quaternionic
basis of the orthogonal complement
of the first line, we may assume that
\[
 Y=(1/\sqrt2,0,\ldots,0).
\]
For a unit imaginary quaternion
$H\in\mathfrak s$, the two diagonal
blocks of $K=[y,U_Hy]$ are again
given by $YY^*H+HYY^*$ and
$-2Y^*HY$, respectively.
The first is $H$ and the second
acts as $-H$ on the second
quaternionic line and vanishes on
its orthogonal complement in the
outer summand.
It follows that $[u,Z]=y$ and
hence $D=2y$, giving the same
contradiction to
Lemma~\ref{lem:one-bracket}.

Finally, consider the group of
type $G_2$.
In this case we first obtain
additional information about the
restriction of $P$ to $\mathfrak z$.
In the root system of type $G_2$, the roots
perpendicular to the chosen long root form a pair
of opposite short roots.
By orthogonality, their sums and differences with
the chosen long root have length greater than
that of a long root and hence are not roots.
Consequently, the corresponding real root plane
commutes with $\mathfrak s$.
Since the root system has rank two, the centralizer
$\mathfrak z$ consists precisely of this root plane
and the line spanned by its coroot.
In particular, $\mathfrak z$ is a three-dimensional
simple Lie algebra.

Let $K$ be the identity component
of the centralizer in $G$ of the
connected subgroup corresponding
to $\mathfrak s$.
Since the latter subgroup is an
image of $\SU(2)$, it is compact.
By assumption, its right
translations are isometries.
Together with left invariance
of the metric, this implies that
its conjugations act isometrically
on $G$.
The subgroup $K$ is therefore the
identity component of the common
fixed point set of a compact
group of isometries.
By Proposition~\ref{VT},
the identity is intrinsically taut
in $K$.
Since the induced metric on $K$
is left invariant, it is pointwise
taut.
Applying Lemma~\ref{ideal-compression}
to its three-dimensional simple
Lie algebra $\mathfrak z$, we
conclude that $A=\alpha I$ for
some $\alpha>0$.

For every unit eigenvector $y$
of $B$ with eigenvalue $\beta$,
we now sum \eqref{eq:shift-identity}
over the three basis vectors
$H_1,H_2,H_3$ of $\mathfrak s$.
Since $A=\alpha I$, the resulting
identity is
\[
 (\alpha-\beta)\sum_{i=1}^3|Z_i|^2
 =3(\beta-1).
\]
By \eqref{eq:three-brackets}, this
reduces to
$\alpha-\beta=\beta-1$.
In particular, every eigenvalue
of $B$ is equal to
$(\alpha+1)/2$, so $B$ is scalar.

We are now free to choose any
unit vector $y\in\mathfrak m$
when applying
\eqref{eq:shift-identity}.
The long roots of $G_2$ form a
closed root subsystem of type
$A_2$.
In the corresponding subalgebra
isomorphic to $\su(3)$, use the
normalization
$Q(X,X)=-\tr(X^2)/2$ and take
the original subalgebra
$\mathfrak s$ on the first two
coordinates.
Writing $E_{ij}$ for the matrix
units, we choose
\[
 H=E_{12}-E_{21}
 \qquad\text{and}\qquad
 y=E_{23}-E_{32}.
\]
Then $[H,y]=E_{13}-E_{31}$ and
$[H,[H,y]]=-y$, so that
$y\in\mathfrak m$.
On the other hand,
\[
 [y,[H,y]]=H.
\]
Consequently, $Z=0$ in the
notation of \eqref{eq:bracket-data}.
Equation~\eqref{eq:shift-identity}
therefore gives $\beta=1$.
Since $B$ is scalar, we have
$B=I$, and the assertion follows
from Lemma~\ref{lem:flat-orbit}.
\end{proof}

\section{Long roots and double rotations}\label{sec:long-roots}

For the remaining root systems, we return to the
situation of Proposition~\ref{prop:right-action},
where $q\in h(C)$ is a midpoint such that conjugation
by $q$ is an isometry.
In this case we have the additional information
that $B\geq I$ and that $q_P|_{\OO}$ attains its
minimum value one at every unit vector in
$\mathfrak s=\mathfrak s_q$.

By Lemma~\ref{lem:flat-orbit}, it suffices to show
that $B=I$.
Suppose therefore that
$\beta=\max\operatorname{spec}B>1$ and choose a unit
eigenvector $y\in\ker(B-\beta I)$.
Writing $\kappa=\beta-1$, we obtain from the minimum
property of $q_P$ and the global bound
\eqref{eq:shift-support}
\begin{equation}\label{eq:both-orbit-bounds}
 1\leq Q(PX,X)\leq
 2\beta-1-2\kappa Q(H,X)
 \qquad\text{for all }X\in\OO
\end{equation}
and every unit vector $H\in\mathfrak s$.
We will use these inequalities for a few suitably
chosen double rotations corresponding to coroots
of long roots.

Our aim is to find a unit vector $H\in\mathfrak s$
such that, with $u=[H,y]$, the bracket identity
\[
 D=[u,[y,u]]=2y
\]
holds, contrary to Lemma~\ref{lem:one-bracket}.
In most of the remaining types, there is a Lie
subalgebra isomorphic to $\so(8)$ containing
$\mathfrak s$, in which the required brackets
can be computed explicitly.
However, since $y$ has been chosen as an
eigenvector of the metric operator on the
ambient Lie algebra, we must first show that
this subalgebra can also be chosen to contain
$y$.

\begin{lemma}\label{lem:root-placement}
Suppose that $\g$ has type $B_r$ or $D_r$ with
$r\geq4$, or one of the exceptional types
$F_4,E_6,E_7,E_8$.
Then for every $y\in\mathfrak m$ there exists
a Lie subalgebra of type $D_4$ containing both
$\mathfrak s$ and $y$ and formed from long roots
of $\g$.
\end{lemma}

\begin{proof}
Choose a unit vector $H_0\in\mathfrak s$ and a
maximal torus whose Lie algebra contains $H_0$.
Recall that, in our normalization, $H_0$ is
the coroot associated with a long root.

We first find a closed root subsystem of type
$D_4$ consisting entirely of long roots.
In the usual coordinates for the root systems
of type $B_r,D_r$ and $F_4$, we can take the
roots $\pm e_i\pm e_j$ for
$1\leq i<j\leq4$.
Indeed, whenever a sum of two such roots is a
root, it belongs to the same subsystem.
In particular, it cannot be a short root of
$B_r$ or $F_4$, since its coordinates are
integers whose sum is even.

For the exceptional root systems of type
$E_6,E_7$ and $E_8$, we take the simple roots
corresponding to the branching vertex and
its three neighbors in the Dynkin diagram.
The root system generated by these four
simple roots is of type $D_4$.
Moreover, it contains every root in their
linear span.
To see this, recall that a positive root
which is not simple has positive inner
product with some simple root occurring
in its expression.
Reflection in this simple root decreases
its height while keeping it positive and,
in our case, in the same linear span.
Induction on the height therefore gives
the assertion.
All roots of these three exceptional
systems have the same length.

Since the Weyl group acts transitively
on the long roots, we may choose the
subsystem so that $H_0$ is the coroot
associated with $e_1+e_2$ in its usual
$D_4$ coordinates.
The corresponding real root planes,
together with the span of their coroots,
give a Lie subalgebra
$\mathfrak d\cong\so(8)$ containing
$\mathfrak s$.

We now construct an abelian subspace of
$\mathfrak d\cap\mathfrak m$ with a useful
centralizer property.
Consider the four roots
\[
 e_1+e_3,\quad e_1-e_3,\quad
 e_2+e_4,\quad e_2-e_4.
\]
Each of these roots has value one on
$H_0$.
Moreover, they are pairwise orthogonal,
and any sum or difference of two of them
is longer than a long root.
Hence they are strongly orthogonal,
meaning that neither their sums nor
their differences are roots.
Consequently, their root subalgebras
commute with each other.

Choose a real unit vector in each of
the four root planes and denote their
linear span by $\mathfrak a$.
Since the four roots have value one
on $H_0$, the corresponding root
planes belong to the $-1$ eigenspace
of $\Ad_q$, so that
$\mathfrak a\subset\mathfrak d\cap\mathfrak m$.
Moreover, $\mathfrak a$ is abelian.
By conjugating with suitable elements
of the four commuting root subgroups,
we can map $\mathfrak a$ onto the
four-dimensional span of the
corresponding coroots.

We claim that for a generic element
$D_0\in\mathfrak a$,
\[
 \{V\in\mathfrak m\mid[V,D_0]=0\}
 =\mathfrak a.
\]
To see this, apply the above conjugation
to $D_0$.
For a generic choice of $D_0$, the
resulting element in the span of the
four coroots avoids every root
hyperplane which does not contain
this entire span.
Its centralizer is therefore the sum
of the torus algebra and the real
root planes corresponding to roots
orthogonal to all four coroots.

Every such root is strongly orthogonal
to the four chosen long roots.
Indeed, the sum or difference of
orthogonal roots, one of which is
long, has length greater than that
of a long root.
The corresponding root planes are
therefore fixed pointwise by the
conjugation used above.
The same is true of the orthogonal
complement of the span of the four
coroots in the torus algebra.

These fixed directions all commute
with $H_0$, since $H_0$ belongs to the
span of the four coroots.
They thus lie in the $+1$ eigenspace
of $\Ad_q$.
On reversing the conjugation, the
span of the four coroots is mapped
back to $\mathfrak a$, whereas the
other directions remain unchanged.
Intersecting the resulting centralizer
with $\mathfrak m$, the $-1$ eigenspace
of $\Ad_q$, proves the claim.

Finally, fix such an element
$D_0\in\mathfrak a$ and consider the
function
\[
 k\longmapsto Q(\Ad_k y,D_0)
\]
on the compact connected group
$Z_G(q)^0$.
At a maximum, the first derivative
vanishes, so by invariance of $Q$
the bracket $[\Ad_k y,D_0]$ is
orthogonal to the Lie algebra
$\mathfrak k=\mathfrak s\oplus\mathfrak z$
of this group.
On the other hand, both
$\Ad_k y$ and $D_0$ belong to
$\mathfrak m$, and therefore their
bracket belongs to $\mathfrak k$.
Consequently, the bracket vanishes.

By the claim, this implies that
$\Ad_k y\in\mathfrak a$ and hence
$\Ad_k y\in\mathfrak d$.
Since $\mathfrak s$ is an ideal
of $\mathfrak k$, the connected
group $Z_G(q)^0$ preserves
$\mathfrak s$ under conjugation.
Thus the Lie subalgebra
$\Ad_{k^{-1}}\mathfrak d$
contains both $\mathfrak s$ and
$y$, as required.
\end{proof}

Let $\mathfrak d\cong\so(8)$ now denote the subalgebra
containing $\mathfrak s$ and $y$ provided by the lemma.
We can thus carry out the bracket calculations in
$\mathfrak d$ while keeping the ambient metric operator
$P$ unchanged.
We do not replace the eigenvector $y$ by a
conjugate, but rather choose the subalgebra
so that it contains $y$.
In particular, we will only evaluate the
ambient bilinear form associated with $P$
on certain vectors in this subalgebra,
without assuming that $P$ preserves it.

\subsection{The four singular values}\label{sec:four-singular-values}
On the copy of $\so(8)$ obtained in
Lemma~\ref{lem:root-placement}, the
normalization of $Q$ is given by
$Q(X,Y)=-\tr(XY)/4$.
Indeed, a coroot associated with a long
root generates simultaneous rotations
of two orthogonal planes with angular
speed one and has norm one.

The involution corresponding to $q$
splits the underlying Euclidean space
$\R^8$ into two four-dimensional
subspaces.
We choose the orientation of the first
subspace so that $\mathfrak s$ is the
ideal of its rotation algebra
corresponding to self-dual two-forms.
This can be seen by taking $H_0$ to
be the sum of the first two plane
rotations, with the root plane
corresponding to $e_1+e_2$ completing
the three-dimensional ideal.

Since $y\in\mathfrak m$, it has the
form
\[
 y=\begin{pmatrix}
 0&Y\\
 -Y^\top&0
 \end{pmatrix}
\]
with respect to the above decomposition
of $\R^8$.
By choosing suitable orthonormal bases
on the two summands, we may assume that
\[
 Y=\sqrt2\,\diag(a,d,b,c),
\]
where $a\geq b\geq c\geq d\geq0$ are the
singular values of $Y/\sqrt2$.
Indeed, in a singular value decomposition
we can change corresponding signs in
both frames so as to preserve the chosen
orientation of the first summand.
The second summand has no prescribed
orientation.
The same argument applies when some
singular values coincide or vanish.

The chosen ordering pairs the largest
singular value with the smallest and
the two intermediate ones with each
other, which will be useful in the
following bracket calculations.
We put $n=a^2+b^2+c^2+d^2$.
Since
$Q(y,y)=\tfrac12\tr(YY^\top)=n$,
the normalization of $y$ gives $n=1$.
For the algebraic calculations below,
however, it will be convenient to
retain the variable $n$.

Let $J$ denote the positive quarter
turn of an oriented Euclidean plane.
With respect to the four successive
coordinate planes, we consider the
block diagonal endomorphisms
\[
 \begin{aligned}
 H&=\diag(J,J,0,0),\\
 S_1&=\diag(J,-J,0,0),\\
 S_2&=\diag(0,0,-J,-J),\\
 S_3&=\diag(0,0,-J,J).
 \end{aligned}
\]
These four vectors are orthonormal
with respect to $Q$.
By our choice of orientation, we have
$H\in\mathfrak s$, whereas the three
vectors $S_i$ belong to $\mathfrak z$.

To study the restriction of the
quadratic form of $A$ to their span,
write $S(t)=\sum_{i=1}^3t_iS_i$
for $t\in\R^3$ and introduce the
symmetric matrix $\mathcal N$ given by
\[
 \mathcal N_{ij}:=
 \kappa^{-1}Q((A-\beta I)S_i,S_j).
\]
We will use the two bounds in
\eqref{eq:both-orbit-bounds} to obtain
restrictions on the entries of this
matrix.

First, the three vectors $S_i$
belong to $\OO$, since each is a
double rotation conjugate to $H$.
The same is true of the vectors
\[
 \tfrac12(H+S(\epsilon))
 \qquad\text{for }\epsilon_i\in\{1,-1\}.
\]
Indeed, each of these vectors generates
one unit rotation in each of the two
four-dimensional summands of $\R^8$.
Such double rotations are conjugate
to $H$ by elements of $\SO(8)$.
The orientation can always be corrected
using a direction in the kernel of
the corresponding endomorphism.
Moreover, these conjugations are
realized by the adjoint action of
the connected subgroup of $G$
with Lie algebra $\mathfrak d$.

Applying \eqref{eq:both-orbit-bounds}
to $S_i$ and using $Q(H,S_i)=0$,
we obtain
$1\leq\beta+\kappa\mathcal N_{ii}
\leq2\beta-1$.
Since $\kappa=\beta-1>0$, this gives
$-1\leq\mathcal N_{ii}\leq1$.

For $X=(H+S(\epsilon))/2$, we have
$Q(H,X)=1/2$.
Using \eqref{eq:both-orbit-bounds}
and the definition of $\mathcal N$,
we obtain
\[
 4\leq4Q(PX,X)
 =1+3\beta+\kappa\epsilon^\top
 \mathcal N\epsilon\leq4\beta.
\]
As changing all three signs of
$\epsilon$ simultaneously does not
change the value of the quadratic
form, it suffices to consider the
four sign vectors of the form
$\epsilon=(1,\pm1,\pm1)^\top$.

Consequently, the matrix $\mathcal N$
satisfies the fourteen inequalities
\begin{equation}\label{eq:seven-measurements}
 \begin{gathered}
 -1\leq\mathcal N_{ii}\leq1
 \qquad\text{for }i=1,2,3,\\
 -3\leq\epsilon^\top\mathcal N\epsilon\leq1
 \qquad\text{for }\epsilon=(1,\pm1,\pm1)^\top.
 \end{gathered}
\end{equation}

We now compute the brackets $K=[y,u]$
and $[D,u]$ occurring in the identities
of Proposition~\ref{prop:extreme}.
We will see that their components in
the centralizer are contained in the
span of the three vectors $S_i$.
Thus only the information about $A$
encoded in $\mathcal N$ will be needed.

For the above choice of $H$, introduce
the vectors
\begin{equation}\label{eq:four-singular-data}
 \begin{aligned}
 t&=(a^2+d^2-b^2-c^2,\,
       2(ad+bc),\,2(ad-bc))^\top,\\
 \eta&=(t_2t_3,t_3t_1,t_1t_2)^\top.
 \end{aligned}
\end{equation}
With $u=[H,y]$ and $D=[u,K]$,
the bracket calculations give
\begin{equation}\label{eq:four-singular-brackets}
 \begin{aligned}
 K&=nH+S(t),\\
 [D,u]&=(n^2+|t|^2)H+2S(nt+\eta).
 \end{aligned}
\end{equation}
These identities hold even without
the normalization $n=1$.

To verify them, we can carry out the
calculation separately for the two
pairs $(a,d)$ and $(b,c)$ of singular
values.
For either such pair $(p,\ell)$,
put $Y_0=\sqrt2\,\diag(p,\ell)$.
The corresponding off-diagonal block
of $u$ is $JY_0$.
Thus the two diagonal blocks of
$K=[y,u]$ on the planes in question
are given by
\[
 Y_0Y_0^\top J+JY_0Y_0^\top
 =2(p^2+\ell^2)J
\]
and
\[
 -2Y_0^\top JY_0=-4p\ell J.
\]
Taking these expressions for both
pairs and writing the result in
terms of $H$ and the vectors $S_i$
gives the first identity in
\eqref{eq:four-singular-brackets}.

Computing the bracket of $u$ with
$K$, we obtain for the corresponding
off-diagonal block of $D$
\begin{equation}\label{eq:row-multipliers}
 D_0'=
 \diag\bigl(2(p^2+3\ell^2),
            2(\ell^2+3p^2)\bigr)Y_0.
\end{equation}
Using this block in place of
$Y_0$ in the first factor of the
calculation of $[y,u]$ gives the
corresponding two diagonal blocks
of $[D,u]$.
They are
\[
 4\bigl((p^2+\ell^2)^2
       +4p^2\ell^2\bigr)J
\]
and
\[
 -16p\ell(p^2+\ell^2)J.
\]
Taking the sums and differences of
these coefficients for the two
pairs of singular values gives the
second identity in
\eqref{eq:four-singular-brackets}.

We can now return to the normalization
$n=1$ and apply the identities from
Proposition~\ref{prop:extreme}.
Since $K=H+S(t)$, the identity
\eqref{eq:shift-identity} gives
$t^\top\mathcal N t=1$ by the
definition of $\mathcal N$.
Moreover, with $N=P-\beta I$ and
$w=[u,NK]$, invariance of $Q$ and
\eqref{eq:shift-sign} give
\begin{equation}\label{eq:four-singular-sign}
 \begin{aligned}
 0\geq\frac{Q(w,D)}{\kappa}
 &=\frac{Q(NK,[D,u])}{\kappa}\\
 &=-(1+|t|^2)
     +2t^\top\mathcal N(t+\eta)\\
 &=1+t^\top\mathcal N(2\eta-|t|^2t).
 \end{aligned}
\end{equation}
Here the second equality follows
from the bracket identities
\eqref{eq:four-singular-brackets},
and the last uses
$t^\top\mathcal N t=1$.

We have thus reduced the geometric
problem to an inequality involving
the four singular values and the
matrix $\mathcal N$, subject to
\eqref{eq:seven-measurements}.
The following lemma shows that
the right-hand side of
\eqref{eq:four-singular-sign} is in
fact nonnegative.
Furthermore, its vanishing will
leave us with only two possible
configurations of the singular
values.

\begin{lemma}\label{lem:eight-bound}
Let $a\geq b\geq c\geq d\geq0$ and put
$n=a^2+b^2+c^2+d^2$.
Let $t$ and $\eta$ be the vectors
defined in \eqref{eq:four-singular-data}.
If $\mathcal N$ is a symmetric matrix
satisfying \eqref{eq:seven-measurements},
then the polynomial
\[
 \Phi:=n^4+
 t^\top\mathcal N(2n\eta-|t|^2t)
\]
satisfies
\begin{equation}\label{eq:eight-lower}
 2\Phi\geq
 32(b-c)^8+84(c-d)^8+64(a-b)^4d^4.
\end{equation}
\end{lemma}

\begin{proof}
The ordering of the singular values
allows us to introduce the nonnegative
variables $r=a-b$, $s=b-c$ and $v=c-d$,
together with $d$.
Expressed in these variables, $2\Phi$
is a homogeneous polynomial of degree
eight, whose coefficients depend
affinely on the entries of $\mathcal N$.
Our aim is to obtain a lower bound for
each of these coefficients, using only
the inequalities
\eqref{eq:seven-measurements}.
Since all four variables are
nonnegative, the resulting coefficient
bounds will give a lower bound for
$2\Phi$ itself.

To describe the admissible matrices
$\mathcal N$, let $\epsilon$ range
over the four sign vectors
$(1,\pm1,\pm1)^\top$ and put
\[
 z_i:=\frac{1+\mathcal N_{ii}}2
 \qquad\text{and}\qquad
 b_\epsilon:=
 \frac{1-\epsilon^\top\mathcal N\epsilon}4.
\]
By \eqref{eq:seven-measurements},
all seven of these quantities belong
to the interval $[0,1]$.
Moreover, summing the four quadratic
measurements in the sign directions
gives
\[
 \sum_\epsilon
 \epsilon^\top\mathcal N\epsilon
 =4\tr(\mathcal N).
\]
Together with the definitions of
$z_i$ and $b_\epsilon$, this yields
the relation
\[
 2\sum_i z_i+\sum_\epsilon b_\epsilon=4.
\]

Conversely, the matrix $\mathcal N$
can be recovered from these seven
quantities.
Indeed, the four functions
$1,\epsilon_1\epsilon_2,
\epsilon_1\epsilon_3,
\epsilon_2\epsilon_3$ on the four sign
vectors are mutually orthogonal.
Using them to recover the
off-diagonal entries gives
\[
 \mathcal N=\diag(2z_i-1)
 -\tfrac12\sum_\epsilon
 b_\epsilon(\epsilon\epsilon^\top-I).
\]
Thus the admissible matrices correspond
precisely to the points of the unit
cube satisfying the above linear
relation.

We next show how the minimum of
each coefficient of $2\Phi$ over
this set can be determined directly.
Put $f=2n\eta-|t|^2t$, and denote the
coefficient of the monomial of
exponent $\alpha$ in a polynomial
$F$ in the variables $r,s,v,d$
by $[F]_\alpha$.
Substituting the above expression
for $\mathcal N$ into
$2\Phi=2n^4+2t^\top\mathcal N f$,
we obtain
\[
 \begin{aligned}
 2\Phi={}&2n^4-2t^\top f
     +4\sum_i z_i t_i f_i\\
 &+\sum_\epsilon b_\epsilon
 \bigl(t^\top f
       -(\epsilon^\top t)(\epsilon^\top f)\bigr).
 \end{aligned}
\]

For each $i$, we may express $2z_i$
as the sum of two numbers belonging
to $[0,1]$.
Together with the four quantities
$b_\epsilon$, this gives ten
numbers in $[0,1]$ whose sum is four.
Conversely, every admissible choice
of $z_i$ and $b_\epsilon$ arises in
this way.

For a fixed exponent $\alpha$, the
coefficient of $2\Phi$ is therefore
an affine function of these ten
numbers.
Its constant term is
$[2n^4-2t^\top f]_\alpha$.
The multiplier $[2t_i f_i]_\alpha$ occurs twice
for each $i=1,2,3$, whereas the multipliers
\[
 [t^\top f-
   (\epsilon^\top t)(\epsilon^\top f)]_\alpha
\]
occur once for each of the four sign vectors.

The minimum of this affine function
is attained by assigning the value
one to four coordinates with the
smallest multipliers and zero to
the remaining six.
Indeed, whenever a coordinate with
a smaller multiplier is not yet
equal to one while a coordinate
with a strictly larger multiplier
is positive, transferring a suitable
amount from the latter to the former
decreases the value of the function.
Thus the minimum $m_\alpha$ of the
coefficient is the constant term
plus the sum of the four smallest
multipliers, counted with
multiplicity.

It remains to determine the coefficients of the polynomial
giving the constant term and of the ten multiplier
polynomials, counted with multiplicity.
Since these polynomials are homogeneous of degree eight
in four variables, there are
$\binom{11}{3}=165$ possible monomials.
For each multi-index $\alpha$
of total degree eight, the
corresponding coefficient can
be obtained by finite differences as
\[
 [F]_\alpha=
 \frac{1}{\alpha!}
 \sum_{0\leq x\leq\alpha}
 (-1)^{8-|x|}
 \left(\prod_{i=1}^4
 \binom{\alpha_i}{x_i}\right)F(x),
\]
where the inequalities
$0\leq x\leq\alpha$ are understood
componentwise, $|x|=\sum_i x_i$
and $\alpha!=\prod_i\alpha_i!$.

Indeed, the sum in the numerator
is the mixed forward difference
of order $\alpha$ evaluated at
the origin.
Every other monomial of total
degree eight has an exponent
smaller than the corresponding
entry of $\alpha$ in at least
one variable and therefore makes
no contribution to this difference.
The monomial of exponent $\alpha$
itself contributes its coefficient
multiplied by $\alpha!$.
This also allows us to sort the
ten integer numerators before
dividing by the common factor
$\alpha!$.

The coefficient minima can be computed exactly using the
formulas derived above. To facilitate independent verification, we include
the following Python code, which implements the preceding
formulas using only integer arithmetic and hence without
any rounding.
In particular, we compute both the quotient and the
remainder in the division and explicitly verify that
the latter vanishes.
The code computes the minimum for each of the $165$
monomials of degree eight and verifies the bounds needed
in \eqref{eq:eight-lower}.
Since the total degree is even, the sign
$(-1)^{8-|x|}$ in the finite difference formula can be
written as $(-1)^{|x|}$.
In the formula for $f$, negative list indices refer to
entries counted from the end of the list, which gives
the cyclic products defining $\eta$ in
\eqref{eq:four-singular-data}.
\par\smallskip
\noindent\begin{minipage}{\linewidth}
\small
\begin{verbatim}
from itertools import product
from math import comb, factorial, prod

def terms(r,s,v,d):
    a,b,c = r+s+v+d, s+v+d, v+d
    n = a*a+b*b+c*c+d*d
    t = [a*a+d*d-b*b-c*c, 2*(a*d+b*c), 2*(a*d-b*c)]
    I = range(3)
    z = sum(x*x for x in t)
    f = [2*n*t[i-1]*t[i-2]-z*t[i] for i in I]
    p = sum(t[i]*f[i] for i in I)
    L = [2*n**4-2*p]
    for i in I:
        L.extend([2*t[i]*f[i]]*2)
    for j,k in product((-1,1),repeat=2):
        L.append(p-(t[0]+j*t[1]+k*t[2])*(f[0]+j*f[1]+k*f[2]))
    return L

def minimum(A):
    V = [0]*11
    for x in product(*(range(a+1) for a in A)):
        c = (-1)**sum(x)*prod(comb(a,b) for a,b in zip(A,x))
        V = [v+c*t for v,t in zip(V,terms(*x))]
    numerator = V[0] + sum(sorted(V[1:])[:4])
    denominator = prod(map(factorial,A))
    quotient, remainder = divmod(numerator, denominator)
    assert remainder == 0
    return quotient

m = {A:minimum(A) for A in product(range(9),repeat=4)
     if sum(A)==8}
assert len(m)==165 and min(m.values())==0
assert sum(x>0 for x in m.values())==151
assert (m[0,8,0,0],m[0,0,8,0],m[4,0,0,4])==(32,84,64)
\end{verbatim}
\end{minipage}
\par\smallskip\noindent
For example, for the monomial $r^4d^4$,
the constant coefficient in the affine
minimization is $448$, and the four
smallest multipliers are
$-128,-128,-128$ and $0$.
Adding them to the constant coefficient gives
the minimum $64$.

The corresponding minima for the
monomials $s^8$ and $v^8$ are $32$
and $84$, respectively.
Of the $165$ coefficient minima,
$151$ are positive and the remaining
$14$ vanish.
In particular, all other coefficients
of $2\Phi$ are nonnegative for every
admissible matrix $\mathcal N$.
Since the variables $r,s,v,d$ are
nonnegative, we conclude that
\[
 2\Phi\geq32s^8+84v^8+64r^4d^4.
\]
Returning to the original singular
values gives \eqref{eq:eight-lower}.
\end{proof}

We can now apply the polynomial bound
to the singular values of the extremal
eigenvector $y$.
The equality conditions will force
the bracket identity excluded in
Lemma~\ref{lem:one-bracket}.

\begin{proposition}\label{prop:eight-roots}
Suppose that $\g$ has one of the types
listed in Lemma~\ref{lem:root-placement}.
Then, under the assumptions of
Proposition~\ref{prop:right-action},
we have $B=I$.
\end{proposition}

\begin{proof}
By Proposition~\ref{prop:right-action},
we already know that $B\geq I$.
If $B\ne I$, we can therefore choose
$\beta=\max\operatorname{spec}B>1$
and a corresponding unit eigenvector
$y$ as above.

Since $n=1$, the polynomial $\Phi$
in Lemma~\ref{lem:eight-bound}
coincides with the right-hand side
of \eqref{eq:four-singular-sign}.
In particular, $\Phi\leq0$.
On the other hand, the inequality
\eqref{eq:eight-lower} gives
$\Phi\geq0$.
Equality must therefore hold, and
all three nonnegative terms on the
right-hand side of
\eqref{eq:eight-lower} must vanish.
Consequently,
\[
 b=c=d
 \qquad\text{and}\qquad
 (a-b)d=0.
\]
Together with
$a^2+b^2+c^2+d^2=1$, these
identities leave only two possibilities.
Either $a=1$ and $b=c=d=0$, or
$a=b=c=d=1/2$.

In the first case, the only nonzero
row of $Y$ is multiplied by two
in \eqref{eq:row-multipliers}.
In the second case, every row is
multiplied by two.
Hence in both cases we obtain
$D=2y$ in the subalgebra containing
$\mathfrak s$ and $y$, and therefore
also in the ambient Lie algebra.
This contradicts
Lemma~\ref{lem:one-bracket}.
Consequently, $B=I$.
\end{proof}

\subsection{Double rotations in dimension seven}
The remaining root system of type $B_3$
does not contain a subsystem of type
$D_4$.
Nevertheless, we can still use the
preceding polynomial estimate by
regarding one of the four singular
values as zero.
The relevant brackets then involve
only two directions in the centralizer.
The main point is to recover the
required restrictions on the quadratic
form from genuine double rotations
in dimension seven.

\begin{proposition}\label{prop:seven-roots}
Under the assumptions of
Proposition~\ref{prop:right-action},
if $\g$ has type $B_3$, then $B=I$.
\end{proposition}

\begin{proof}
Suppose that $B\ne I$.
Since $B\geq I$, we can again take
$\beta=\max\operatorname{spec}B>1$
and a corresponding unit eigenvector
$y\in\mathfrak m$.

We work in the matrix representation
of $\so(7)$ with the normalization
$Q(X,Y)=-\tr(XY)/4$.
The involution corresponding to $q$
gives the decomposition
$\R^7=\R^4\oplus\R^3$, with
$\mathfrak s$ again being the
self-dual ideal of the rotation
algebra of the first summand.
By choosing suitable orthonormal bases,
we may write the upper right block
of $y$ in the form
\[
 Y=\sqrt2
 \begin{pmatrix}
 a&0&0\\
 0&0&0\\
 0&b&0\\
 0&0&c
 \end{pmatrix},
\]
where $a\geq b\geq c\geq0$ and
$a^2+b^2+c^2=1$.
Here the unused second row allows
us to preserve the chosen orientation
of the first summand.

On the first summand, take the
vectors $H$ and $S_1$ as in
Section~\ref{sec:four-singular-values}.
In addition, let $L$ be the
endomorphism acting by $-2J$
on the last two coordinates of
the second summand and by zero
on all other coordinates.
Then $S_1,L\in\mathfrak z$,
these vectors are orthogonal,
and $|S_1|=1$ while $|L|^2=2$.

For the bracket calculations, we
can regard the skew endomorphisms
of $\R^7$ as skew endomorphisms
of $\R^8$ by adding a common
zero direction.
In the block $Y$, this corresponds
to inserting a zero second column
and the corresponding zero row
in $-Y^\top$.
This preserves both the brackets
and the inner product $Q$.

Thus we can apply the calculations
of Section~\ref{sec:four-singular-values} with the fourth
singular value $d=0$.
Writing $p=a^2-b^2-c^2$ and
$\ell=2bc$, the vectors in
\eqref{eq:four-singular-data} become
\[
 t=(p,\ell,-\ell)^\top
 \qquad\text{and}\qquad
 \eta=(-\ell^2,-p\ell,p\ell)^\top.
\]
Moreover, $S_2-S_3=L$ in these
coordinates, so that
$S(t)=pS_1+\ell L$.
In particular, the brackets in
\eqref{eq:four-singular-brackets}
can be expressed entirely in terms
of elements of the original
Lie algebra $\so(7)$.
Explicitly, we obtain
\[
 \begin{aligned}
 K&=H+pS_1+\ell L,\\
 [D,u]&=(1+p^2+2\ell^2)H\\
      &\quad+2(p-\ell^2)S_1
             +2\ell(1-p)L.
 \end{aligned}
\]

It follows that we only need
information about the restriction
of the bilinear form
$\kappa^{-1}Q((A-\beta I)\,\cdot,\cdot)$
to the span of $S_1$ and $L$.
With respect to this ordered basis,
write its matrix as
\[
 \begin{pmatrix}
 x&z\\
 z&y_0
 \end{pmatrix}.
\]

To obtain bounds on these entries,
consider the five elements
\[
 S_1
 \qquad\text{and}\qquad
 \tfrac12(H\pm S_1\pm L),
\]
where the two signs are independent.
These are all double rotations
in the original seven-dimensional
space.
Indeed, for the last four elements
there is one unit rotation on the
first summand and another on the
last two coordinates of the second
summand.
Each is conjugate to $H$, since
the orientation of a conjugating
orthogonal transformation can
be corrected in a direction on
which the endomorphism vanishes.

By applying
\eqref{eq:both-orbit-bounds}
to $S_1$, we obtain
$-1\leq x\leq1$.
Moreover, since $|S_1\pm L|^2=3$
and $Q(H,S_1\pm L)=0$, applying
the same bounds to the other four
elements gives
\[
 -3\leq x+y_0\pm2z\leq1.
\]
Averaging these two inequalities
and using $-1\leq x\leq1$ yields
$-4\leq y_0\leq2$.

Our aim is now to apply
Lemma~\ref{lem:eight-bound}.
For this purpose we extend the
above two-dimensional bilinear
form to $\R^3$, identifying
$S_1$ and $L$ with the vectors
$e_1$ and $e_2-e_3$, respectively,
where $e_i$ denote the standard
basis vectors of $\R^3$.
We prescribe the same values of
the bilinear form on the span
of these two vectors and put
$e_2+e_3$ in its kernel.

With respect to the standard
basis, the resulting symmetric
matrix is
\[
 \mathcal N=
 \begin{pmatrix}
 x&z/2&-z/2\\
 z/2&y_0/4&-y_0/4\\
 -z/2&-y_0/4&y_0/4
 \end{pmatrix}.
\]
We claim that it satisfies
\eqref{eq:seven-measurements}.
Indeed, its first diagonal entry
belongs to $[-1,1]$, whereas the
last two belong to $[-1,1/2]$
by the above bounds on $y_0$.
For the sign vectors
$\epsilon=(1,\pm1,\pm1)^\top$,
the quadratic measurement
$\epsilon^\top\mathcal N\epsilon$
is $x$ when the last two signs
agree and is $x+y_0\pm2z$ when
they differ.
Thus all the required bounds
hold.

Furthermore, both $t$ and $\eta$
belong to the span of $e_1$
and $e_2-e_3$.
Consequently, the pairings
$t^\top\mathcal N t$ and
$t^\top\mathcal N\eta$ are precisely
the pairings determined by the
original metric operator on the
span of $S_1$ and $L$.
In particular, we have extended
only the bilinear form used in
the algebraic estimate, not the
metric operator itself.

It follows from
\eqref{eq:shift-identity} that
$t^\top\mathcal N t=1$.
Similarly, using
\eqref{eq:shift-sign} and the
bracket identities above gives
\eqref{eq:four-singular-sign}
for the extended matrix
$\mathcal N$.
Since this matrix satisfies
\eqref{eq:seven-measurements},
we can apply
Lemma~\ref{lem:eight-bound}
with $d=0$ and $n=1$.

As in the proof of
Proposition~\ref{prop:eight-roots},
the two inequalities imply
that $\Phi=0$ and hence
$b=c=d=0$.
The normalization of $y$ then
gives $a=1$.
By \eqref{eq:row-multipliers},
the only nonzero row of $Y$
is multiplied by two, so we
obtain $D=2y$ in the original
Lie algebra $\so(7)$.
This contradicts
Lemma~\ref{lem:one-bracket}.
Consequently, $B=I$.
\end{proof}

\begin{proof}[Proof of Theorem~\ref{midpoint-rigidity}]
For a biinvariant metric, conjugation
by every element of $G$ is an isometry.
Since the first critical manifold is
nonempty by Proposition~\ref{SS1},
this proves that \textup{(i)} implies
\textup{(ii)}.
Moreover,
Proposition~\ref{prop:mixed-form}
establishes the equivalence of
\textup{(ii)} and \textup{(iii)}
at every midpoint $q\in h(C)$.

It therefore remains to prove
\textup{(i)} under the assumption
that conjugation by such a midpoint
$q$ is an isometry.
By Proposition~\ref{prop:right-action},
the connected subgroup with Lie algebra
$\mathfrak s_q$ acts isometrically by
right translations.
After normalization, the metric operator
has the form
$P=I_{\mathfrak s_q}\oplus A\oplus B$
with $B\geq I$.

For the simple Lie algebras of type
$A$, $C$ and $G_2$, including the
identifications $D_3=A_3$ and $B_2=C_2$,
biinvariance now follows from
Proposition~\ref{prop:acg}.
For the types $B_r,D_r$ with
$r\geq4$ and the exceptional types
$F_4,E_6,E_7,E_8$, we have $B=I$
by Proposition~\ref{prop:eight-roots}.
The remaining type $B_3$ is covered
by Proposition~\ref{prop:seven-roots}.
Thus $B=I$ in each of the remaining cases,
and Lemma~\ref{lem:flat-orbit} gives $P=I$.

Restoring the original scale of
the metric proves \textup{(i)} and
completes the proof of the theorem.
\end{proof}

\providecommand{\bysame}{\leavevmode\hbox to3em{\hrulefill}\thinspace}
\providecommand{\MR}{\relax\ifhmode\unskip\space\fi MR }
\providecommand{\MRhref}[2]{%
  \href{http://www.ams.org/mathscinet-getitem?mr=#1}{#2}
}
\providecommand{\href}[2]{#2}

\end{document}